\documentclass[a4paper,11pt]{amsart}
\input{Macros}
\usepackage[english]{babel}
\usepackage{tabu}
\usepackage{mathrsfs}

\DeclareMathOperator{\NS}{NS}
\DeclareMathOperator{\Dom}{Dom}

\title[Some fibered surfaces in characteristic $2$]{
Fibered surfaces associated to some regular non-smooth curves in characteristic $2$}
\author{Cesar Hilario and Quentin Posva}
\date{}

\address{Departamento de Ciencias, Pontificia Universidad Cat\'olica del Per\'u, Av. Universitaria 1801, San Miguel 15088, Lima, Peru}
\email{cesar.hilario.pm@gmail.com}

\address{Institut de Mathématiques, Université de Neuchâtel, Rue \'{E}mile Argand 11, 2000 Neuchâtel, Switzerland}
\email{quentin.posva@unine.ch}

\begin{document}

\maketitle

\begin{quote}
\textsc{Abstract.} We construct normal models for a class of regular non-smooth curves in characteristic $2$ studied by the first author and Karl-Otto Stöhr. These curves have the property that their normalized Frobenius twists are quasi-elliptic curves: we obtain the normal models as double inseparable covers of some well-chosen Weierstrass models of the quasi-elliptic curves. We compute many invariants of these models, such as their cohomology and their canonical divisors. 
\end{quote}

\tableofcontents

\section{Introduction}
A special feature of geometry in positive characteristic is that, over an imperfect field, regularity does not imply smoothness. When the imperfect field $K$ is the function field of some variety $B$, one may regard a regular non-smooth scheme over $K$ as the generic fiber of a flat family $X\to B$, and expect that the global geometry of $X$ reflects the unexpected properties of the generic fiber. Since the work of Bombieri and Mumford on the classification of surfaces, the best-known examples are regular non-smooth curves of genus $1$ over function fields of curves in characteristics $2$ and $3$ (the so-called \emph{quasi-elliptic curves}), corresponding to quasi-elliptic fibrations on surfaces of intermediate Kodaira dimension \cite{Bombieri_Mumford_Classification_of_surfaces_II, Bombieri_Mumford_Enriques_classification_in_char_p_III}. We refer to \cite[Chapter 4]{Cossec_Dolgachev_Liedtke_Enriques_surfaces_I} and to \cite[Part II, \S 3-4]{Miyanishi_Ito-Algebraic_surfaces_in_pos_char} for a review of the extensive literature on this precise topic.

Regular non-smooth curves of higher genus have been investigated since then in a series of papers, see for example
\cite{Stoehr_1989, Stoehr_Torres_Villela_1989, Stoehr_2004, Stoehr_2007, Salomao_2011, Salomao_2014, Simarra_Stoehr_2016, Hilario_Stoehr_Fibration_plane_quartics, Hilario_Stoehr_Fibration_plane_quartics_char_2, Hilario_Stoehr_2025, Hilario_Schroeer_Generalization_of_quasielliptic_curves}.
In this article, we are interested in the curves studied in \cite{Hilario_Stoehr_Fibration_plane_quartics}: the authors of \emph{op.cit.}\ give a complete classification, in two families, of the non-hyperelliptic curves of arithmetic genus $3$, which are geometrically integral and geometrically rational, and which have a single non-smooth point that is a canonical divisor
(\footnote{
    Note that the classification was extended in the subsequent \cite{Hilario_Stoehr_Fibration_plane_quartics_char_2}, where the last hypothesis is relaxed.
}); these properties force the characteristic to be $2$. We recall this classification in \autoref{HS_thm}.
Assuming that the imperfect base-field $K$ is the function field of a curve $B$, our goal is to construct, for each curve $C$ considered in \cite{Hilario_Stoehr_Fibration_plane_quartics}, a normal fibered surface $\mathbf{C}\to B$ whose generic fiber is $C$, and to study the properties of $\mathbf{C}$.

The starting point is the following property of $C$: the normalized Frobenius twist $E=(C\times_K K^{1/2})^\nu$ is a 
quasi-elliptic curve. Our idea is to construct $\mathbf{C}$ from some quasi-elliptic fibration $\pi\colon \mathbf{E}\to B$ defined by $E$, by compactifying the morphism $C\to \mathbf{E}$ induced by the $K$-morphism $C\to E$. If $\mathbf{E}$ is given, then abstractly $\mathbf{C}$ is the normalization of $\mathbf{E}$ inside $k(C)$: however, this definition is useless for studying the global properties of $\mathbf{C}$. Hence, the entertaining part of our study is to find a construction which allows us to keep track of the geometry of the compactification.

At this point we should point out that the surfaces $\mathbf{C}$ that we construct are usually singular. While the singularities are described explicitly, their minimal resolution is difficult to understand, and indeed we have little understanding of the minimal regular model of $C$ over $B$ (\footnote{
    This model exists by \cite[Chapter 9, Theorem 3.21]{Liu_AG_and_arithmetic_curves}.
}). This is some kind of trade-off: the minimal regular model is unique but hard to describe---while our models are singular and depend on some choices, but are easier to describe. Nevertheless, the example worked out in \autoref{section:examples} suggests that our method picks some among the interesting models of $C$.

We summarize the main features of our construction in the following statement:
\begin{theorem}
Let $k$ be an algebraically closed of characteristic $2$ and let $B$ be a proper regular $k$-curve with function field $K$.
Let $C$ be a $K$-curve appearing in \cite[Theorem 1.1]{Hilario_Stoehr_Fibration_plane_quartics}, and assume that $C$ has a $K$-rational point $\mathfrak{p}$.
Then, there exists a normal lci projective surface $\mathbf{C}$, endowed with a flat projective fibration $\varpi\colon \mathbf{C}\to B$ whose generic fiber is $C$, with the following properties:
    \begin{enumerate}
        \item the fibers of $\varpi$ are geometrically integral lci curves of arithmetic genus $3$      (\autoref{prop:additional_properties_min_model_genus_3} and \autoref{prop:additional_properties_min_model_genus_3_II}), and $\varpi$ is smooth in a neighbourhood of $\mathfrak{P}=\overline{\{\mathfrak{p}\}}$ 
        (\autoref{section:local_theory_I} and \autoref{section:local_theory_II}); 
        
        \item $\omega_\mathbf{C}$ is big, and in most cases it is ample
        (\autoref{section:Positivity_I} and \autoref{section:Positivity_II});
        
        \item the canonical sheaf $\omega_\mathbf{C}$ and the dimensions of the cohomology groups $H^i(\mathbf{C},\sO_\mathbf{C})$ are explicitly computed 
        (\autoref{prop:can_div_on_spread_out},
        \autoref{prop:cohom_of_C_I}, 
        \autoref{prop:can_div_on_spread_out_II},
        \autoref{prop:cohom_of_C_II});

        \item $H^0(\mathbf{C},T_\mathbf{C})\neq 0$
        (\autoref{prop:mu_2-action_lifts_I} and \autoref{prop:mu_2-action_lifts_II});

        \item the scheme $\Pic^0_{\mathbf{C}/k}$ is reduced (\autoref{prop:Picard_scheme_I} and \autoref{prop:Picard_scheme_II}).
    \end{enumerate}
\end{theorem}

Let us explain our method. The first step is to find an embedded and simple construction of the morphism $C\to E$.
Let $\mathfrak{e}\in E(K)$ be the rational point lying below $\mathfrak{p}$:
we embed $E$ in $\bP^2_K$ using $|\sO(3\mathfrak{e})|$. Since $K(C)$ is purely inseparable of degree $2$ over $K(E)$, if $q\colon P\to \bP^2_K$ is the extraction of a well-chosen square root then the preimage $C'$ of $E$ is birational to $C$. 
Building on the explicit equations given in \cite{Hilario_Stoehr_Fibration_plane_quartics}, in \autoref{section:normalization_curves} we show that we can choose $q\colon P\to \bP^2_K$ so that $C'$ has a unique singular point, which is $K$-rational, and that blowing-up this point resolves the singularity.

We want to spread-out this construction over $B$.
A clean way to spread $(E,\mathfrak{e})$ over $B$ is to look at \emph{Weierstrass models}: by definition, these are flat projective morphisms $\pi\colon \mathbf{E}\to B$ with irreducible fibers and normal total spaces, with generic fiber $k$-isomorphic to $E$, and such that $\pi$ is smooth in a neighbourhood of the section $\mathfrak{E}=\overline{\{\mathfrak{e}\}}$. Weierstrass models are quite easy to describe: they embed as relative cubic hypersurfaces inside the $\bP^2$-bundle $\bP\to B$ associated to $\pi_*\sO_\mathbf{E}(3\mathfrak{E})$. Although the theory of Weierstrass models is well-known to experts, we could not find a reference encompassing the case of quasi-elliptic curves: so we recall it in \autoref{section:Proj_embeddings_Weierstrass_models} and \autoref{section:appendix_Weierstrass_models}. Note that a given pointed quasi-elliptic curve has many Weierstrass models; among them, there is a unique one with only rational double points as singularities, the ``minimal Weierstrass model", and this model is the one that is usually studied (see e.g.\ \cite{Cossec_Dolgachev_Liedtke_Enriques_surfaces_I, Miyanishi_Ito-Algebraic_surfaces_in_pos_char}).
However, it is crucial for us to be able to work with general Weierstrass models, as we will see.

Once a Weierstrass model $\mathbf{E}\to B$ is chosen, the main technical step is to construct a model $\mathbf{P}\to \bP$ of $q\colon P\to \bP^2_K$. Over the generic point, 
a convenient way to describe $q$ is as follows: there exists a factorization of the $K$-linear Frobenius of $\bP^2_K$
        $$F_{\bP^2_K/K}\colon \left( 
        \bP^2_K \overset{g}{\longrightarrow} P
        \overset{q}{\longrightarrow} \bP^2_K
        \right)$$
where $g$ is the geometric quotient by a $\mu_2$-action. This is explained in \autoref{section:normalization_curves}, and relies on a special choice of coordinates for the embedding $E\hookrightarrow \bP^2_K$.
Spreading out this construction using $\bP$ requires the latter to be a $B$-linear Frobenius twist: this happens if the line bundle $R^1\pi_*\sO_\mathbf{E}$ has even degree and if the flag of vector bundles 
$\sO_B\subset \pi_*\sO_\mathbf{E}(2\mathfrak{E})\subset \pi_*\sO_\mathbf{E}(3\mathfrak{E})$
splits. 
Extending the $\mu_2$-action to the anti-twist of $\bP$ is not automatic, but there is a simple way to do so if the splitting of the flag of vector bundles is ``adapted" to the aforementioned special coordinates.
Of course, not every Weierstrass model of $(E,\mathbf{e})$ over $B$ meets these conditions, but we prove in \autoref{prop:adapted_split_model_exists} that there exist many of them; working with non-minimal Weierstrass models is essential here.

The construction of $\mathbf{P}\to \bP$ is studied in general in \autoref{section:WPS}. In \autoref{section:cover_Weierstrass_models_I} and \autoref{section:covers_Weierstrass_models_II} we apply it to
construct the models $\mathbf{C}\to B$ of $C$. The construction ends up being very explicit, allowing us to compute many invariants of $\mathbf{C}$. Some significant differences between the two families of \cite{Hilario_Stoehr_Fibration_plane_quartics} appear during the construction, and we did not find a readable way to consider both cases in parallel: so many arguments of \autoref{section:cover_Weierstrass_models_I} reappear in \autoref{section:covers_Weierstrass_models_II}, although we tried to keep repetitions to a minimum. 

A somewhat surprising result of our analysis is that, in general, the intersection numbers related to $K_\mathbf{C}$ and $\mathfrak{P}$ depend only on $\deg R^1\pi_*\sO_\mathbf{E}$ and on the genus of $B$. The canonical sheaves and the cohomological invariants are sensitive to the type of $C$, and to auxiliary choices made during the construction.

\medskip
The paper is organized as follows. In \autoref{section:preliminaries}, after gathering some preparatory results and recalling the main result of \cite{Hilario_Stoehr_Fibration_plane_quartics}, we describe a way to construct $\bP(1,1,2)$-bundles in \autoref{section:WPS}, and we recall some facts about projective embeddings of Weierstrass models of quasi-elliptic curves in \autoref{section:Proj_embeddings_Weierstrass_models}. 
In \autoref{section:normalization_curves} we explain how to produce projective embeddings of the curves of \autoref{HS_thm} from Weierstrass embeddings of their normalized Frobenius twists.

In \autoref{section:cover_Weierstrass_models_I} and \autoref{section:covers_Weierstrass_models_II} we construct models of the two respective families of curves in \autoref{HS_thm}. After describing the global construction, we do some local calculations, which allows us to describe the singularities and to compute the cohomology of the surface. Then we describe the group of divisors and the intersection product, before giving a formula for the canonical sheaf and considering its positivity properties. 

Finally, in \autoref{section:examples} we study in details one example of family, and in \autoref{section:appendix_Weierstrass_models} we gather some results on Weierstrass models of pointed (quasi-)elliptic curves.

\subsection{AI disclosure}
The first version of this paper was written without AI assistance. AI was subsequently used for proofreading, and for a few improvements: the computations of \autoref{section:examples} are due to AI, as well as the proof of \autoref{prop:almost_every_WM_is_split}.

\subsection{Acknowledgments}
The first author is supported by Pontificia Universidad Católica del Perú. The second author is supported by Ambizione grant number PZ00-2-233513 from the Swiss National Science Foundation.

\section{Preliminaries}\label{section:preliminaries}

\subsection{Notations and conventions}
We work over an algebraically closed field $k$ of characteristic $2$. The absolute Frobenius of a $k$-scheme $X$ will be denoted by $F_X$. If $X$ is a normal $k$-scheme of finite type, we denote by $K_X$ any canonical divisor.

Let $B$ be an $\bF_2$-scheme, and $X$ be a $B$-scheme. We let $X^{(1/B)}$ be the pullback of $X$ along the absolute Frobenius morphism of $B$. It sits in a commutative diagram
        $$\begin{tikzcd}
        X \arrow[drr, "F_X", bend left] \arrow[ddr, bend right] 
        \arrow[dr, "F_{X/B}"] \\
        & X^{(1/B)} \arrow[d] \arrow[r, "(F_R)_X"] & X\arrow[d] \\
        & B \arrow[r, "F_B"] & B.
        \end{tikzcd}$$
We call $F_{X/B}\colon X\to X^{(1/B)}$ the $B$-linear Frobenius of $X$. 

\subsubsection{Maps from line bundles}\label{section:convention_trans_fct}
Let us fix our conventions regarding transition functions of line bundles.

Let $S$ be a scheme, and $\mathscr{L}$ a line bundle on $S$. 
Given a trivializing affine open cover $\{U_\alpha\}$ of $S$ for $\mathscr{L}$ and a choice of generating local sections $f_\alpha\in \Gamma(U_\alpha, \mathscr{L})$, on each $U_{\alpha\beta}=U_\alpha\cap U_\beta$ we can write
$f_\alpha=\varphi_{\alpha\beta}f_\beta$ for some $\varphi_{\alpha\beta}\in \Gamma(U_{\alpha\beta},\sO^\times_S)$.
The collection $\{\varphi_{\alpha\beta}\}$ is called a set of \emph{transition functions} for $\mathscr{L}$: as a class in $H^1(S,\sO_S^\times)$, it does not depend of the choice of $\{U_\alpha,f_\alpha\}$. For transition matrices of vector bundles, we adopt the analogous convention.

For latter use, we record the following exercise in the definitions:

\begin{lemma}\label{lemma:maps_line_bundles}
Let $S$ and $\mathscr{L}$ be as above, and let $\mathscr{F}$ be a quasi-coherent $\sO_S$-module. Then, $\Hom_{\sO_S}(\mathscr{L},\mathscr{F})$ is in bijection with the set of collections $\{z_\alpha\in \Gamma(U_\alpha,\mathscr{F})\}$ such that $z_\alpha=\varphi_{\alpha\beta}z_\beta$ in $\Gamma(U_{\alpha\beta}, \mathscr{F})$ 
for every $\alpha,\beta$.
\hfill \qedsymbol
\end{lemma}

 We also record:

\begin{lemma}\label{lemma:set_of_splittings}
Let $0\to \mathscr{F}'\to \mathscr{F}\to \mathscr{F}''\to 0$ be a \emph{split} exact sequence of $\sO_S$-modules. Then the set of splittings is a principal homogeneous space under $\Hom_S(\mathscr{F}'',\mathscr{F}')$.
\end{lemma}
\begin{proof}
Fix a splitting $\sigma\colon \mathscr{F}''\to \mathscr{F}$. If $\sigma'$ is another splitting, then $\sigma-\sigma'$ defines a map $\xi\colon \mathscr{F}''\to \mathscr{F}'$. Conversely, given any such map $\xi$, the sum $\sigma+\xi$ is a splitting.
\end{proof}


\subsubsection{Néron--Severi group of surfaces}
Let $S$ be a normal projective surface over $k$.
Recall that the \emph{Néron--Severi group} of $S$ is defined by $\NS(S)=\Pic(S)/\Pic^0(S)$. It is an abelian $\bZ$-module: we define $\Num(S)_\bQ$ to be $\NS(S)\otimes_\bZ\mathbb{Q}$, and denote the dimension of this $\mathbb{Q}$-vector space  $\varrho(S)$.

\begin{lemma}\label{lemma:coeff_exc_in_pullback}
Let $f\colon S\to S'$ be a proper birational morphism of normal surfaces, whose exceptional divisor $E$ is $\bQ$-Cartier. If $D'\subset S'$ is an irreducible $\bQ$-Cartier divisor with strict transform $D\subset S$, then
$f^*D'=D-\frac{E\cdot D}{E^2}E$.
\end{lemma}
\begin{proof}
This follows from $0=E\cdot f^*D'$.
\end{proof}



\subsection{The curves of \cite{Hilario_Stoehr_Fibration_plane_quartics}}
We recall the following result of Hilario and Stöhr:

\begin{theorem}[{\cite[Theorem 1.1]{Hilario_Stoehr_Fibration_plane_quartics}}]\label{HS_thm}
Let $K$ be a field, and let $C$ be a regular proper non-hyperelliptic, geometrically integral and geometrically rational, curve over $K$. Assume also that $C$ has a non-smooth point $\mathfrak d$ that is a canonical divisor of $C$. Then $K$ has characteristic $2$ and $C$ belongs to exactly one of the following families:
    \begin{enumerate}
        \item[(i)] $V(y^4+az^4+xz^3+bx^2z^2+cx^4)\subset \bP^2_K$ with $a,b,c\in K$ satisfying $c\notin K^2$;
        \item[(ii)] $V(y^4+az^4+bx^2y^2+cx^2z^2+bx^3z+dx^4)\subset \bP^2_K$
        with $a,b,c,d\in K$ satisfying $a\notin K^2$ and $b\neq 0$. 
    \end{enumerate}
Conversely, any of these equations defines a curve with the stated properties.
\end{theorem}

\begin{terminology}\label{terminology:curve_type}
If $C$ is a $K$-curve as in the above theorem, we say that $C$ is of type $(i)$, resp.\ of type $(ii)$, if it belongs to the first family, resp. to the second one.
\end{terminology}

Following \cite{Hilario_Stoehr_Fibration_plane_quartics}, let $C_n = ({C^{(1/K^n)}})^\nu$ be the normalization of the $n$th iterated Frobenius pullback of the curve $C$ along the Frobenius morphism $\Spec(K) \to \Spec(K)$.
Each $K$-curve $C_n$ is isomorphic, via the $n$th iterated Frobenius morphism $\Spec(K) \to \Spec(K)$, to the normalized $K^{1/p^n}$-curve $(C\times_K K^{1/p^n})^\nu$, and thus it is regular, proper, geometrically integral and geometrically rational.
There is an infinite sequence of degree $2$ inseparable Frobenius morphisms
$$ C = C_0 \to C_1 \to C_2 \to \cdots$$
The following properties of the curves of \autoref{HS_thm} will be crucial:
    \begin{center}
        \emph{$C_1$ has genus $1$, 
        so it is a quasi-elliptic curve.}
    \end{center}
The non-smooth point of $C$ will be denoted $\mathfrak{d}$, and its image on $C_n$ by $\mathfrak{d}_n$. The two families of \autoref{HS_thm} are distinguished by the fact that $\mathfrak{d}_2\in C_2(K)$ if $C$ is of type $(i)$, while 
$\mathfrak{d}_2\notin C_2(K)$ if $C$ is of type $(ii)$  \cite[Table 1]{Hilario_Stoehr_Fibration_plane_quartics_char_2}.

\begin{lemma}\label{lemma:curve_type_inv_by_base_change}
Let $C$ be a $K$-curve as in \autoref{HS_thm}, and let $\widetilde{K}$ be a separable field extension of $K$. Then 
$\widetilde{C}=C\otimes_K \widetilde{K}$ is of the same type as $C$.
\end{lemma}
\begin{proof}
This is clear from a function field perspective. Let us give a scheme-theoretic proof. 
Clearly $\widetilde{C}$ is regular, proper and geometrically integral, and
        $$\dim_{\widetilde{K}} H^1(\widetilde{C},\sO_{\widetilde{C}})
        =\dim_K H^1(C,\sO_C).$$
Since $\delta(\mathfrak d_1)=1$, the only non-smooth point $\mathfrak d$ on $C$ is non-decomposed \cite[Corollary~2.19]{Hilario_Stoehr_on_regular_but_nonsmooth_curves},
the only point on $\widetilde{C}$ above $\mathfrak d$ being precisely the corresponding non-smooth point $\widetilde{\mathfrak{d}}$.
Then
    $$\deg_{\widetilde{K}}\kappa(\widetilde{\mathfrak{d}})=
    \deg_K\kappa(\mathfrak{d}), 
    \quad 
    \dim_{\widetilde{K}} H^0(\widetilde{C},\sO(\widetilde{\mathfrak{d}}))=
    \dim_K H^0(C,\sO(\mathfrak{d}))$$
so $\widetilde{\mathfrak{d}}$ is again a canonical divisor on $\widetilde{C}$. By \cite[Proof of Proposition 4.1]{Hilario_Stoehr_Fibration_plane_quartics} it follows that $\widetilde{C}$ is not hyperelliptic.

It remains to check that $\widetilde{\mathfrak{d}}_2$ is rational if and only if $\mathfrak{d}_2$ is rational. As $\mathfrak d_2$ is non-decomposed and $\widetilde{\mathfrak{d}}_2=\mathfrak{d}_2\times_K \widetilde{K}$, this follows from \cite[Proposition 2.12]{Hilario_Stoehr_on_regular_but_nonsmooth_curves}.
\end{proof}

\begin{remark}
Every quasi-elliptic curve $E'$ over $K=k(t)$ with $E'(K)$ non-empty is isomorphic to a curve in \autoref{lemma:function_field_ext_case_i} or \autoref{lemma:function_field_ext_case_ii}. This follows from Remark 2.8 in \cite{Hilario_Stoehr_Fibration_plane_quartics}. Indeed, since $[K:K^2]=2$, the curve $E'$ admits a Weierstrass normal form as in items (i) or (iii) in this remark. In other words, there exist homogeneous coordinates $X,Y,Z$ such that $E' \cong V(Y^2 Z + X^3 + a X^2 Z + b Z^3)$, with $a,b \in K$, $b \notin K^2$, or such that $E' \cong V(Y^2 Z + X^3 + a X Z^2)$, with $a \notin K^2$. In the latter case we perform a change of coordinates as in the proof of \autoref{lemma:function_field_ext_case_ii}.
On the other hand, it is not always the case that $E'$ is the normalized Frobenius twist over $K$ of a curve as in \autoref{HS_thm}.
\end{remark}



\subsection{$\bP(1,1,2)$-projective bundles}\label{section:WPS}

\subsubsection{$\bP(1,1,2)$ in characteristic 2}\label{section:mu_2_qt}
Let $R$ be an arbitrary commutative ring, and
consider the projective plane $\bP^2_R$ with homogeneous coordinates $A$, $B$ and $C$. Let us endow its homogeneous coordinate ring $R[A,B,C]$ with a $\bZ/2$-grading as follows: we declare $A$ and $B$ to have degree $0$, while $C$ has degree $1$. The decomposition is then given by
        $$R[A,B,C]_0=\bigoplus_{\substack{0\leq i,j,k
        \\ k \text{ even}}}R\cdot A^iB^jC^k,
        \quad
        R[A,B,C]_1=\bigoplus_{\substack{0\leq i,j,k
        \\ k \text{ odd}}}R\cdot A^iB^jC^k.$$
\begin{lemma}\label{lemma:grading_gives_mu_2_action}
The above $\bZ/2$-grading on $R[A,B,C]$ corresponds to an $R$-linear action of $\mu_{2,R}$ on $\bP^2_R$.
\end{lemma}
\begin{proof}
The $\bZ/2$-grading extends to $R[A,B,C]_{(X)}=H^0(D_+(X),\sO_{\bP^2})$ for $X\in\{A,B,C\}$. Denote by 
        $$p_i\colon R[A,B,C]_{(X)}\longrightarrow R[A,B,C]_{(X),i},
        \quad i=0,1$$
the projections onto the direct summand of homogeneous elements.
Write $\sO(\mu_{2,R})=R[t]/(t^2-1)$ and consider the $R$-linear map
        $$\Delta\colon R[A,B,C]_{(X)}\longrightarrow R[A,B,C]_{(X)}\otimes_R R[t]/(t^2+1),
        \quad f\mapsto p_0(f)\otimes 1+ p_1(f)\otimes t.$$
By \cite[I, 2.11]{Jantzen_Representation_algebraic_groups} the map $\Delta$ gives $R[A,B,C]_{(X)}$ a structure of $\sO(\mu_{2,R})$-comodule. The fact that $p_0$ and $p_1$ define a grading, in other words are compatible with the ring structure, show that $\Delta$ defines an action of $\mu_{2,R}$ on $D_+(X)$. We omit the verification that these local actions are compatible with each other and glue into an action on $\bP^2_R$.
\end{proof}

The proof shows that $\mu_{2,R}\circlearrowright \bP^2_R$ has a cover by $\mu_{2,R}$-stable affine open subsets, and thus the geometric quotient $\pi\colon \bP^2_R\to P=\bP^2_R/\mu_{2,R}$ exists.

\begin{lemma}[{\cite[\S 1.2]{Dolgachev_Weighted_proj_varieties}}]
The variety $P$ is $R$-isomorphic to the weighted projective space $\bP_R(1,1,2)$.
\end{lemma}

In characteristic $2$, the above construction has some special features.

\begin{proposition}\label{prop:description_mu_2_qt}
Suppose that $R$ is an $\bF_2$-algebra. Then the quotient morphism $\pi$ factors the $R$-linear Frobenius of $\bP^2_R$:
    \begin{equation*}
        \bP^2_R\overset{\pi}{\longrightarrow}
        P=\bP^2_R/\mu_{2,R}
        \overset{q}{\longrightarrow} (\bP^2_R)^{(1/R)}.
    \end{equation*}
Both $\pi$ and $q$ are finite universal homeomorphisms. Moreover:
    \begin{enumerate}
        \item Over $D_+(A^2)$, the morphism $q$ is given by
        $\bA^2_{B/A,\ C^2/A^2}\to \bA^2_{B^2/A^2,\ C^2/A^2}$.

        \item Over $D_+(B^2)$, the morphism $q$ is given by
        $\bA^2_{A/B,\ C^2/B^2}\to \bA^2_{A^2/B^2,\ C^2/B^2}$.

        \item Over $D_+(C^2)$, the morphism $q$ is given by
        $\bA^3_{a,b,d}\supset V(ab-d^2)\to \bA^2_{A^2/C^2,\ B^2/C^2}$ where $q^*(A^2/C^2)=a$ and $q^*(B^2/C^2)=b$.
    \end{enumerate}
\end{proposition}
\begin{proof}
For $X\in \{A,B,C\}$ the $R$-linear Frobenius of $\bP^2_R$ (co-)restricts to the $R$-linear Frobenius of $D_+(X)$, which is the affine morphism given by
        $$R[A^2,B^2,C^2]_{(X^2)} \hookrightarrow R[A,B,C]_{(X)}.
        $$
To show that $\pi$ factors the $R$-linear Frobenius, it suffices to show that for each $X$, the ring map above factors through the sub-ring of $\mu_{2,R}$-invariants of $R[A,B,C,]_{(X)}$.
    \begin{itemize}
        \item Over $|D_+(A)|$ we have
                $$R[A^2,B^2,C^2]_{(A^2)}=R\left[ \frac{B^2}{A^2}, \frac{C^2}{A^2}\right]
                \hookrightarrow
                R\left[ \frac{B}{A}, \frac{C^2}{A^2}
                \right]
                = R\left[ \frac{B}{A}, \frac{C}{A}
                \right]^{\mu_{2,R}}
                \hookrightarrow
                R\left[ \frac{B}{A}, \frac{C}{A}
                \right]
                =R[A,B,C]_{(A)}.
                $$
        \item Over $|D_+(B)|$ we have a similar factorization
                $$R\left[ \frac{A^2}{B^2}, \frac{C^2}{B^2}\right]
                \hookrightarrow
                R\left[ \frac{A}{B}, \frac{C^2}{B^2}
                \right] 
                \hookrightarrow
                R\left[ \frac{A}{B}, \frac{C}{B}
                \right].
                $$
        \item Over $|D_+(C)|$ the factorization is given by
                $$R\left[ \frac{A^2}{C^2}, \frac{B^2}{C^2}\right]
                \hookrightarrow
                R\left[ \frac{A^2}{C^2}, \frac{B^2}{C^2}, 
                \frac{AB}{C^2}
                \right] 
                \hookrightarrow
                R\left[ \frac{A}{C}, \frac{B}{C}
                \right].
                $$
    \end{itemize}
This proves the first assertion. The local description of the morphism $q$ is just a reformulation of the factorizations above.
\end{proof} 

This shows how $q\colon P\to (\bP^2_R)^{(1/R)}$ can be seen as the extraction of the square root of either $A^2/B^2$ or $A^2B^2/C^4$. This simple observation will be very useful later on. The local description of $P$ shows that it has a unique, isolated, Gorenstein singularity.

We give a projective description of $P$, as the projective cone of the Veronese embedding of $\bP^1$ given by $|\sO(2)|$ \cite[1.2.2-3]{Dolgachev_Weighted_proj_varieties}. Still assuming that $R$ is an $\bF_2$-algebra, consider the inclusion of rings
        \begin{equation}\label{eqn:quotient_as_cone}
        \iota\colon R[A^2,B^2,C^2] \hookrightarrow 
        \frac{R[U,V,W,T]}{(W^2-UV)}, \quad A^2=U, \ B^2=V, \ C^2=T,
        \end{equation}
where we think of $W$ as $AB$.
If we declare all the variables to be of homogeneous degree $1$ then this is a morphism of graded rings, and we obtain an $R$-rational map 
    $$\Proj(\iota)\colon \mathscr{C}=\Proj R[U,V,W,T]/(W^2-UV)
    \dashrightarrow \Proj R[A^2,B^2,C^2].$$ 
If $\mathfrak{p}$ is an homogeneous prime ideal of $ R[U,V,W,T]/(W^2-UV)$ such that $\iota^{-1}(\mathfrak{p})$ contains the irrelevant ideal, then $U,V,T\in \mathfrak{p}$, so $W^2$ and thus $W$ belong to $\mathfrak{p}$: that is, $\mathfrak{p}$ is the irrelevant ideal. So $\Proj(\iota)$ is defined everywhere.

The projective cone $\mathscr{C}$ embeds inside $\bP^3_{UVWT}$, and is contained inside the union of the open subsets $D_+(U)$, $D_+(V)$ and $D_+(T)$. Comparing the restrictions of $\Proj(\iota)$ to $D_{+,\mathscr{C}}(U)\to D_+(A^2)$, to $D_{+,\mathscr{C}}(V)\to D_+(B^2)$ and to $D_{+,\mathscr{C}}(T)\to D_+(C^2)$, with the description of the morphism $q$ given in \autoref{prop:description_mu_2_qt}, we see that we have an isomorphism $P\cong \mathscr{C}$ and a commutative diagram
        $$\begin{tikzcd}
        P \arrow[rr, "\cong"] \arrow[dr, "q" below left] &&
        \mathscr{C} \arrow[dl, "\Proj(\iota)"] \\
        & (\bP^2_R)^{(1/R)}.
        \end{tikzcd}$$

\subsubsection{Families of $\bP(1,1,2)$}
The constructions of the previous sub-section extend to a relative situation: let us indicate how, and prove a few additional properties. For simplicity, we work over a smooth $\bF_2$-scheme $S$.

\medskip
Let $\mathscr{V}=\mathscr{L}_1\oplus \mathscr{L}_2\oplus \mathscr{N}$ the direct sum of three line bundles on $S$. Its associated projective bundle $\bP_S(\mathscr{V})\to S$ is a $\bP^2$-bundle over $S$. 

\begin{lemma}\label{lemma:relative_Frob_proj_bundle}
Let $\mathscr{V}^{[2]}=\mathscr{L}_1^2\oplus \mathscr{L}_2^2\oplus \mathscr{N}^2$. Then we have an $S$-isomorphism
$\bP_S(\mathscr{V})^{(1/S)}\cong \bP_S(\mathscr{V}^{[2]})$.
\end{lemma}
\begin{proof}
Let $F=F_S$ be the absolute Frobenius of $S$. By functoriality of $\Proj$ we have a cartesian diagram
    $$\begin{tikzcd}
    \Proj_S(F^*\Sym(\mathscr{V})) \arrow[d] \arrow[r] &
    \bP_S(\mathscr{V}) \arrow[d] \\
    S \arrow[r, "F"] & S.
    \end{tikzcd}$$
So $\bP_S(\mathscr{V})^{(1/S)}\cong \Proj_S(F^*\Sym(\mathscr{V}))$ over $S$. Furthermore $F^*\Sym_S(\mathscr{V})=\Sym_S(F^*\mathscr{V})$ since $\mathscr{V}$ is locally free. Since $\mathscr{V}$ is split we have $F^*\mathscr{V}=\mathscr{V}^{[2]}$, so we obtain the statement. 
\end{proof}


We define a $\bZ/2$-grading on $\Sym^\bullet_S(\mathscr{V})$ by letting $\mathscr{L}_1$ and $\mathscr{L}_2$ be of degree $0$, and $\mathscr{N}$ be of degree $1$. This gives a $\mu_{2,S}$-action on $\bP_S(\mathscr{V})=\Proj_S(\Sym^\bullet(\mathscr{V}))$, which admits a geometric quotient $\mathbf{P}=\bP_S(\mathscr{V})/\mu_{2,S}$. The structural morphism $\pi\colon \mathbf{P}\to S$ is Zariski-locally on $S$ a trivial family, with fiber $\bP(1,1,2)$. 

In the following lemma, we describe $\mathbf{P}$ as a family, parametrized by $S$, of projective cones over the second Veronese embedding of $\bP^1$. To do so, let $\mathscr{L}=\mathscr{L}_1\otimes \mathscr{L}_2$ and
$\mathscr{S}=\bigoplus_{i\geq 0}\mathscr{S}_i=\Sym^\bullet_S(\mathscr{L}_1^2\oplus \mathscr{L}_2^2\oplus \mathscr{L} \oplus \mathscr{N}^2)$, and let $\mathscr{I}$ be the sheaf of homogeneous ideals of $\mathscr{S}$ generated by all local sections of the form $a-\varphi(a)\in \mathscr{S}_2$ with $a\in \mathscr{L}^2$ where $\varphi\colon \mathscr{L}^2\cong \mathscr{L}_1^2\otimes \mathscr{L}_2^2$ is the canonical isomorphism. 

Let also $\mathbf{Q}=\Proj_S(\mathscr{S})$: this is a $\bP^3$-bundle over $S$, and we have a projective $S$-embedding 
$\mathbf{P}\hookrightarrow \mathbf{Q}$ induced by $\mathscr{S}\twoheadrightarrow \mathscr{S}/\mathscr{I}$.

\begin{lemma}
The $S$-linear Frobenius of $\bP_S(\mathscr{V})$ factors through $\mathbf{P}$, say
        $$\begin{tikzcd}
        \bP_S(\mathscr{V}) \arrow[r, "-/\mu_{2,S}"] &
        \mathbf{P} \arrow[r, "\mathbf{q}"] &
        \bP_S(\mathscr{V}^{[2]}).
        \end{tikzcd}$$
Moreover, we have an isomorphism fitting into the commutative diagram
        $$\begin{tikzcd}
        \Proj_S \left(\mathscr{S}/\mathscr{I}\right)
        \arrow[rr, "\cong"] \arrow[dr, "r" below left] && 
        \mathbf{P} \arrow[dl, "\mathbf{q}"] \\
        & \bP_S(\mathscr{V}^{[2]})
        \end{tikzcd}$$
over $S$, where $r$ is the projective morphism induced by the inclusion
$\Sym^\bullet_S(\mathscr{V}^{[2]})=
    \Sym_S^\bullet(\mathscr{L}_1^2\oplus \mathscr{L}^2_2\oplus \mathscr{N}^2)
    \hookrightarrow 
    \mathscr{S}/\mathscr{I}$.
\end{lemma}
\begin{proof}
This is a relative version of \autoref{prop:description_mu_2_qt} and the discussion following \autoref{eqn:quotient_as_cone}, with $\mathbf{Q}$, $\mathbf{P}$, $\Proj_S(\mathscr{S}/\mathscr{I})$ and $\bP_S(\mathscr{V}^{[2]})$ replacing respectively $\bP^3$, $P$, $\mathscr{C}$ and $(\bP^2_R)^{(1/R)}$. One has to show that the maps we defined are independent of local coordinates, and glue together as we move on $S$. We leave the verifications to the reader.
\end{proof}

Let $\upsilon_S\subset \mathbf{P}$ be the closed sub-scheme whose homogeneous ideal is generated by $\mathscr{L}_1^2$, $\mathscr{L}_2^2$ and $\mathscr{L}$. This is an $S$-point of $\mathbf{P}$, usually called the vertex section of $\pi\colon \mathbf{P}\to S$.

\begin{lemma}
We have $\Cl(\mathbf{P})\cong \bZ\times \Pic(S)$.
\end{lemma}
\begin{proof}
Let $\mathscr{S}'=\Sym^\bullet_S(\mathscr{L}_1^2\oplus \mathscr{L}_2^2\oplus \mathscr{L})$,  let $\mathscr{I}'$ be the sheaf of homogeneous ideals of $\mathscr{S}'$ generated by all local sections of the form $a-\varphi(a)$ with $a\in \mathscr{L}^2$ and where $\varphi\colon \mathscr{L}^2\cong \mathscr{L}_1^2\otimes \mathscr{L}_2^2$ is the canonical isomorphism. Then the inclusion
$\mathscr{S}'/\mathscr{I}'\hookrightarrow \mathscr{S}/\mathscr{I}$ induces an $\bA^1$-bundle
        $$\mathbf{P}\setminus \{\upsilon_S\}
        \longrightarrow \mathbf{P}'=\Proj_S(\mathscr{S}'/\mathscr{I}'),$$
so the class group of $\mathbf{P}$ is isomorphic to the class group of $\mathbf{P}'$. Now 
$\mathbf{P}'\to S$ is a locally trivial family of degree two plane curves, hence a $\bP^1$-bundle, and so $\Cl(\mathbf{P}')\cong \bZ\times \Pic(S)$ as $S$ is smooth.
\end{proof}

Let $\mathbf{L}\subset \mathbf{P}$ be the divisor whose homogeneous ideal is generated by $\mathscr{L}^2_1$ and $\mathscr{L}$. In the local coordinates \autoref{eqn:quotient_as_cone}, this is the sub-scheme cut out by the homogeneous ideal $(U,W)$. So $\mathbf{L}$ is a relative line over $S$. The divisor $2\mathbf{L}$ is Cartier, with homogeneous ideal generated by $\mathscr{L}^2_1$.

Let also $\sO_\mathbf{P}(1)$ be the restriction of the relative hyperplane class $\sO_\mathbf{Q}(1)$. Then the inclusion $\mathscr{L}^2_1\hookrightarrow \pi_*\sO_\mathbf{P}(1)$ gives a global section of $\sO_\mathbf{P}(1)\otimes \pi^*\mathscr{L}^{-2}_1$, whose zero scheme is $2\mathbf{L}$.
So $\sO_\mathbf{P}(2\mathbf{L})\cong \sO_\mathbf{P}(1)\otimes \pi^*\mathscr{L}^{-2}_1$.

The Picard group $\Pic(\mathbf{P})$ is a sub-group of the form $N\times \Pic(S)$, where $N$ is a sub-group of $\bZ$. One can show that $\mathbf{L}$ together with $\Pic(S)$ generate $\Cl(\mathbf{P})$, while $\sO_\mathbf{P}(2\mathbf{L})$ together with $\Pic(S)$ generate $\Pic(\mathbf{P})$.

\medskip
Next we study the morphism
$\mathbf{q}\colon \mathbf{P}\to \bP_S(\mathscr{V})^{(1/S)}$ factoring the $S$-linear Frobenius of $\bP_S(\mathscr{V})$. It is easy to see that $\deg(\mathbf{q})=2$, e.g.\ by localizing over an affine open subset of $S$ where every involved line bundles becomes trivial, thus affording the use of coordinates.

\begin{lemma}\label{lemma:pullback_hyperplane_section}
$\mathbf{q}^*\sO_{\bP_S(\mathscr{V})^{(1/S)}}(1)\cong \sO_\mathbf{P}(1)$.
\end{lemma}
\begin{proof} 
By the projection formula, for any $s\in S$ we have
        $$\left(
        \mathbf{q}^*\sO_{\bP_S(\mathscr{V})^{(1/S)}}
        (1)\right)^2
        \cdot \mathbf{P}_s
        =
        \deg(\mathbf{q})\cdot
        \sO_{\bP_S(\mathscr{V})^{(1/S)}}(1)^{2}\cdot \bP_{k(s)}(\mathscr{V}\otimes k(s))^{(1/k(s))}
        =2.$$
On the other hand we have
        $$\sO_\mathbf{P}(1)^2\cdot \mathbf{P}_s
        =\sO_\mathbf{Q}(1)^2\cdot \sO_\mathbf{Q}(\mathbf{P})\cdot \mathbf{Q}_s
        =2.$$
Using the description of $\Pic(\mathbf{P})$ given above, we deduce that $\mathbf{q}^*\sO(1)\cong \sO_\mathbf{P}(1)\otimes \pi^*\sD$ for some $\sD\in \Pic(S)$. To determine $\sD$, we restrict to the vertex section $\upsilon_S$. The homogeneous ideal sheaf of $\upsilon_S\subset \mathbf{Q}$ is generated by $\mathscr{L}_1^2$, $\mathscr{L}_2^2$ and $\mathscr{L}$, 
so the section $S\cong \upsilon_S\hookrightarrow \mathbf{Q}$ is defined by the projection on the last summand
$\mathscr{S}_1\twoheadrightarrow \mathscr{N}^2$ and it follows that $\sO_\mathbf{Q}(1)|_{\upsilon_S}=\mathscr{N}^2$. Similarly, if $\overline{\upsilon}_S\subset \mathbb{P}_S(\mathscr{V})^{(1/S)}$ is the image of $\upsilon_S$, then $\sO(1)|_{\overline{\upsilon}_S}=\mathscr{N}^2$. As $\upsilon_S\to \overline{\upsilon}_S$ is an $S$-isomorphism, we obtain that 
$\mathbf{q}^*\sO(1)|_{\upsilon_S}=\mathscr{N}^2$. Therefore $\sD\cong \sO_S$ and the statement follows.
\end{proof}

The morphism $\mathbf{q}$ is purely inseparable of height one, so by the Jacobson's correspondence it corresponds to a $1$-foliation $\sF\subset T_{\mathbf{P}/k}$ \cite[Theorem 2.5.12]{Posva_Singularities_quotients_by_1_foliations}. 

\begin{lemma}\label{lemma:relative_foliation}
$\sF\cong \sO_\mathbf{P}(1)\otimes \pi^*\mathscr{L}^{-1}$.
\end{lemma}
\begin{proof}
First, let us describe $\sF$ locally over $S$. Let $U\subset S$ be an open sub-scheme where $\mathscr{L}_1,\mathscr{L}_2$ and $\mathscr{N}$ are trivial, and write $\mathbf{P}_U=\mathbf{P}\times_S U$. Choose generating sections $x_1\in \mathscr{L}_1(U)$, $x_2\in \mathscr{L}_2(U)$ and $x_4\in \mathscr{N}(U)$. Then $x_3=x_1\otimes x_2$ generates $\mathscr{L}_{U}$, and 
        $$\mathscr{S}_{U}/\mathscr{I}_{U}\cong 
        \sO_{U}[X_1,X_2,X_3,X_4]/
        (X_3^2-X_1X_2)$$
where $X_1$ represents the generator $x_1^2$ of $\mathscr{L}_1^2(U)$ placed in degree $1$ (\footnote{
It would be more consistent to name the homogeneous degree one coordinates $X_1^2,X_2^2,X_3,X_4^2$, but for the sake of readability of the proof we drop the squares.
}),
etc.
It is clear that $\mathbf{q}_{U}$ is the infinitesimal quotient by the multiplicative $\sO_{U}$-linear derivation $\partial=X_3 \partial_{X_3}\in \Gamma(\mathbf{P}_U,T_{\mathbf{P}_U/k})$. Hence $\sF|_{\mathbf{P}_{U}}$ is the saturation of $\sO\cdot \partial$ inside $T_{\mathbf{P}_{U}/k}$. 

In order to describe $\sF$ in terms of better-known sheaves, let us look at the dualized Euler sequence \cite[II, Example 8.20.1]{Hartshorne_Algebraic_Geometry} for $\mathbf{Q}_U$,
        $$0\to \sO_{\mathbf{Q}_U}\overset{i'}{\longrightarrow} 
        \sO_{\mathbf{Q}_U}(1)^{\oplus 4}
        \overset{r'}{\longrightarrow} T_{\mathbf{Q}_U/k}\to 0$$
which we can describe as follows. Let $X_1',\dots,X_4'$ be homogeneous coordinates on $\mathbf{Q}_U$, such that each $X_i'$ restricts to $X_i$ on $\mathbf{P}_U$. Take four local sections $f_i\in \Gamma(V,\sO(1))$: since $\sO(1)$ is globally generated, we can write
        $$f_i=\sum_{j=1}^4 s_{ij}X_j',
        \quad s_{ij}\in \sO_{\mathbf{Q}_U}(V).$$
Then the map $r'$ is given by
        $$r'(f_1,\dots,f_4)=\sum_{i=1}^4\sum_{j=1}^4 s_{ij}X_j'\partial_{X_i'}
        \ \in \Gamma(V, T_{\mathbf{Q}_U/k}).$$
The map $i'$ is given by $i'(1)=(1,\dots,1)$, in other words by the inclusion of the Euler vector field. The vector field $\partial'=X_3'\partial_{X_3'}$ is given by a global section $\partial'\colon \sO\to \sO(1)^{\oplus 4}$ with image contained in the third summand (the one corresponding to $\partial_{X_3'}$). 

Restricting onto $\mathbf{P}_U$, we find the diagram
        $$\begin{tikzcd}
        && \sO \arrow[d, hook, "\partial'|_{\mathbf{P}_U}"] & 
        T_{\mathbf{P}_U/k} \arrow[d, hook]\\
        0 \arrow[r] & \sO \arrow[r, "i"] &
        \sO_{\mathbf{P}_U}(1)^{\oplus 4} \arrow[r, "r"] &
        T_{\mathbf{Q}_U/k}|_{\mathbf{P}_U} \arrow[r] 
        & 0.
        \end{tikzcd}$$
Since $\partial'$ sends the ideal of $\mathbf{P}_U\subset \mathbf{Q}_U$ to itself (recall that we are in characteristic $2$), we obtain that
$\partial'|_{\mathbf{P}_U}=\partial$ and that $r(\partial)\in T_{\mathbf{P}_U/k}$. The saturation of the image of $\partial\colon \sO\to \sO(1)^{\oplus 4}$ is the whole third summand, and its intersection with the image of $i$ is trivial. So we obtain that $\sF_U$ is isomorphic to the third summand of $\sO_{\mathbf{P}_U}(1)^{\oplus 4}$, seen as a sub-sheaf of $T_{\mathbf{P}_U/k}$ via $r$.

The same analysis globalizes over $S$: the main difference is that we must use the dualized relative Euler sequence \cite[III, Exercise 8.4]{Hartshorne_Algebraic_Geometry} for the structural morphism $f\colon \mathbf{Q}\to S$,
    $$0\to \sO_\mathbf{Q}\to 
    f^*(\mathscr{S}^\vee)\otimes \sO_\mathbf{Q}(1)
    \to T_{\mathbf{Q}/S}\to 0.$$
Since $f^*\mathscr{S}^\vee(1)$ decomposes as 
$f^*\mathscr{L}_1^{-2}(1)\oplus f^*\mathscr{L}_2^{-2}(1)\oplus f^*\mathscr{L}^{-1}(1)\oplus f^*\mathscr{N}^{-2}(1)$, and since the local derivations $X_3\partial_{X_3}$ live inside the third summand, we find that $\sF$ is isomorphic to $f^*\mathscr{L}^{-1}(1)$, as claimed.
\end{proof}

These considerations allow us to compare the canonical sheaves of $\mathbf{P}$ and $\bP_S(\mathscr{V})^{(1/S)}$:

\begin{proposition}\label{lemma:can_div_qt}
We have \emph{(\footnote{The tensor product in parenthesis can be simplified further using the relative dualized Euler sequence for $\bP(\mathscr{V})^{(1/S)}\to S$, but this form will be the most useful for us.})}:
    $$\omega_\mathbf{P}\cong \mathbf{q}^*\left(
    \omega_{\bP_S(\mathscr{V})^{(1/S)}}\otimes 
    \sO_{\bP_S(\mathscr{V})^{(1/S)}}(1)
    \right)
    \otimes \pi^*\mathscr{L}^{-1}.$$
\end{proposition}
\begin{proof}
By \cite[Proposition 2.5.14]{Posva_Singularities_quotients_by_1_foliations}
we have
$\omega_\mathbf{P}\cong q^*\omega_{\bP_S(\sV)^{(1/S)}}\otimes \sF$. So using \autoref{lemma:pullback_hyperplane_section} and \autoref{lemma:relative_foliation} we find the desired formula.
\end{proof}

Let us also note the following:

\begin{proposition}\label{prop:action_on_family_of_cones}
There is a $\mu_{2,S}$-action on $\mathbf{P}$ such that $\mathbf{q}\colon \mathbf{P}\to \bP_S(\mathscr{V})^{(1/S)}$ is the geometric quotient.
\end{proposition}
\begin{proof}
We give a $\bZ/2$-graded ring structure to $\mathscr{S}$ by declaring the elements of $\mathscr{L}$ to be of degree $1$, and the elements of $\mathscr{L}_1^2,\mathscr{L}_2^2$ and $\mathscr{N}^2$ to be of degree $0$. The generators of the ideal $\mathscr{I}$ are of degree $0$, so the grading descends to $\mathscr{S}/\mathscr{I}$. As in \autoref{lemma:grading_gives_mu_2_action}, one sees that it defines an action of $\mu_{2,S}$ on $\mathbf{P}$, and it is easy to check that $\mathbf{q}$ is the geometric quotient.

The global derivation on $\mathbf{P}$ that is given by the $\mu_{2,S}$-action is obtained as follows. Using \autoref{lemma:relative_foliation} we have
        $$
        \pi_*\sF=\pi_*(\pi^*\mathscr{L}^{-1}\otimes \sO_\mathbf{P}(1))=
        \mathscr{L}^{-1}\otimes \pi_*\sO(1)
        =\mathscr{L}^{-1}\otimes \mathscr{S}_1
        $$
and the latter has an $\mathscr{L}^{-1}\otimes \mathscr{L}$ summand, hence a distinguished non-zero global section corresponding to $1$. This global section is the global derivation $\boldsymbol{\partial}\in \Gamma(\mathbf{P},\sF)$ gluing the local derivations $\partial=X_3\partial_{X_3}$. Since $\partial^2=\partial$ locally, we have $\boldsymbol{\partial}^2=\boldsymbol{\partial}$ globally.
\end{proof}


\subsection{Adapted Weierstrass models of quasi-elliptic curves}\label{section:Proj_embeddings_Weierstrass_models}
Let $k$ be an algebraically closed field of positive characteristic, and let $K$ be the function field of a regular proper connected $k$-curve $B$. We fix $E$ a quasi-elliptic curve over $K$ with a specified $K$-point $\mathfrak{e}$, and let $(\pi\colon \mathbf{E}\to B, \mathfrak{E})$ be a Weierstrass model of $(E/K,e)$ over $B$. 

We recall some facts from \autoref{section:appendix_Weierstrass_models}. The sheaf $R^1\pi_*\sO_\mathbf{E}=\sL$ is a line bundle. There is a $B$-projective embedding 
        $$\mathbf{E}\hookrightarrow
        \bP_B(\pi_*\sO_\mathbf{E}(3\mathfrak{E}))
        \cong \bP_B(\pi_*\sO_\mathbf{E}(3\mathfrak{E})\otimes \sL^{-2})$$
as a relative cubic hypersurface. There is a flag of vector bundles
        \begin{equation}\label{eqn:flag_vector_bdl}
        \sO_B\subset \pi_*\sO_\mathbf{E}(2\mathfrak{E})
        \subset \pi_*\sO_\mathbf{E}(3\mathfrak{E})
        \end{equation}
with successive quotients $\sL^2$ and $\sL^3$. If this flag is split, we say that $\pi\colon (\mathbf{E},\mathfrak{E})\to B$ is a split Weierstrass model (\autoref{def:split_Weierstrass_model}).
Since $E$ is quasi-elliptic, we can choose local generators
$1,x_U,y_U$ of $\pi_*\sO(3\mathfrak{E})_U$ such that $\mathbf{E}_U$ is defined by the cubic equation 
    \begin{equation}\label{eqn:local_Weierstrass_simplified_1}
            y_U^2+x_U^3+a_2^Ux^2_U+a_4^Ux_U+a_6^U=0,
        \end{equation}
see \cite[p. 401]{Cossec_Dolgachev_Liedtke_Enriques_surfaces_I}.
Moreover $a_4^U$ or $a_6^U$ is not a square in $\sO_{B}(U)$: this is equivalent to $E$ being regular.

Assume that our Weierstrass model is split. Choose a splitting of \autoref{eqn:flag_vector_bdl}: we get a global Weierstrass equation $s_\mathbf{E}\in \Sym^3(\sL^{-2}\oplus \sO\oplus \sL)$ for $\mathbf{E}$.
Any of these global equations gives a cubic equation for $E/K$ placing $\mathfrak{e}$ at infinity. 

Not all cubic equations for $(E,\mathfrak{e})$ arise from a single split Weierstrass model. 
The reason is simple: over the generic point of $B$, i.e.\ over the field $K$, we are free to make \emph{any} substitution $x\rightsquigarrow x+\alpha$, $y\rightsquigarrow y+\beta x+\gamma$ with $\alpha,\beta,\gamma\in K$. On the other hand, changing a local Weierstrass equation \emph{while keeping the condition that it comes from a splitting of \autoref{eqn:flag_vector_bdl}} amounts to change the splitting, which by \autoref{lemma:set_of_splittings} imposes that
$\alpha\in H^0(B,\sL^{-2})$, $\beta\in H^0(B, \sL^{-1})$ and $\gamma\in H^0(B,\sL^{-3})$. 

Nevertheless, if we are ready to change the Weierstrass model then we can realize any cubic equation for $E$, as we explain below:

\begin{proposition}\label{prop:adapted_split_model_exists}
Let $\phi\colon E\cong V(Y^2Z+X^3+aXZ^2+bZ^3)\subset \bP^2_K$ be a $K$-isomorphism sending $\mathfrak{e}$ to $[0:1:0]$. Then there exists a split Weierstrass model $\pi\colon (\mathbf{E},\mathfrak{E})\to B$ and a choice of splitting of \autoref{eqn:flag_vector_bdl} which induces the isomorphism $\phi$ over the function field of $B$. Moreover, we may assume that $\deg R^1\pi_*\sO_\mathbf{E}$ is even.
\end{proposition}
\begin{proof}
To start with, let $L$ be any Weil divisor on $B$ of even degree satisfying
        $$L\leq \sum_{p\in B(k)} \min\left\{0, \lfloor \ord_p(a)/4\rfloor, \lfloor \ord_p(b)/6\rfloor\right\}
        \cdot [p],$$
and set $\mathscr{L}=\sO_B(L)$. Then by construction $a\in H^0(B,\mathscr{L}^{-4})$ and $b\in H^0(B,\mathscr{L}^{-6})$, under the natural embedding of $\sL$ inside the sheaf of rational functions of $B$. 
Choose a trivializing open cover $\{U_\alpha\}$ for $\mathscr{L}$, with corresponding transition functions $\{\varphi_{\alpha\beta}\}$. Thanks to \autoref{lemma:maps_line_bundles}, we can find sections $a_\alpha,b_\alpha\in \sO_B(U_\alpha)$ 
such that $\varphi^4_{\alpha\beta}a_\beta=a_\alpha$ and 
$\varphi^6_{\alpha\beta}b_\beta=b_\alpha$ on $U_{\alpha\beta}$, and such that $(a_\alpha)=a\colon \mathscr{L}^4\to \sO_B$ and 
$(b_\alpha)=b\colon \mathscr{L}^6\to \sO_B$. 

Consider the local homogeneous cubic equations
$s_\alpha=Y^2_\alpha Z_\alpha+X^3_\alpha+a_\alpha X_\alpha Z_\alpha^2+b_\alpha Z_\alpha^3$. 
If we regard $X_\alpha$, $Y_\alpha$ and $Z_\alpha$ as local generators of $\sL^{2}$, $\sL^{3}$ and $\sO_B$ respectively, so that they change as $\varphi^{2}_{\alpha\beta}X_\beta=X_\alpha$, 
$\varphi^{3}_{\alpha\beta}Y_\beta=Y_\alpha$ and $Z_\beta=Z_\alpha$ on overlaps. Hence $s_\alpha=\varphi_{\alpha\beta}^6s_\beta$, so by \autoref{lemma:maps_line_bundles} these local equations glue into a map $s\colon \mathscr{L}^6\to \Sym^3(\sO\oplus \mathscr{L}^2\oplus \mathscr{L}^3)$. 
This gives a global section of $\mathcal{V}=\Sym^3(\sO\oplus \mathscr{L}^2\oplus \mathscr{L}^3)\otimes \mathscr{L}^{-6}$, which cuts out a relative cubic hypersurface
$\mathbf{E}\subset \bP_B(\mathcal{V})$: over $U_\alpha$, it is isomorphic to the cubic cut out by $s_\alpha$. Let $\pi\colon \mathbf{E}\to B$ be the structural morphism. 
Let $\mathfrak{E}\subset \mathbf{E}$ be the closed sub-scheme whose homogeneous ideal is generated, over $U_\alpha$, by $X_\alpha$ and $Z_\alpha$: then $\mathfrak{E}$ is a section $\pi$. We claim that $\pi\colon (\mathbf{E},\mathfrak{E})\to B$ is the split Weierstrass model we are looking for.

Clearly $\mathfrak{E}$ is Cohen--Macaulay and flat over $B$. By construction, the general fiber $\mathbf{E}\otimes_B K$ is isomorphic to $E$, hence it is regular. If $u\in U_\alpha$ is a closed point, then
$\mathbf{E}_u\cong V(Y^2Z+X^3+a_\alpha(u)XZ^2+b_\alpha(u)Z^3)$, which is an irreducible and generically reduced cubic thanks to the $Y^2Z$ and $X^3$ terms. So $\mathbf{E}$ is $S_2+R_1$, i.e.\ normal. Since $\mathfrak{E}$ is a relative regular Cartier divisor, we get that $\pi$ is smooth in a neighbourhood of $\mathfrak{E}$. 

The vector bundle $\pi_*\sO_\mathbf{E}(2\mathfrak{E})$ is generated over $U_\alpha$ by $1$ and $X_\alpha/Z_\alpha$. Using \autoref{lemma:maps_line_bundles}, we see that the collection $(X_\alpha)$ defines a splitting of the exact sequence
        $$
        \begin{tikzcd}
        0 \arrow[r] & \sO_B \arrow[r] &
        \pi_*\sO(2\mathfrak{E})\arrow[r] &
        \mathscr{L}^2\arrow[r]\arrow[l, bend right, dotted] &
        0.
        \end{tikzcd}$$
Similarly, $(Y_\alpha/Z_\alpha)$ defines a section of the projection
$\pi_*\sO(3\mathfrak{E})\twoheadrightarrow \pi_*\sO(3\mathfrak{E})/\pi_*\sO(2\mathfrak{E})\cong \mathscr{L}^3$. 
Hence we have a splitting of \autoref{eqn:flag_vector_bdl}
and by construction the induced generic equation for $(\mathbf{E},\mathfrak{E})\otimes_B K$ as a sub-scheme of $\bP^2_K$, is the one defining $(\phi(E),[0:1:0])$.

Finally, the line bundle $R^1\pi_*\sO_\mathbf{E}$ is uniquely determined up to isomorphism by the graded pieces of the flag \autoref{eqn:flag_vector_bdl}, so we find that $R^1\pi_*\sO_\mathbf{E}\cong \mathscr{L}$ has even degree.
The proof is complete.
\end{proof}

\section{Embedded normalizations}\label{section:normalization_curves}
In this section we use the method of \autoref{section:WPS} to construct embedded normalizations of the curves of \autoref{HS_thm}, starting from a projective embedding of their first Frobenius twist.

\begin{notation}
Let $K$ be a field extension of $k$ such that $\mathrm{trdeg}_kK=1$. 
We let $C$ be a $K$-curve as in \autoref{HS_thm}, and we assume that $C$ has a $K$-point $\mathfrak{p}$.
Let $E$ be the normalization of $C^{(1/K)}$: then $E$ is a quasi-elliptic curve over $K$ and the image of $\mathfrak{p}$ is a $K$-rational point $\mathfrak{e}\in E(K)$.
\end{notation}

\subsection{Embedded normalizations for curves of type (i)}\label{section:embedded_normaliz_I}
In this sub-section, we assume that $C$ is of type $(i)$, 
cf.\ \autoref{terminology:curve_type}.

\begin{lemma}\label{lemma:function_field_ext_case_i}
There exist homogeneous coordinates $X$, $Y$ and $Z$ of $\bP^2_K$ such that 
        $$E\cong V(ZY^2+X^3+a^2XZ^2+bZ^3)\subset \bP^2_K,
        \quad a\in K, \
        b\in K\setminus K^2, \quad 
        \mathfrak{e}=[0:1:0].$$      
Moreover, if we let $x=X/Z$ and $y=Y/Z$, so that $K(E)=\Frac\left( \frac{K[x,y]}{y^2+x^3+a^2x+b}\right)$, it holds that 
$K(C)=K(E)[z]/(z^2+y)$.
\end{lemma}
\begin{proof}
Let $F=K(C)$ be the function field of $C$. The projective embedding $C\subset \bP^2_K$ of \autoref{HS_thm} shows that it is generated over $K$ by two rational functions $x$ and $y$ which satisfy a relation
    $y^4 + a' + x + b' x^2 + c' x^4 = 0$ 
with coefficients in $K$, such that $c'\notin K^2$. 
The non-smooth point is at infinity (cf.\ \cite[Theorem 4.3]{Hilario_Stoehr_Fibration_plane_quartics}).
There is a $K$-rational point $\mathfrak{p}$, which cannot be the point at infinity since it is regular and thus smooth: so $x$ and $y$ are regular at $\mathfrak{p}$.
Let us make the linear change of coordinate $x\rightsquigarrow x+x(\mathfrak{p})$, $y\rightsquigarrow y+y(\mathfrak{p})$ so that $x$ and $y$ vanish at $\mathfrak{p}$. Note that this does not change the form of the equation, nor that $c'\notin K^2$, and that the constant term becomes $a'=0$. 

Next, define $x':= 1/x$, $y':= y/x$ and $z':=y'^2$, and let $F_1$ be the function field of $E$ over $K$. With the affine coordinates $x'$ and $y'$, the point $\mathfrak{p}$ is now at infinity. The field $F=F_1(y')$, and $F_1$ is generated by $x'$ and $z'$ over $K$ \cite[Remark 3.4]{Hilario_Stoehr_Fibration_plane_quartics}. As $z'^2 = x'^3 + b' x'^2 + c'$, we obtain the affine model $y^2+x^3+b'x^2+c'$ for $E$, and the image $\mathfrak{e}\in E$ of $\mathfrak{p}$ is the point at infinity. The regularity of the projective completion of $V(y^2+x^3+b'x^2+c')$ follows from $c'\notin K^2$. Substituting $x$ by $x+b'$ gives the desired affine model of $E$, while leaving $\mathfrak{e}$ at infinity. 
\end{proof}

\begin{remark}\label{rmk:generic_choice_of_coordinates}
The point $\mathfrak{e}$ an inflection point of the embedding $E\hookrightarrow\bP^2_K$ given in \autoref{lemma:function_field_ext_case_i}, as the scheme-theoretic intersection of $E$ with $V(Z)$ is equal to $3\mathfrak{e}$. So the embedding is recovered by the linear system $|3\mathfrak{e}|$; the homogeneous coordinates $Z,X,Y$ of $\bP^2_K$ correspond to appropriate global sections $1\in H^0(E,\sO_E)$, $x\in H^0(E,\sO(2\mathfrak{e}))$ and $y\in H^0(E,\sO(3\mathfrak{e}))$ respectively.
\end{remark}

\autoref{lemma:function_field_ext_case_i} shows that $C$ is the normalization of $E$ inside the finite function field extension $K(E)[\sqrt{y}]$. Our goal is to extract $\sqrt{y}$ globally on $\bP^2_K$ and take the preimage of $E$, to obtain a model of $C$.

We introduce some notations.
Let $(\bP^2_K)^{(-1/K)}=\Proj K[X^{1/2},Y^{1/2},Z^{1/2}]$, 
endowed with a projective morphism $(\bP^2_K)^{(-1/K)}\to \bP^2_K$ given by the graded inclusion 
    $$K[X,Y,Z]\hookrightarrow K[X^{1/2},Y^{1/2},Z^{1/2}], \quad 
    X=(X^{1/2})^2, \text{ etc.}$$ 
This notation reflects the fact that the morphism $(\bP^2_K)^{(-1/K)}\to \bP^2_K$ is the $K$-linear Frobenius of $(\bP^2_K)^{(-1/K)}$. 

We let $\mu_{2,K}$ act on $(\bP^2_K)^{(-1/K)}$ as follows: $X^{1/2}$ has degree $1$, while $Y^{1/2}$ and $Z^{1/2}$ have degree $0$ (see \autoref{section:mu_2_qt}). We want to extract a square root of $y=Y/Z$, so this choice is guided by \autoref{prop:description_mu_2_qt}. Consider the morphism 
        $$q\colon P=(\bP^2_K)^{(-1/K)}/\mu_2\longrightarrow \bP^2_K$$
given by \autoref{prop:description_mu_2_qt}, and let $C'=q^{-1}(E)\to E$ be the induced finite cover of $E$.

\begin{lemma}\label{lemma:partial_normalization_i}
The curve $C'$ is integral and birational to $C$ over $K$. Moreover, $C'$ has a unique singular point $\mathfrak{p}'$ which is a regular $K$-point of $P$ and is the unique point mapping to $\mathfrak{e}$.
\end{lemma}
\begin{proof}
We use the local description of $q$ given in \autoref{prop:description_mu_2_qt}, with the identifications $X=C$, $Y=A$ and $Z=B$. Notice that $E\cap D_+(Z)$ and $E\cap D_+(Y)$ is an affine open cover of $E$, so it suffices to look at what happens over the charts $D_+(Z)$ and $D_+(Y)$.
    \begin{itemize}
        \item We have $D_+(Z)\cong\bA^2$ with global coordinates $x=X/Z$ and $y=Y/Z$, so $E\cap D_+(Z)\cong V(y^2+x^3+a^2x+b)$. Moreover $q^{-1}D_+(Z)\to D_+(Z)$ is given by 
                $$q\colon \bA^2_{x,w}\to \bA^2_{x,y}, \quad 
                q^*x=x, \ q^*y=w^2.$$
        Hence 
        $$C'\cap q^{-1}D_+(Z)\cong V(w^4+x^3+a^2x+b)\subset \bA^2_{x,w}.$$
        This description, together with \autoref{lemma:function_field_ext_case_i}, implies that $K(C')=K(E)[z]/(z^2+y)$. So by \cite[0552]{Stacks_Project} we see that $C'$ is birational to $C$ over $K$. 

        We claim that $C'\cap q^{-1}D_+(Z)$ is regular: we apply the Jacobian criterion over $k$. If $\partial\in \Der(K/k)$ generates the module of $k$-derivations of $K$, then $C'\cap q^{-1}D_+(Z)$ is regular if and only if $x^2+a^2$ and $\partial(b)$ do not vanish simultaneously at any point. This holds because $\partial(b)\neq 0$ as $b\notin K^2$.

        \item Similarly, we have $D_+(Y)\cong\bA^2$ with global coordinates $u=X/Y$ and $v=Z/Y$, so $E\cap D_+(Y) \cong  V(v+u^3+a^2uv^2+bv^3)$. Moreover $q^{-1}D_+(Y)\to D_+(Y)$ is given by 
                $$q\colon \bA^2_{u,t}\to \bA^2_{u,v},
                \quad q^*u=u, \ q^*v=t^2.$$
        Hence 
        $$C'\cap q^{-1}D_+(Y)\cong V(t^2+u^3+a^2ut^4+bt^6)\subset \bA^2_{u,t}.$$
        By the Jacobian criterion, the singular points of $C'\cap q^{-1}D_+(Y)$ are those where $u^2 + a^2 t^4$ and $\partial(b)t^6$ simultaneously vanish. As $\partial(b)\neq 0$, there is only one such point, given by $\mathfrak{p}'=(u=0,t=0)$. This is clearly a regular $K$-point of $P$, and the unique point of $C'$ above $\mathfrak{e}$.
        \hfill \qedhere
    \end{itemize}
\end{proof}

\begin{remark}\label{rmk:sing_section_non_inv}
The proof shows that the ideal of the preimage of $\mathfrak{e}$ in 
$C'$ is $V(u,t^2(1+bt^4))$: so $\mathfrak{e}$ pullbacks to $2\mathfrak{p}'$ under $C'\to E$.
\end{remark}

\begin{lemma}\label{lemma:blow_up_to_normalize}
The strict transform of $C'$ on $\Bl_{\mathfrak{p}'}P$ is $K$-isomorphic to $C$. The $K$-point $\mathfrak{p}$ on $C$ is the unique one that maps to $\mathfrak{p}'$.
\end{lemma}
\begin{proof}
Since $C'$ is birational to $C$ and proper over $K$, it suffices to check that the strict transform of $C'$ on the blow-up is regular. 
To check that, we can replace $P$ by $q^{-1}D_+(Y)\cong \bA^2_{u,t}$ to prove the statement. In this situation, $C'$ is the hypersurface defined by $f=t^2+u^3+a^2ut^4+bt^6$ and $\{\mathfrak{p}'\}=V(u,t)$.

There are two blow-up charts. The first one is given by $\bA^2_{\bar{u},\bar{t}}\to \bA^2_{u,t}$ with $u=\bar{u}\bar{t}$ and $t=\bar{t}$, and exceptional locus $(\bar{t}=0)$. Since $f=\bar{t}^2(1+\bar{u}^3\bar{t}+a^2\bar{u}\bar{t}^3+b\bar{t}^4)$ we see that the strict transform of $C'$ does not meet $(\bar{t}=0)$, so the strict transform of $C'$ is regular on this chart.

The other chart is given by $\bA^2_{\tilde{u},\tilde{t}}\to \bA^2_{u,t}$ with $u= \tilde{u}$ and $t=\tilde{u}\tilde{t}$, and exceptional locus $(\tilde{u}=0)$. We have $f=\tilde{u}^2(\tilde{t}^2+\tilde{u}+
a^2\tilde{u}^3\tilde{t}^4+b\tilde{u}^4\tilde{t}^6)$. Therefore the strict transform of $C'$ on this chart is given by $V(\tilde{t}^2+\tilde{u}+
a^2\tilde{u}^3\tilde{t}^4+b\tilde{u}^4\tilde{t}^6)$. The Jacobian criterion shows that the singular points are those where
$1+a^2\tilde{u}^2\tilde{t}^4$ and $\partial(b)\tilde{u}^4\tilde{t}^6$ simultaneously vanish, and so the strict transform of $C'$ is everywhere regular. The unique point on $V(\tilde{t}^2+\tilde{u}+
a^2\tilde{u}^3\tilde{t}^4+b\tilde{u}^4\tilde{t}^6)$ that maps to $(u=0,t=0)$ is $(\tilde{u}=0,\tilde{t}=0)$.
\end{proof} 

\begin{remark}\label{rmk:multiplicity_at_blowup}
The proof shows that $\mult_{\mathfrak{p}'}C'=2$, and that the intersection of $C$ with the exceptional divisor of $\Bl_{\mathfrak{p}'}P\to P$ is equal to $2\mathfrak{p}$. Notice also that $\mathfrak{p}'$ is \emph{not} Cartier in $C'$; but $2\mathfrak{p}'$ is Cartier, and its pullback to $C$ is equal to $2\mathfrak{p}$.
\end{remark}

The following diagram summarizes the construction:
        \begin{equation}\label{eqn:generic_construction}
        \begin{tikzcd}
            & \Bl_{\mathfrak{p}}P \arrow[d] & C \arrow[l, hook']
            \arrow[d, "\text{bir}"]
            & \{\mathfrak{p}\} \arrow[d] \arrow[l, hook'] \\
            (\bP^2_K)^{(-1/K)} \arrow[r, "\bullet/\mu_2"] & 
            P \arrow[d, "q"] & C' \arrow[l, hook'] \arrow[d]
            & \{\mathfrak{p}'\} \arrow[d] \arrow[l, hook']\\
            & \bP^2_K & E \arrow[l, hook']
            & \{\mathfrak{e}\} \arrow[l, hook']
        \end{tikzcd}
        \end{equation}

\subsection{Embedded normalization for curves of type (ii)}\label{section:embedded_normaliz_II}
In this sub-section, we assume that $C$ is of type $(ii)$.
The constructions and proofs will be similar to the ones of \autoref{section:embedded_normaliz_I}.

\begin{lemma}\label{lemma:function_field_ext_case_ii}
There exists homogeneous coordinates $X$, $Y$ and $Z$ of $\bP^2_K$ such that 
        $$E\cong V(X^3+Y^2Z+c^2Z^3+d^2X^2Z+aXZ^2)\subset\bP^2,
        \quad a,c,d\in K,\ a\notin K^2, \ c\neq 0,
        \quad \mathfrak{e}=[0:1:0].$$
Moreover, if we let $x=X/Z$ and $y=Y/Z$ so that 
$K(E)=\Frac \left(\frac{K[x,y]}{x^3+y^2+d^2x^2+ax+c^2}\right)$, 
it holds that $K(C)=K(E)[z]/(z^2+xy)$.
\end{lemma}
\begin{proof}
It is easier to start with the projective embedding of $C$ given by the \cite[Theorem 3.1.(ii)]{Hilario_Stoehr_Fibration_plane_quartics}, given by the two equations
$\tilde{z}^4=a_0+\tilde{x}+a_2\tilde{x}^2$ and $\tilde{y}^2=c_0+c_1\tilde{x}+\tilde{z}+c_2\tilde{z}^2$
with coefficients $a_i,c_i\in K$ where $a_2\notin K^2$ and $c_1\neq 0$ (see the proof of \cite[Theorem 4.3.(ii)]{Hilario_Stoehr_Fibration_plane_quartics}). 
The functions $\tilde{x}$, $\tilde{y}$ and $\tilde{z}$ all have a unique pole at the non-smooth point. So they are all regular at the $K$-point $\mathfrak{p}$. Replacing $\tilde{x}$ by $\tilde{x}+\tilde{x}(\mathfrak{p})$, we may assume that $\tilde{x}$ vanishes at $\mathfrak{p}$. Then $a_0=\tilde{z}(\mathfrak{p})^4\in K^4$, and replacing $\tilde z$ by $\tilde{z}+a_0^{1/4}$ we may assume that $a_0=0=\tilde{z}(\mathfrak{p})$. Similarly, we achieve $c_0=0=\tilde{y}(\mathfrak{p})$. This does not change $c_1\neq 0$ nor $a_2\notin K^2$.

Next, put $y'=\tilde{y}/\tilde{x}, w'=\tilde{z}^2/\tilde{x}$ and $z'=\tilde{z}/\tilde{x}$. 
In the affine coordinates $y',w',z'$, the point $\mathfrak{p}$ is now at infinity.
By \cite[Remark 3.4]{Hilario_Stoehr_Fibration_plane_quartics} we have
    $F_1|K = K(z',w')$,    where $z'^2 = w'^3 + a_2 w'$,
    and
    $F = F_1(y')$,    where $y'^2 = (c_1 + z' + c_2 w' ) (a_2 + w'^2)$.
The projective model of $V(z'^2+w'^3+a_2w')$ is regular since $a_2\notin K^2$: so it is equal to $E$, with the image $\mathfrak{e}$ at infinity. To obtain the statement, notice that in $K(C)$ we have
        $$y'^2=\frac{z'^2}{w'}(c_1+z'+c_2w')$$
and therefore $K(C)\cong K(E)[z]/(z^2+w'(c_1+z'+c_2w'))$. Let $x=w'$ and $y=c_1+z'+c_2w'$, the homogeneous equation of $E$ transforms accordingly and we have the presentation $K(C)\cong K(E)[z]/(z^2+xy)$.
\end{proof}

Let $\mu_2$ act on $(\bP^2_K)^{(-1)}$ as follows: $Z^{(-1)}$ has weight $1$, while $X^{(-1)}$ and $Y^{(-1)}$ have weight $0$. We have an induced morphism 
        $$q\colon P=(\bP^2_K)^{(-1)}/\mu_2\longrightarrow \bP^2_K$$
and we let $C'=q^{-1}E\to E$ be the finite induced cover of $E$.

\begin{lemma}\label{lemma:partial_normalization_ii}
The curve $C'$ has a unique singular point $\mathfrak{q}'$ which is a regular $K$-point of $P$.
\end{lemma}
\begin{proof}
We use the description of $q$ given in \autoref{prop:description_mu_2_qt}. Note that $E$ is contained in $D_+(Z)\cup D_+(Y)$.

We have $D_+(Z)\cong \bA^2$ with global coordinates $x=X/Z$ and $y=Y/Z$. 
Moreover $q^{-1}D_+(Z)\cong \Spec K[x,y,s]/(s^2+xy)$ with morphism to $D_+(Z)$ given by the inclusion of $K[x,y]$. Therefore
        $$C'\cap q^{-1}D_+(Z)\cong V(y^2+x^3+d^2x^2+ax+c^2)\subset \Spec K[x,y,s]/(s^2+xy).$$
By the Jacobian criterion, we see that $C'\cap q^{-1}D_+(Z)$ is singular at those points where the rank of the matrix
        $$\begin{pmatrix}
        y & x & 0 \\
        x^2+a & 0 & \partial(a)x
        \end{pmatrix}$$
is at most $1$. Since $\partial(a)\neq 0$, we see that $C'\cap q^{-1}D_+(Z)$ has a single singular point, located at $(x=0=s, y=c)$. Since $c\neq 0$, this is a regular $K$-point of $P$.

The other chart is $D_+(Y)\cong \bA^2$ with global coordinates $u=X/Y$ and $v=Z/Y$. 
We have $q^{-1}D_+(Y)\cong \bA^2_{t,v}$ and $q^{-1}D_+(Y)\to D_+(Y)$ is given by $q^*u=t^2$ and $q^*v=v$. Hence
        $$C'\cap q^{-1}D_+(Y)\cong V(t^6+v+c^2v^3+d^2t^4v+at^2v^2)\subset\bA^2_{t,v}.$$
Using the Jacobian criterion we find a unique singular point at $(t=0, v=1/c)$, which is the point that we have found on the other chart. 
\end{proof}

We highlight an important difference with Case $(i)$: the singular point $\mathfrak{q}'$ does \emph{not} lie over $\mathfrak{e}$. (The preimage $\mathfrak{p}'$ of $\mathfrak{e}$ is the regular point $t=0=v$ on the second chart.)

\begin{lemma}\label{lemma:blow_up_to_normalize_II}
The strict transform of $C'$ on $\Bl_{\mathfrak{q}'}P$ is regular. 
\end{lemma}
\begin{proof}
Consider the regular local ring $\sO$ of $\Spec K[x,y,s]/(s^2+xy)$ at $x=0=s$, $y=c$. A set of local parameters of $\sO$ is given by $s$ and $y+c$, since $x=s^2/y$ and in $y\in \sO^\times$. The equation of $C'$ at that point is given by 
    $$f=y^2+c^2+d^2x^2+x^3+ax
    =y^{-3}[y^3(y+c)^2+s^2(ay^2+d^2ys^2+s^4)], \quad
    y^3\in \sO^\times.$$
To show that the strict transform of $C'$ on $\Bl_{\mathfrak{q}'}P$ is regular, we may work \'{e}tale-locally at $\sO$. After applying the change of coordinates $y\mapsto y+c$, we reduce to show that the strict transform $C''$ of $C'=V(y^3f)\subset \bA^2_{y,s}$ on the blow-up of the origin is regular in a neighbourhood of the exceptional divisor.

The first blow-up chart is given by $y\mapsto \bar{y}$, $s\mapsto \bar{y}\bar{s}$. Then 
        $$y^3f=
        \bar{y}^2\left[ 
        (\bar{y}+c)^3+\bar{s}^2(
        a\bar{y}^2+ac^2+d^2\bar{y}^3\bar{s}^2+cd^2\bar{y}^2\bar{s}^2+\bar{y}^4\bar{s}^4
        )
        \right].$$
The equation of $C''$ on this blow-up chart is given by the expression in brackets.
The derivative of this expression with respect to $\bar{y}$ is $(\bar{y}+c)^2+d^2\bar{y}^2\bar{s}^4$: as $c\neq 0$, the vanishing locus of this function does not meet the exceptional divisor $V(\bar{y})$. Therefore this derivative is invertible in a neighbourhood of $C''\cap V(\bar{y})$, which shows that $C''$ is regular on this chart.

The second blow-up chart is given by $y\mapsto \tilde{y}\tilde{s}$, $s\mapsto \tilde{s}$. Then
        $$y^3f=
        \tilde{s}^2\left[ 
        (\tilde{y}\tilde{s}+c)^3\tilde{y}^2+ ac^2
        + \tilde{s}^2(
        a\tilde{y}^2+d^2\tilde{s}\tilde{y}+cd^2+\tilde{s}^2
        )
        \right].$$
The strict transform $C''$ is given by the equation in brackets. Its derivative with respect to $\tilde{s}$ is equal to $(\tilde{y}\tilde{s}+c)^2\tilde{y}^3+d^2\tilde{s}^2\tilde{y}$: we claim it does not vanish at $C''\cap V(\tilde{s})$. Indeed, the zero locus of this derivative intersects the exceptional divisor $V(\tilde{s})$ along $(\tilde{s}=0,c^2\tilde{y}^3=0)$. Since $c\neq 0$, this is the origin $\tilde{s}=0=\tilde{y}$, which does not belong to $C''$ as $ac^2\neq 0$. Therefore $C''$ is also regular on this chart.
\end{proof}

So in this second case, the construction of the embedded normalization can be summarized with the following diagram, where $\mathfrak{q}$ denotes the unique point of $C$ lying over $\mathfrak{q}'$:
    \begin{equation}\label{eqn:generic_construction_II}
        \begin{tikzcd}
            & \Bl_{\mathfrak{q}'}P \arrow[d] & C \arrow[l, hook']
            \arrow[d, "\text{bir}"]
            & \{\mathfrak{p},\mathfrak{q}\} \arrow[d] \arrow[l, hook'] \\
            (\bP^2_K)^{(-1/K)} \arrow[r, "\bullet/\mu_2"] & 
            P \arrow[d, "q"] & C' \arrow[l, hook'] \arrow[d]
            & \{\mathfrak{p}, \mathfrak{q}'\} \arrow[d] \arrow[l, hook']\\
            & \bP^2_K & E \arrow[l, hook']
            & \{\mathfrak{e}, \mathfrak{f}=q(\mathfrak{q}')\} \arrow[l, hook']
        \end{tikzcd}
    \end{equation}

\begin{remark}\label{rmk:generic_pullback_sections_II}
By inspecting the equations in the proofs above, we see that as Cartier divisor $\mathfrak{e}$ pullbacks to $2\mathfrak{p}$ on $C$. The point $\mathfrak{f}=q(\mathfrak{q}')\in E$ is contained in the affine chart $D_+(Z)$, where it is given by $x=0$, $y=c$. The unique point $\mathfrak{q}$ of $C$ above it is the reduced intersection of the strict transform of $C'$ with the exceptional divisor of the blow-up. With the notation of the proof of \autoref{lemma:blow_up_to_normalize_II}, on the first blow-up chart the schematic intersection is $K[\bar{s}]/(c+\bar{s}^2a)$. There are two cases:
    \begin{itemize}
        \item[$(\natural)$] If $ac\in K^2$, this is a non-reduced $K$-algebra of length $2$. In that case $\mathfrak{q}$ is a $K$-point and the Cartier divisor $\mathfrak{f}$ pullbacks to $2\mathfrak{q}$.
        \item[$(\flat)$] If $ac\notin K^2$, this is a purely inseparable extension of $K$ of degree $2$. In that case $\mathfrak{q}$ is a $K^{1/2}$-point and $\mathfrak{f}$ pullbacks to $\mathfrak{q}$.
    \end{itemize}
\end{remark}

\section{Finite covers of the Weierstrass models, I}\label{section:cover_Weierstrass_models_I}
We keep the notation introduced at the beginning of \autoref{section:normalization_curves}. 

\subsection{Set-up}\label{section:set_up_I}
We regard $K$ as the function field of a proper regular $k$-curve $B$. Moreover:

\begin{assumption}\label{assumption:split_top_part}
The curve $C$ belongs to the family $(i)$ of \autoref{HS_thm}. 
\end{assumption}

By \autoref{lemma:function_field_ext_case_i}, there exists a presentation
$E\cong V(ZY^2+X^3+a^2XZ^2+bZ^3)\subset \bP^2_K$ such that
$K(C)=K(E)[z]/(z^2+Y/Z)$.
Let us choose a split Weierstrass model $\pi\colon (\mathbf{E},\mathfrak{E})\to B$ of $(E,\mathfrak{e})/K$ which induces the above presentation over the generic point, and such that $\sL=R^1\pi_*\sO_\mathbf{E}$ has even degree: this is possible, by \autoref{prop:adapted_split_model_exists}.
Recall that $\deg\sL<0$ (\autoref{rmk:flag_is_split}).
Let $\sV=\pi_*\sO_\mathbf{E}(3\mathfrak{E})$; in what follows, we fix a splitting $\mathcal{V}=\sO_B\oplus\sL^2\oplus \sL^3$ inducing the above presentation of $E$.

\begin{lemma}\label{lemma:square_root_line_bdl}
There is a line bundle $\sN$ on $B$ such that $\sN^2\cong \sL$.
\end{lemma}
\begin{proof}
Choose a line bundle $\sM$ of degree $\deg(\sL)/2$. Then $\sL\otimes \sM^{-2}$ has degree $0$: since $\Pic^0(B)$ is a divisible group \cite[Application 2, p.62]{Mumford_Abelian_Varieties} there is a line bundle $\sK$ such that $\sK^2\cong \sL\otimes \sM^{-2}$. Take $\sN=\sK\otimes \sM$.
\end{proof}

Let us fix a choice of $\sN$ in what follows. 

\subsection{Global construction}\label{section:global_construction_I}
Let $\sW=\sO_{B}\oplus \sN^2 \oplus \sN^3$ and $\mathbf{Q}=\bP_{B}(\sW\otimes \sN^{-2})$. By \autoref{lemma:relative_Frob_proj_bundle} we have a morphism
        $$\bP_B(\sW\otimes \sN^{-2})
        \longrightarrow 
        \bP_B(\sV\otimes \sL^{-2})$$
which is the $B$-linear Frobenius of $\bP_B(\sW\otimes \sN^{-2})$.
We give a $\bZ/2$-graded $\sO_B$-algebra structure to $\Sym^\bullet(\sW\otimes\sN^{-2})$ as follows:
We declare the summand $\sO$ of $\sW\otimes \sN^{-2}$ to be of degree $1$, and the summands $\sN^{-2}$ and $\sN$ to be of degree $0$.
        
Let us convince ourselves that this is the right generalization of the grading used in \autoref{section:embedded_normaliz_I}. The \autoref{rmk:generic_choice_of_coordinates} shows that the variable $X$ corresponds to the \emph{second} direct summand in $\sV$, that $Y$ corresponds to the \emph{third} direct summand, and that $Z$ corresponds to the \emph{first} direct summand. So the degrees chosen in \autoref{section:embedded_normaliz_I} indeed distributes in our new situation as we have said.

This grading yields a $\mu_{2,B}$-action on $\bP_B(\sW\otimes \sN^{-2})$, and induces a factorization of the $B$-linear Frobenius morphism
        $$\bP_B(\sW\otimes \sN^{-2})\longrightarrow \mathbf{P}=\bP_B(\sW\otimes \sN^{-2})/\mu_{2,B}
        \overset{\mathbf{q}}{\longrightarrow} \bP_{B}(\sV\otimes \sL^{-2}).$$
The threefold $\mathbf{P}$ is a locally trivial family of weighted projective spaces $\bP(1,1,2)$ over $B$, as described in \autoref{section:WPS}. Its singular locus is the section made up by the unique singular point of each fiber, in other words the vertex section. The local presentations \autoref{eqn:quotient_as_cone} shows that the sheaf of homogeneous ideals of $\mathbf{q}(\Sing \mathbf{P})$ in $\bP_{B}(\sV\otimes \sL^{-2})$ is generated by $\sL^{-2}$ and $\sL$ in $\sV\otimes \sL^{-2}$.

We let $\mathbf{C}'$ be the (scheme-theoretic) inverse image of $\mathbf{E}$ under $\mathbf{q}$. 

\begin{lemma}\label{lemma:properties_C'}
With the notations as above:
    \begin{enumerate}
        \item The surface $\mathbf{C}'$ is integral and lci (local complete intersection), and is disjoint from $\Sing(\mathbf{P})$.
        \item The morphism $\mathbf{C}'\to B$ is flat proper with integral fibers. The generic fiber is $K$-isomorphic to the curve $C'$ of \autoref{section:embedded_normaliz_I}.
    \end{enumerate}
\end{lemma}
\begin{proof}
The facts that $\mathbf{C}'\to B$ is proper and that $\mathbf{C}'_K\cong C'$ follow from the construction.
To show that $\mathbf{C}'$ is disjoint from $\Sing \mathbf{P}$, it is sufficient to show that $\mathbf{E}$ is disjoint from $\mathbf{q}(\Sing \mathbf{P})$, and this can be checked over a small enough open subset $U\subset B$. The homogenized local Weierstrass equation for $\mathbf{E}_U$ reads
        $$Y^2Z+a_1XYZ+a_3YZ^2+X^3+a_2X^2Z+a_4XZ^2+a_6Z^3
        =0, \quad 
        a_i\in \sO_B(U).
        $$
Our description of the ideal of $\mathbf{q}(\Sing \mathbf{P})$ shows that the image of $\Sing \mathbf{P}$ is defined by $Z=0=Y$. Its intersection with the zero locus of the homogeneous local Weierstrass equation is empty, thanks to the $X^3$ term.

As $\mathbf{E}$ is locally an hypersurface in $\bP_{B}(\sV\otimes \sL^{-2})$, we obtain that $\mathbf{C}'$ is locally an hypersurface in $\Reg \mathbf{P}$. So $\mathbf{C}'$ is an lci surface. Since it is generically reduced, it is reduced everywhere, and flatness of $\mathbf{C}'\to B$ immediately follows.

The morphism $\mathbf{C}'\to \mathbf{E}$ is a universal homeomorphism. As the fibers of $\mathbf{E}\to B$ are irreducible of dimension one, the same holds for the fibers of $\mathbf{C}'\to B$. 
We claim that the fibers of $\mathbf{C}'\to B$ are generically reduced. If this holds, then as the fibers are $S_1$ they will be reduced, indeed integral as they are irreducible. Now, if we take a local affine Weierstrass equation \autoref{eqn:local_Weierstrass} for $\mathbf{E}_U$ then we obtain a local affine equation for $\mathbf{C}'_U$ by substituting $y_U=\widetilde{y}_U^2$ (this is justified in \autoref{prop:local_description_normalization_I} below). Reducing modulo the maximal ideal of a point of $U$ affects the coefficients $a^U_i$ but leaves unchanged the $x^3_U$ and $\tilde{y}_U^4$ terms. So the equation does not become a power, which shows that the fiber is generically reduced.
\end{proof}

The surface $\mathbf{C}'$ is not normal, because its generic fiber is not so. By \autoref{lemma:partial_normalization_i}, $\mathbf{C}'_K$ has a unique singular point, which is a $K$-point $\mathfrak{p}'$ mapping to $\mathfrak{e}$. As $\mathbf{C}'$ is proper over $B$, the $K$-point $\mathfrak{p}'$ extends to a section $\mathfrak{P}'$ of $\mathbf{C}'\to B$. Observe that $\mathfrak{P}'$ maps to $\mathfrak{E}$, and is disjoint from $\Sing \mathbf{P}$ as it is contained in $\mathbf{C}'$.

Consider the blow-up $\mathbf{b}\colon\Bl_{\mathfrak{P}'}(\mathbf{P})\to \mathbf{P}$ and let $\mathbf{C}$ be the strict transform of $\mathbf{C}'$. Then the generic fiber of $\mathbf{C}\to B$ is $K$-isomorphic to $C$, by \autoref{lemma:blow_up_to_normalize}. It contains a unique $K$-point $\mathfrak{p}$ which maps to $\mathfrak{p}'$: as before, this $K$-point extends to a section $\mathfrak{P}$ of $\mathbf{C}\to B$.

\begin{proposition}\label{prop:additional_properties_min_model_genus_3}
With the above notations:
    \begin{enumerate}
        \item $\mathbf{C}$ is a normal lci surface (so in particular $\mathbf{C}\to \mathbf{C}'$ is the normalization morphism);
        \item the induced morphism $\mathbf{C}\to B$ is a flat proper morphism with lci geometrically integral fibers of arithmetic genus $3$;
        \item $\Exc(\mathbf{b})|_\mathbf{C}=2\mathfrak{P}$.
    \end{enumerate}
\end{proposition}
\begin{proof}
Since $\mathfrak{P}'\subset \mathbf{C}'\subset \Reg \mathbf{P}$, we see that $\mathbf{C}$ is a divisor in the regular scheme $\Reg(\Bl_{\mathfrak{P}'}\mathbf{P})$. So it is lci. The morphism $\mathbf{C}\to \mathbf{C}'$ is finite and an isomorphism above the generic points of the fibers of $\mathbf{C}'\to B$, which are integral. So the fibers of $\mathbf{C}\to B$ are irreducible and generically reduced. We deduce that $\mathbf{C}$ is $S_2+R_1$, i.e.\ normal.

One sees as in the proof of \autoref{lemma:properties_C'} that $\mathbf{C}\to B$ is flat. Therefore the fibers are lci, generically reduced and irreducible: in particular, they are integral. Since $t\mapsto \chi(\sO_{\mathbf{C}_t})$ is constant, it follows that $t\mapsto h^1(\sO_{\mathbf{C}_t})$ is constant with generic value $h^1(\sO_C)=3$. 

Let $D=\Exc(\mathbf{b})$ be the exceptional divisor of the blow-up. 
Then $D|_\mathbf{C}$ maps to $\mathfrak{P}'$ on $\mathbf{C}'$: so $D|_\mathbf{C}$ is supported on $\mathfrak{P}$, and as 
the intersection of $D$ with $\mathbf{C}$ is equal to $2\mathfrak{P}$ generically over $B$ (see \autoref{rmk:multiplicity_at_blowup}),
we obtain that $D|_\mathbf{C}=2\mathfrak{P}$. 
\end{proof}

The following diagram summarizes our construction spreading out \autoref{eqn:generic_construction} over $B$. We write $\bP=\bP_{B}(\sV\otimes \sL^{-2})$ for simplicity:
        \begin{equation*}
            \begin{tikzcd}
            & \Bl_{\mathfrak{P}'}\mathbf{P} \arrow[ddl, bend right, "\mathbf{f}"] 
            \arrow[d, "\mathbf{b}"] & \mathbf{C} \arrow[l, hook']
            \arrow[d]
            & \mathfrak{P} \arrow[d] \arrow[l, hook'] \\
            & 
            \mathbf{P} \arrow[dl, bend right, "\mathbf{f}'"] \arrow[d, "\mathbf{q}"] & \mathbf{C}' \arrow[l, hook'] \arrow[d]
            & \mathfrak{P}' \arrow[d] \arrow[l, hook']\\
            B
            & \bP \arrow[l, "f"] & \mathbf{E} \arrow[l, hook']
            & \mathfrak{E} \arrow[l, hook']
        \end{tikzcd}
        \end{equation*}
We denote $\varpi\colon \mathbf{C}\to B$ the induced morphism.  Since $H^0(C,\sO_C)=K$ we have $\varpi_*\sO_\mathbf{C}=\sO_B$, so $\varpi$ is a fibration. We also let $v\colon \mathbf{C}\to \mathbf{E}$ be the induced morphism.

In the next sub-sections we study the properties of the surface $\mathbf{C}$. 

\subsection{Local description}\label{section:local_theory_I}
We start with a local description of $\mathbf{C}$. We have local affine Weierstrass equations \autoref{eqn:local_Weierstrass_simplified_1} for $\mathbf{E}$,
        $$y^2_\beta+x_\beta^3+
        a_2^{(\beta)}x_\beta^2+
        a_4^{(\beta)}x_\beta+a_6^{(\beta)}=0, \quad 
        a_4^{(\beta)},a_6^{(\beta)}\in \sO_B(U_\beta)$$
where $\{U_\beta\}$ is a sufficiently refined open cover of $B$. We may assume that the generic equation found in \autoref{lemma:function_field_ext_case_i} is the local equation over, say, $U_0$ (cf.\ \autoref{section:set_up_I}). Then $a_2^{(0)}=0$ and $a_4^{(0)}$ is a square. Since $\sV$ is assumed to be globally split, by \autoref{rmk:flag_is_split} we have 
$a_4^{(0)}=\gamma_{0\beta}^4a_4^{(\beta)}$ on $U_0\cap U_\beta$, where $\gamma_{\alpha\beta}$ are the transition functions of $\sL$: so all the $a_4^{(\beta)}$ are squares. Similarly $a_2^{(\beta)}=0$, $a^{(0)}_6$ is not a square and thus none of the $a_6^{(\beta)}$ is a square.


\begin{proposition}\label{prop:local_description_normalization_I}
$\mathbf{C}\times_B U_\beta$ is the normalization of $\mathbf{E}\times_B U_\beta$ in $K(\mathbf{E}\times_B U_\beta)\left[ y_\beta^{1/2}\right]$.
\end{proposition}
\begin{proof}
Indeed, by construction, the morphism $\mathbf{P}\to \mathbb{P}$ is given by extracting $y_\beta^{1/2}$ over $U_\beta$, and we have seen that $\mathbf{C}$ is the normalization of the inverse image of $\mathbf{E}\times U_\beta$ in $\mathbf{P}\times_B U_\beta$.
\end{proof}

\begin{remark}\label{rmk:transition_fct_of_y}
The point of assuming $\sV$ to be split and $\deg\sL$ to be even is the previous proposition: without these two assumptions, the change of coordinates relating the $y_\beta$s are quite complicated. When $\sV$ is split, by \autoref{rmk:flag_is_split} we have 
$y_0=\gamma_{0\beta}^3y_\beta$. Furthermore, if we can find a square root $\sN$ of $\sL$, then we can refine the trivializing cover and assume that $\gamma_{\alpha\beta}=\varphi^2_{\alpha\beta}$ where the $\varphi_{\alpha\beta}$ are the transition functions of $\sN$. Thus the local extractions of $y_\beta^{1/2}$s glue into a global cover.
\end{remark}

Let us compute these local normalizations. Simplifying our notations, over a suitable open subset $U$ of $B$, we have the affine equation for $\mathbf{E}\times_B U$,
        \begin{equation}\label{eqn:main_chart_E}
        \textsc{Main chart for }\mathbf{E}: \quad 
        \frac{\sO_U[x,y]}{y^2+x^3+a^2x+b}, \quad a,b\in \sO_B(U),
        \ b\text{ not a square.}
        \end{equation}
The points of $\mathbf{E}\times_B U$ not contained in this ``main" affine chart make up the section $\mathfrak{E}_U$. Changing coordinates $y=1/t$ and $x=u/t$, we obtain the affine equation
        \begin{equation}\label{eqn:other_chart_E}
        \textsc{Chart at infinity for }\mathbf{E}: \quad 
        \frac{\sO_U[u,t]}{t+u^3+a^2ut^2+bt^3}, \quad 
        \mathfrak{E}_U=V(u,t).
        \end{equation}
Since $t(1+a^2ut+bt^2)=u^3$, we see that $u$ is a uniformizer of the local ring $\sO_{\mathbf{E}_U,\mathfrak{E}_U}$ and that $t$ has order $3$ in this DVR.
        
The equation of $\mathbf{C}\times_B U$ over the main affine chart of $\mathbf{E}\times_B U$ is given by substituting $z^2=y$ in \autoref{eqn:main_chart_E}, i.e.\
        \begin{equation}\label{eqn:main_chart_C}
        \textsc{Main chart for }\mathbf{C}: \quad 
        \frac{\sO_U[x,z]}{z^4+x^3+a^2x+b}, \quad
        a,b\in \sO_B(U), \ b\text{ not a square.}
        \end{equation}
as it is easily seen to define a normal affine surface (recall that $b$ is not a square).

Next we obtain a presentation of $\mathbf{C}\times_B U$ above $\mathfrak{E}_U$, i.e.\ along $\mathfrak{P}_U$. Since $t=1/y$, we substitute $t=w^2$ in \autoref{eqn:other_chart_E} to obtain
        $$\textsc{Chart at infinity for }\mathbf{C}': \quad
        \frac{\sO_U[u,w]}{w^2+u^3+a^2uw^4+bw^6}, \quad 
        \mathfrak{P}'_U=V(u,w)$$
which is not normal along $\mathfrak{P}'_U$. We are only interested in a neighbourhood of this curve, where 
        $$\text{the function }\
        \frac{w^2}{u^2}=\frac{u}{1+a^2uw^2+bw^4}
        \ \text{ is regular.}$$
So $s=w/u$ satisfies $s^2=u/(1+a^2uw^2+bw^4)$ and belongs to the normalization (this corresponds to a blow-up along the singular curve, as expected given \autoref{lemma:blow_up_to_normalize}). By adding $s$ we get the presentation (still above a neighbourhood of $\mathfrak{E}_U$):
        \begin{equation}\label{eqn:other_chart_C}
        \textsc{Chart at infinity for }\mathbf{C}:
        \quad
        \frac{\sO_U[u,s]_{(u,s)}}{u+s^2+a^2u^3s^4+bu^4s^6}, \quad 
        \mathfrak{P}_U=V(u,s).
        \end{equation}
These simple equations show the following:

\begin{proposition}\label{prop:smoothness_along_section}
We have
$v^{-1}\Reg(\mathbf{E})= \Reg(\mathbf{C})$ and
$v^{-1}\Reg(\pi)= \Reg(\varpi)$, 
where $\Reg(\pi)$ and $\Reg(\varpi)$ are the smooth loci of $\pi$ and $\varpi$ respectively. In particular, $\varpi$ is smooth along $\mathfrak{P}$.
\end{proposition}
\begin{proof}
Over the main charts of $\mathbf{E}$, this is clear by comparing \autoref{eqn:main_chart_E} and \autoref{eqn:main_chart_C} using the Jacobian criterion. Since $\pi$ is smooth along $\mathfrak{E}$, we have to check that $\varpi$ is smooth along $\mathfrak{P}$, i.e.\ that the $\sO_U$-algebra of \autoref{eqn:other_chart_C} is smooth along $u=0=s$, which is immediate by the Jacobian criterion.
\end{proof}

\begin{proposition}\label{prop:mu_2-action_lifts_I}
There is a $\mu_{2,B}$-action on $\mathbf{C}$ such that $v\colon \mathbf{C}\to \mathbf{E}$ is the geometric quotient.
In particular, $H^0(\mathbf{C},T_\mathbf{C})\neq 0$.
\end{proposition}
\begin{proof}
By \autoref{prop:action_on_family_of_cones} there is a $\mu_{2,B}$-action on $\mathbf{P}$ with geometric quotient $\mathbf{q}\colon \mathbf{P}\to \bP$. Since $\mathbf{C}'=\mathbf{q}^{-1}(\mathbf{E})$ the action restricts to $\mathbf{C}'$ with geometric quotient $\mathbf{E}$, and we have to prove that the action lifts to the normalization (which is not automatic for infinitesimal group schemes actions). It suffices to show that the derivation corresponding to the $\mu_{2,B}$-action on $\mathbf{C}'$ lifts locally to $\mathbf{C}$. With the notations of \autoref{prop:action_on_family_of_cones}, the $\mu_{2,B}$-action is, locally over $B$, given by $X_3\partial_{X_3}$. Translated into our current notation, the $\mu_2$-action on the main chart \autoref{eqn:main_chart_C} is given by $z\partial_z$. On the chart at infinity for $\mathbf{C}'$, since $w=1/z$ we see that the action is given by $w\partial_w$. It lifts to $s\partial_s$ in a neighborhood of $\mathfrak{P}_U$, as desired.
\end{proof}


\begin{proposition}\label{prop:splitting_cover}
The morphism $v$ is flat. Moreover, we have a globally split exact sequence
        $$0\to \sO_\mathbf{E}\overset{\iota}{\longrightarrow} v_*\sO_\mathbf{C}
        \to \pi^*\sN^{3}\otimes \sO(-2\mathfrak{E})\to 0$$
where $\iota$ is the natural inclusion.
\end{proposition}
\begin{proof}
Let $\partial\in H^0(\mathbf{C},\Der_k(\sO_\mathbf{C}))$ be the derivation corresponding to the $\mu_{2,B}$-action, described locally in the proof of \autoref{prop:mu_2-action_lifts_I}. We have a decomposition
        $$v_*\sO_\mathbf{C}=\sO_\mathbf{E}\oplus v_*\sH$$
where $\sH$ is the sub-module of $\sO_\mathbf{C}$ of those sections $f$ with $\partial(f)=f$ (see for example \cite[I.2.11]{Jantzen_Representation_algebraic_groups}). This shows that the short exact sequence defined by $\iota$ is globally split.

We describe $v_*\sH$ in terms of better-known line bundles. Since $\mathbf{C}$ is $S_2$, the sheaf $v_*\sH$ is a rank one $S_2$ $\sO_\mathbf{E}$-module, so it suffices to describe it in codimension one. We use the local coordinates of \autoref{eqn:main_chart_E}, etc., with an additional index to indicate that we move over $B$.
Let $\mathbf{E}^*=\mathbf{E}\setminus \mathfrak{E}$:
then the sections $z_\alpha\in \Gamma(\mathbf{E}^*\times_B U_\alpha, v_*\sH)$ are local generators of $v_*\sH$ (compare \autoref{eqn:main_chart_E} and \autoref{eqn:main_chart_C}).
Since $z_\alpha^2=y_\alpha$ and the $y_\alpha$s vary with the transition functions $\varphi_{\alpha\beta}^6$ of $\sN^6$ (by \autoref{rmk:transition_fct_of_y}), we get that $z_\alpha=\varphi_{\alpha\beta}^3z_\beta$. In other words, we have an isomorphism 
    \begin{equation}\label{eqn:description_of_H}
    \pi^*\sN^3|_{\mathbf{E}^*}
    \overset{\sim}{\longrightarrow}v_*\sH|_{\mathbf{E}^*}.
    \end{equation}
Since $\pi^*\sN^3$ and $v_*\sH$ are divisorial sheaves, this isomorphism extends to $\mathbf{E}$ if we twist the target by an appropriate power of $\sO(\mathfrak{E})$. To determine this power, note that at the generic point of $\mathfrak{E}\times_B U_\alpha$ we have $v_*\sH=\sO_\mathbf{E}\cdot s_\alpha$ (compare \autoref{eqn:other_chart_E} and \autoref{eqn:other_chart_C} generically over $B$). 
We have $z_\alpha=(s_\alpha u_\alpha)^{-1}$, so
$z_\alpha=(s^2_\alpha u_\alpha)^{-1}\cdot s_\alpha$. As
$s^2_\alpha u_\alpha=t_\alpha/u_\alpha$ has order $2$ along $\mathfrak{E}\times_B U_\alpha$, we obtain that \autoref{eqn:description_of_H} extends to an isomorphism
    $$\pi^*\sN^3\overset{\sim}{\longrightarrow}
    v_*\sH\otimes \sO(2\mathfrak{E})$$
which yields the desired description of $v_*\sH$.
Finally, note that $v$ is flat if and only if $v_*\sH$ is an invertible $\sO_\mathbf{E}$-module. We have found that $v_*\sH\cong \pi^*\sN^3\otimes \sO(-2\mathfrak{E})$ is invertible, so $v$ is flat.
\end{proof}

\begin{remark}\label{rmk:cover_is_cyclic_cover}
The proof of \autoref{prop:splitting_cover} shows that $v\colon \mathbf{C}\to \mathbf{E}$ is the cyclic cover of degree $2$ associated to a global section of $(\pi^*\sN^{-3}\otimes \sO(2\mathfrak{E}))^{\otimes 2}$.
\end{remark}

\subsection{Singularities}\label{section:Singularities_I}
First we record:
\begin{proposition}\label{prop:surface_is_sing_I}
$\mathbf{C}$ is singular.
\end{proposition}
\begin{proof}
Assume that $\mathbf{C}$ is regular. Then by \autoref{prop:smoothness_along_section} it follows that $\mathbf{E}$ is regular. As explained in \cite[Corollary p.480]{Lang_Quasi-elliptic_surfaces_char_3} (see also \cite[Corollary 4.1.12]{Cossec_Dolgachev_Liedtke_Enriques_surfaces_I}), we get
        $$-\chi(\sO_\mathbf{E})=-\frac{1}{3}\chi(\sO_B).$$
Now $-\chi(\sO_B)/3>-1$ in any case, while $-\chi(\sO_\mathbf{E})=\deg\sL\leq -1$ by \autoref{prop:inv_min_Weierstrass_model} and \autoref{rmk:flag_is_split}, so we reach a contradiction.
\end{proof}

Let us pick a singular point $u$ of $\mathbf{C}$. By \autoref{prop:smoothness_along_section}, it belongs to a main chart of $\mathbf{C}$, \autoref{eqn:main_chart_C}, and maps to a singular point of $\mathbf{E}$. We may replace the base $U$ by the spectrum of $\widehat{\sO}_{U,\varpi(u)}\cong k\llbracket t\rrbracket$. 
Let $a_0$ and $b_0$ be the constant terms in the power series expansions of $a$ and $b$ respectively. The Jacobian criterion shows that we must have
$x(u)=a_0$ and $z(u)=b_0^{1/4}$. Replacing $z$ by $z+b_0^{1/4}$ and $x$ by $x+a_0$, we put ourselves in the following situation: we have
	$$\widehat{\sO}_{\mathbf{C},u}\cong 
	k\llbracket x,z,t\rrbracket /(z^4+x^3+a_0x^2+\bar{a}^2x+\bar{b}+(a_0^3+a_0a^2)),$$
where $\bar{a}=a+a_0$ and $\bar{b}=b+b_0$ are divisible by $t$. Note that $a_0^3+a_0a^2$ is divisible by $t^2$.
Note also that the $\mu_2$ action defining $v$ becomes $(z+b_0^{1/4})\partial_z$ with this change of coordinates. The Jacobian criterion now shows that $u$ is a singular point if and only if the derivative with respect to $t$ of $\bar{b}$ vanishes at $t=0$, which is equivalent to $\bar{b}$ being divisible by $t^2$.


\begin{proposition}\label{prop:sing_not_F_pure}
The singularities $u\in \mathbf{C}$ and $v(u)\in \mathbf{E}$ are not $F$-pure.
\end{proposition}
\begin{proof}
Our discussion above shows that $z^4+x^3+a_0x^2+\bar{a}^2x+\bar{b}+(a_0^3+a_0a^2)$ belongs to $(x,y,t)^{[2]}$. By Fedder's criterion this singularity is not $F$-pure. We can run a similar argument for $v(u)\in \mathbf{E}$, with the change of coordinate $(x,y)\mapsto (x+a_0,y+b_0^{1/2})$ on \autoref{eqn:main_chart_E}.
\end{proof}

We can be more precise if we assume that the singularities of $\mathbf{E}$ are rational double points.

\begin{lemma}\label{lemma:WO_rational}
Assume that $v(u)\in \mathbf{E}$ is an RDP. Then $u\in \mathbf{C}$ is $W\sO$-rational: in particular, the reduced exceptional curve on any resolution of $(u\in \mathbf{C})$ is a disjoint union of tree of rational curves.
\end{lemma}
\begin{proof}
The $W\sO$-rationality follows from the $W\sO$-rationality of RDPs and from \cite[Lemma 5.1.5]{Baudin_Witt-GRV}. The statement about the reduced exceptional curve follows from the fact that the $W\sO$-cohomology of a curve with non-zero arithmetic genus does not vanish.
\end{proof}

\begin{proposition}\label{prop:sing_of_our_Weierstrass_model}
Assume that the singularities of $\mathbf{E}$ are RDPs, and let $u\in \mathbf{C}$ be a singular point. Then $u\in \mathbf{C}$ is a Gorenstein, non-rational, non-$F$-pure, non-log-canonical singularity, and $v(u)\in \mathbf{E}$ is of type $D^0_{2n}$, $E^0_7$ or $E^0_8$.
\end{proposition}
\begin{proof}
By \cite[p.415]{Cossec_Dolgachev_Liedtke_Enriques_surfaces_I}, the singularities of $\mathbf{E}$ are RDPs of type $A_1$, $D^0_{2n}$, $E^0_7$ or $E^0_8$. Among them, only $A_1$ is $F$-pure \cite[Proposition 0.4.29]{Cossec_Dolgachev_Liedtke_Enriques_surfaces_I}, so by \autoref{prop:sing_not_F_pure} it cannot occur on $\mathbf{E}$. 

We know that $u\in \mathbf{C}$ is Gorenstein. If it is rational, then it must be an RDP singularity \cite[Corollary 2.7]{Bernasconi_Martin}. The purely inseparable coverings between RDPs are classified in \cite{Matsumoto_Pur_insep_cov_RDPs}. Since the purely inseparable morphism $(u\in \mathbf{C})\to (v(u)\in \mathbf{E})$ is given by the $1$-foliation generated by $\partial_z$, whose fixed locus is empty, by using \cite[Table 1]{Matsumoto_Pur_insep_cov_RDPs} and \autoref{prop:sing_not_F_pure} we see that this case cannot occur. So $u\in\mathbf{C}$ is not rational, and in particular it is not an RDP.

Suppose that $u\in \mathbf{C}$ is a log canonical singularity. Since it is not rational, the classification of lc surface singularity indicates that it is an elliptic or a cusp singularity \cite[Example 3.27]{Kollar_Singularities_of_the_minimal_model_program}. But then the exceptional curve on the minimal resolution has positive arithmetic genus, which contradicts \autoref{lemma:WO_rational}. So $u\in \mathbf{C}$ is not lc either.
\end{proof}

\subsection{Cohomology}\label{section:cohomology_I}

\begin{lemma}\label{lemma:preparation_cohom_I}
Let $\sM$ be a line bundle on $B$. Then we have $\chi(\sO(-2\mathfrak{E})\otimes \pi^*\sM)
=-\chi(\sM\otimes \sL)-\chi(\sM\otimes \sL^{-1})$.
\end{lemma}
\begin{proof}
We have $\sO(\mathfrak{E})|_\mathfrak{E}\cong \sL$ (this follows from \autoref{prop:can_sheaf_Weiestrass_model} and adjunction along $\mathfrak{E}$), thus we have two exact sequences
    $$0\to \sO(-2\mathfrak{E})\otimes \pi^*\sM
    \to \sO(-\mathfrak{E})\otimes \pi^*\sM
    \to (\sM\otimes \sL^{-1})\otimes \sO_\mathfrak{E}\to 0$$
and
    $$0\to \sO(-\mathfrak{E})\otimes \pi^*\sM
    \to \pi^*\sM
    \to \sM\otimes \sO_\mathfrak{E}\to 0.$$
From these sequences we deduce
        $$\chi(\sO(-2\mathfrak{E})\otimes \pi^*\sM)=
        \chi(\pi^*\sM)-\chi(\sM)-\chi(\sM\otimes\sL^{-1}).$$
We have $\chi(\pi^*\sM)=\chi(\sM)-\chi(\sM\otimes \sL)$ by \autoref{lemma:cohom_pullback_of_N}, and the result follows.
\end{proof}

\begin{proposition}\label{prop:cohom_of_C_I}
We have: $h^0(\sO_\mathbf{C})=1$, $h^2(\sO_\mathbf{C})=-4\deg\sL-3\chi(\sO_B)$ and
    $h^1(\sO_\mathbf{C})
    =h^1(\sO_B)$.
\end{proposition}
\begin{proof}
Clearly $h^0(\sO_\mathbf{C})=1$ since $\varpi_*\sO_\mathbf{C}=\sO_B$. To compute $h^2(\sO_\mathbf{C})=h^0(\omega_\mathbf{C})$, we apply $\sHom(-,\omega_\mathbf{E})$ to the split exact sequence of \autoref{prop:splitting_cover}. We obtain a split exact sequence
    $$0\to \omega_\mathbf{E}\otimes \sO(2\mathfrak{E})\otimes \pi^*\sN^{-3}
    \to \sHom(v_*\sO_\mathbf{C},\omega_\mathbf{E})
    \to \omega_\mathbf{E}\to 0.$$
By finite duality, the term in the middle is $v_*\omega_\mathbf{C}$. Since the sequence is split, the short sequence of global sections $H^0$ is exact. Moreover, we know that $\omega_\mathbf{E}=\pi^*(\sL^{-1}\otimes \omega_B)$ (\autoref{prop:can_sheaf_Weiestrass_model}). Therefore, 
    \begin{eqnarray*} h^0(\omega_\mathbf{C})&=&
    h^0(\sL^{-1}\otimes \omega_B)+h^0(\sO(2\mathfrak{E})\otimes \pi^*(\sN^{-5}\otimes \omega_B)) \\
    &=&
    h^1(\sN^2)+h^0(\pi_*\sO(2\mathfrak{E})\otimes \sN^{-5}\otimes \omega_B) \\
    &=&
    h^1(\sN^2)+h^0(\sN^{-5}\otimes \omega_B)
    +h^0(\sN^{-1}\otimes \omega_B) \\
    &=& h^1(\sN^5)+h^1(\sN^3)+h^1(\sN)
    \end{eqnarray*}
where we have used Serre duality on $B$ and $\pi_*\sO(2\mathfrak{E})=\sO_B\oplus \sL^2$. Furthermore, since $\deg\sN<0$ we have $h^1(\sN^j)=-j\deg \sN-\chi(\sO_B)$ for any $j>0$. So
$h^0(\omega_\mathbf{C})=-8\deg\sN-3\chi(\sO_B)$. 

Next we compute $\chi(\sO_\mathbf{C})$. From \autoref{prop:splitting_cover} and \autoref{lemma:preparation_cohom_I} we have:
    \begin{eqnarray*}
        \chi(\sO_\mathbf{C})&=&
        \chi(\sO_\mathbf{E})+\chi(\sO(-2\mathfrak{E})\otimes \pi^*\sN^3) \\
        &=&
        \chi(\sO_\mathbf{E})
        -\chi(\sN)-\chi(\sN^5).
    \end{eqnarray*}
Since $\chi(\sO_\mathbf{E})=\chi(\sO_B)-\chi(\sL)$ (see the proof of \autoref{prop:inv_min_Weierstrass_model}), we obtain:
    \begin{eqnarray*}
    h^1(\sO_\mathbf{C}) &=&
    -\chi(\sO_\mathbf{C})
    +h^0(\sO_\mathbf{C})+h^2(\sO_\mathbf{C}) \\
    &=&
    -\chi(\sO_\mathbf{E})+\chi(\sN)+\chi(\sN^5)+1
    +h^1(\sN)+h^1(\sN^2)+h^1(\sN^5) \\
    &=&
    1-\chi(\sO_B)+\chi(\sL)+h^1(\sL)+h^0(\sN)+h^0(\sN^3) \\
    &=&
    h^1(\sO_B)+h^0(\sN)+h^0(\sL)+h^0(\sN^5) \\
    &=&
    h^1(\sO_B)
    \end{eqnarray*}
and the proof is complete.
\end{proof}

Recall that $h^1(\sO_\mathbf{E})=h^1(\sO_B)+h^0(\sL)=h^1(\sO_B)$, see again the proof of \autoref{prop:inv_min_Weierstrass_model}. So $\mathbf{E}$ and $\mathbf{C}$ have the same irregularity.
These computations have consequences for the Picard scheme of $\mathbf{C}$:

\begin{proposition}\label{prop:Picard_scheme_I}
$\mathbf{\Pic}^0_{\mathbf{C}/k}$ is reduced.
\end{proposition}
\begin{proof}
Since $\mathbf{C}\to \mathbf{E}$ is purely inseparable, we have
$h^1(\mathbf{C},\mathbb{Q}_l)=h^1(\mathbf{E},\mathbb{Q}_l)$. We have already observed that $h^1(\sO_\mathbf{E})=h^1(\sO_\mathbf{C})$, so the statement follows from \cite[Proposition 0.9.10]{Cossec_Dolgachev_Liedtke_Enriques_surfaces_I} and \autoref{prop:Pic_Weierstrass_is_reduced}.
\end{proof}

\subsection{Divisors}\label{section:divisors_I}

\begin{proposition}\label{lemma:Pic_along_homeo}
The morphism $v\colon \mathbf{C}\to \mathbf{E}$ induces an isomorphism $v^*\colon \Pic(\mathbf{E})\otimes \bQ\cong \Pic(\mathbf{C})\otimes \bQ$. Moreover, the surface $\mathbf{E}$ is $\mathbb{Q}$-factorial if and only if $\mathbf{C}$ is $\bQ$-factorial. 
\end{proposition}
\begin{proof}
The first statement is 
\cite[Lemma 1.4]{Keel_Bpf_in_pos_char}, and the second one is clear.
\end{proof}

Note that $\mathbf{E}$ is $\bQ$-factorial if it has only rational singularities \cite{Lipman_Rational_singularities}.
In any case, it follows from \autoref{prop:smoothness_along_section} that $\mathfrak{P}$ is Cartier.

\begin{lemma}\label{lemma:pullback_sections}
We have $v^*\sO(\mathfrak{E})=\sO(2\mathfrak{P})$. 
\end{lemma}
\begin{proof}
Recall that $\mathfrak{E}$ is Cartier. Since $v$ is an homeomorphism, $v^*\mathfrak{E}$ is supported on $\mathfrak{P}$. The multiplicity can be read on the generic fiber: since $C\to E$ has degree $2$ and $\mathfrak{e},\mathfrak{p}$ are $K$-points, we have $v_K^*\sO(\mathfrak{e})=\sO(2\mathfrak{p})$.
\end{proof}

\begin{proposition}\label{prop:self_intersection_section}
We have $\mathfrak{P}^2=\frac{1}{2}\deg\sL$ (where, as always, $\sL=R^1\pi_*\sO_\mathbf{E}$).
\end{proposition}
\begin{proof}
By \autoref{lemma:pullback_sections} the divisor $\mathfrak{P}$ is $2$-Cartier, so its self-intersection is a well-defined rational number. The projection formula \cite[Proposition 1.10]{Debarre_Higher_dimensional_algebraic_geometry} combined with \autoref{prop:inv_min_Weierstrass_model} gives
        $4\cdot\mathfrak{P}^2=\deg(v)\cdot \mathfrak{E}^2
        =2\cdot \deg\sL$,
which yields the statement.
\end{proof} 

Let $\mathfrak{d}$ be the unique non-smooth point of $C$, and let $\mathfrak{c}$ be its image on $E$. By \cite[Theorem 3.1]{Hilario_Stoehr_Fibration_plane_quartics} we have
        \begin{equation}\label{eqn:degree_sing_pts}
        \deg_C \mathfrak{d}=4, \quad \deg_E\mathfrak{c}=2.
        \end{equation}
The point $\mathfrak{c}$ is the cusp of the quasi-elliptic curve $E$: by \autoref{prop:curve_of_cusps} its closure in $\mathbf{E}$ is a purely inseparable $2$-section $\mathfrak{S}$ of $\pi$. Let $\mathfrak{D}$ be the closure of $\mathfrak{d}$: it is a purely inseparable $4$-section of $\varpi$.

\begin{lemma}[cf.\ {\cite[Lemma 4.2]{Lang_Quasi-elliptic_surfaces_char_3}}]\label{prop:curve_of_canonical_sing}
The divisors $\mathfrak{D}$ and $\mathfrak{P}$ are disjoint, and $\sO(\mathfrak{D})\cong \sO(4\mathfrak{P})\otimes \varpi^*\sL^{-2}$.
\end{lemma}
\begin{proof}
First, we show that $\mathfrak{S}$ is Cartier. Indeed, on the union of the charts \autoref{eqn:main_chart_E} and \autoref{eqn:other_chart_E}, the function $x_U+a_U$ vanishes to first order along $\mathfrak{S}_U$ and has a pole of order $2$ along $\mathfrak{E}_U$ (as it belongs to $\sO(2\mathfrak{E})$ but not to $\sO(\mathfrak{E})$). Since $a^2_U=a_4^U$, \autoref{rmk:flag_is_split} and \autoref{lemma:maps_line_bundles} show that as $U$ moves, the sheaves of rational functions generated by $x_U+a_U$ on $\mathbf{E}\times_B U$ glue into the invertible sheaf $\pi^*\sL^{2}$. So we obtain
$\sO(\mathfrak{S})\cong \sO(2\mathfrak{E})\otimes \pi^*\sL^{-2}$. 

Now we pullback along $v$. The Cartier divisor $v^*\mathfrak{S}$ is supported on $\mathfrak{D}$, and \autoref{eqn:degree_sing_pts} shows that it is in fact equal to $\mathfrak{D}$. So $\mathfrak{D}$ is Cartier. As $\mathfrak{E}$ and $\mathfrak{S}$ are disjoint (\autoref{prop:curve_of_cusps}), we see that $\mathfrak{P}$ and $\mathfrak{D}$ are disjoint. Moreover, the formula we found for $\sO(\mathfrak{S})$ together with \autoref{lemma:pullback_sections} imply that $\sO(\mathfrak{D})\cong \sO(4\mathfrak{P})\otimes \varpi^*\sL^{-2}$. 
\end{proof}

\begin{lemma}\label{prop:restriction_section_to_itself}
$\sO_\mathbf{C}(\mathfrak{P})|_\mathfrak{P}\cong \sN$.
\end{lemma}
\begin{proof}
Along $\mathfrak{P}_U$, a generator for $\sO(-\mathfrak{P})$ is given by $s$, see \autoref{eqn:other_chart_C}. We have 
$s=wu^{-1}=y^{1/2}x^{-1}$ over $U$, so over an overlap $U_{\alpha\beta}$ we have
$s_\alpha=\varphi_{\alpha\beta}^{-1}s_\beta$. This shows that 
$\sO(-\mathfrak{P})|_\mathfrak{P}\cong \sN^{-1}$.
\end{proof}

\begin{proposition}\label{prop:numerical_group_divisors}
Assume that the singularities $\mathbf{E}$ are all rational double points. Then the $\bQ$-vector space $\Num(\mathbf{C})_\bQ$ is generated by $\mathfrak{P}$ and by the class of a fiber of $\varpi$. 
\end{proposition}
\begin{proof}
Let $\mathbf{E}'$ be the minimal resolution of $\mathbf{E}$. Then $\mathbf{E}'\to B$ is a minimal quasi-elliptic fibration (\autoref{lemma:min_resol_is_min_model}), and the Shioda--Tate formula \cite[(4.3.2)]{Cossec_Dolgachev_Liedtke_Enriques_surfaces_I} gives
        $$\varrho(\mathbf{E}')=2+\sum_{t\in B}(\sharp\text{irr}(\mathbf{E}'_t)-1)$$
where $\text{irr}(-)$ denotes the set of irreducible components. The morphism $\mathbf{E}'\to \mathbf{E}$ is a sequence of contraction of irreducible curves in the fibers; each intermediate model has only RDP singularities, and thus is $\bQ$-factorial. So it follows that $\varrho$ drops by $1$ after each step, and since $\mathbf{E}\to B$ has irreducible fibers we obtain $\varrho(\mathbf{E})=2$. By \autoref{lemma:Pic_along_homeo} we get $\varrho(\mathbf{C})=2$. Clearly the classes of $\mathfrak{P}$ and of a fiber of $\varpi$ generate a $\bQ$-vector space of dimension two, which must be equal to the whole $\Num(\mathbf{C})_\bQ$.
\end{proof} 

\begin{example}
The conditions $\mathfrak{D}\cdot \mathfrak{f}=4$ (where $\mathfrak{f}$ is a fiber of $\varpi$) and $\mathfrak{D}\cdot \mathfrak{P}=0$ give $\mathfrak{D}\equiv 4\mathfrak{P}-2\deg(\sL)\cdot \mathfrak{f}$ in $\Num(\mathbf{C})_\bQ$.
\end{example}





\subsection{Canonical sheaf}

\begin{proposition}\label{prop:can_div_on_spread_out}
We have $\omega_{\mathbf{C}}\cong 
    \sO_{\mathbf{C}}(4\mathfrak{P})\otimes \varpi^*(\sN^{-5}\otimes \omega_B)$.
\end{proposition}
\begin{proof}
We have $\omega_\mathbf{C}=\omega_{\Bl_{\mathfrak{P}}\mathbf{P}}(\mathbf{C})|_{\mathbf{C}}$ by adjunction, so let us compute the right-hand side. The relative Euler sequence for $f\colon \mathbb{P}\to B$ \cite[III, Exercise 8.4]{Hartshorne_Algebraic_Geometry} implies that 
    $$\omega_{\bP}\cong \sO_\bP(-3)\otimes 
    f^*\det(\sV\otimes \sL^{-2}) \otimes f^*\omega_{B}
    = \sO_\bP(-3)\otimes f^*(\sL^{-1}\otimes \omega_{B}).$$
To compute $\mathbf{q}^*\omega_{\bP}$ we apply \autoref{lemma:can_div_qt}: in our case 
$\mathscr{L}=\sN^{-1}$ and so
        $$\mathbf{q}^*\omega_\bP\cong
        \omega_\mathbf{P}\otimes \mathbf{q}^*\sO_\bP(-1)
        \otimes \mathbf{f}'^*\sN^{-1}.$$
On the other hand, we have $\sO_\bP(\mathbf{E})\cong \sO_\bP(3)$
and $\mathbf{q}^*\sO(\mathbf{E})=\sO_{\mathbf{P}}(\mathbf{C}')$ by definition. So we find:
        \begin{eqnarray*}
            \mathbf{f}'^*(\sL^{-1}\otimes \omega_B)
            &\cong & \mathbf{q}^*\omega_\bP(\mathbf{E}) \\
            &\cong & 
            \omega_\mathbf{P}(\mathbf{C}')\otimes \mathbf{q}^*\sO_\bP(-1)
            \otimes \mathbf{f}'^*\sN^{-1}.
        \end{eqnarray*}
Now we pullback by $\mathbf{b}$. We have
$\mathbf{b}^*\omega_\mathbf{P}= 
\omega_{\Bl_\mathfrak{P}\mathbf{P}}(-\Exc(\mathbf{b}))$, 
and $\mathbf{b}^*\sO(\mathbf{C}')=\sO(\mathbf{C}+2\Exc(\mathbf{b}))$ by \autoref{rmk:multiplicity_at_blowup}. Combining this with the previously displayed isomorphisms, we get
    \begin{equation*}
        \mathbf{f}^*(\sL^{-1}\otimes \sN \otimes \omega_B) =
        \omega_{\Bl_{\mathfrak{P}'}\mathbf{P}}(
        \mathbf{C}+\Exc(\mathbf{b})) \otimes
        (\mathbf{q}\circ \mathbf{b})^*\sO_\mathbb{P}(-1)
    \end{equation*}
Restricting to $\mathbf{C}$ and using \autoref{prop:additional_properties_min_model_genus_3} we find:
    $$\varpi^*(\sL^{-1}\otimes \sN \otimes \omega_B)=
    \omega_{\mathbf{C}}\otimes \sO_\mathbf{C}(2\mathfrak{P}) \otimes (\mathbf{q}\circ\mathbf{b})^*\sO_{\mathbb{P}}(-1)|_\mathbf{C}.$$
The term $(\mathbf{q}\circ\mathbf{b})^*\sO_\bP(-1)|_\mathbf{C}$ is equal to the pullback along $\mathbf{C}\to \mathbf{E}$ of $\sO_\bP(-1)|_\mathbf{E}$.
By \autoref{lemma:hyperplane_class_on_weierstrass_model} we have $\sO_\bP(1)|_\mathbf{E}\cong \sO(3\mathfrak{E})\otimes \pi^*\sL^{-2}$. So as $\sO(\mathfrak{E})$ pullbacks to $\sO(2\mathfrak{P})$ on $\mathbf{C}$, we find 
        $$(\mathbf{q}\circ\mathbf{b})^*\sO_{\mathbb{P}}(-1)|_\mathbf{C}=\sO_\mathbf{C}(-6\mathfrak{P})
        \otimes \varpi^* \sL^{2}.$$
Therefore
        $$\omega_\mathbf{C}=
        \sO_\mathbf{C}(4\mathfrak{P})\otimes 
        \varpi^*(\sL^{-3}\otimes \sN \otimes \omega_B),$$
which yields the statement.
\end{proof}

\begin{remark}
The formula for $\omega_\mathbf{C}$ can also be obtained from \autoref{prop:splitting_cover} using the formula of \cite[I, Proposition 1.7]{Ekedahl_Canonical_models_of_surfaces} (which is formulated for $\alpha_\mathscr{L}$-torsors, but whose proof also works for cyclic covers, cf.\ \autoref{rmk:cover_is_cyclic_cover}).
\end{remark}

\begin{corollary}\label{cor:volume_of_C}
$K_{\mathbf{C}}^2=-12\deg \sL+8\deg\omega_B$. 
\end{corollary}
\begin{proof}
Combine \autoref{prop:self_intersection_section} and \autoref{prop:can_div_on_spread_out}.
\end{proof}

\begin{proposition}\label{prop:can_div_against_section}
$K_{\mathbf{C}}\cdot \mathfrak{P}=\deg \omega_B-\frac{1}{2}\deg\sL$.
\end{proposition}
\begin{proof}
Since $\mathbf{C}$ is regular along $\mathfrak{P}$ (\autoref{prop:smoothness_along_section}), by adjunction we obtain:
    $K_\mathbf{C}\cdot \mathfrak{P}=\deg \omega_\mathfrak{P}-(\deg\sL)/2=\deg \omega_B-(\deg\sL)/2$.
\end{proof}

\subsection{Positivity of the canonical sheaf}\label{section:Positivity_I}
\begin{proposition}\label{prop:conditions_for_general_type_I}
Assume either $B\not\cong \bP^1$, or $B\cong \bP^1$ and $\deg \sN< -2$. Then $\omega_\mathbf{C}$ is ample.
\end{proposition}
\begin{proof}
It follows from \autoref{prop:can_div_against_section} that $K_\mathbf{C}\cdot \mathfrak{P}>0$ if and only if the hypothesis are satisfied.
If $\mathfrak{P}'$ is an irreducible curve, horizontal over $B$ and different from $\mathfrak{P}$, then
    $$K_\mathbf{C}\cdot \mathfrak{P}'
    =4\underbrace{\mathfrak{P}\cdot\mathfrak{P}'}_{\geq 0} + 
    \underbrace{\deg_{\mathfrak{P}'} \varpi|_{\mathfrak{P}'}^*
    (\sN^{-5}\otimes \omega_B)}_{\geq 0}.$$
If $t\in B$ is a closed point then
$\omega_\mathbf{C}\cdot \varpi^{-1}(t)=4\deg\mathfrak{P}_t>0$. So $\omega_\mathbf{C}$ is nef. 
It is strictly nef if $\deg(\sN^{-5}\otimes \omega_B)>0$. Given our restrictions in case $B\cong \bP^1$ and the fact that $\deg\sN<0$, this strict inequality is always satisfied. 

Since $\omega_\mathbf{C}$ is nef, it is big if and only if $K^2_\mathbf{C}>0$. We have computed above that $K_{\mathbf{C}}^2=-24\deg \sN+8\deg\omega_B$. If $B\cong \bP^1$ then $K_{\mathbf{C}}^2\geq 48-16>0$ as we assume $\deg\sN\leq -2$. If the genus of $B$ is $\geq 1$ then $K_{\mathbf{C}}^2>0$ since $\deg\sN< 0$.

By the Nakai--Moishezon criterion, a strictly nef and big $\bQ$-Cartier divisor is ample: so the two previous paragraphs imply the statement.
\end{proof}

Let us discuss the cases not covered by the previous proposition.



\begin{example}[$B=\bP^1$ and $\deg \sN=-1$]\label{example:special_case_2}
Then $\mathfrak{P}$ is a $(-1)$-curve, which can be blown down to a smooth point, say $c\colon \mathbf{C}\to \mathbf{C}'$. We have 
$K_{\mathbf{C}'}^2=K_{\mathbf{C}}^2+1=9$.
Assume for simplicity that $\mathbf{C}$ is $\bQ$-factorial, so that $\mathbf{C}'$ is also $\bQ$-factorial: then we claim that $\mathbf{C}'$ is canonically polarized. By Nakai--Moishezon, it suffices to show that $K_{\mathbf{C}'}$ is strictly nef.
The proof of \autoref{prop:conditions_for_general_type_I} shows that $K_{\mathbf{C}}$ is positive against any prime divisor different from $\mathfrak{P}$; it follows that we only have to prove that $K_{\mathbf{C}'}\cdot D'>0$ for $D'\subset \mathbf{C}'$ be a prime divisor containing $c(\mathfrak{P})$. Let $D\subset \mathbf{C}$ be the strict transform of $D'$. Using \autoref{lemma:coeff_exc_in_pullback} we compute:
        \begin{eqnarray*}
        K_{\mathbf{C}'}\cdot D' &=&
        (K_\mathbf{C}-\mathfrak{P})\cdot c^*D' \\
        &=& K_\mathbf{C}\cdot c^*D' \\
        &=& (4\mathfrak{P}+(5-2)\mathfrak{f})\cdot 
        \left(D-\frac{D\cdot \mathfrak{P}}{\mathfrak{P}^2}\mathfrak{P}\right) \\
        &=& 3\mathfrak{f}\cdot D-3\cdot \frac{D\cdot \mathfrak{P}}{\mathfrak{P}^2},
        \end{eqnarray*}
which is positive since $D$ intersects $\mathfrak{P}$ and $\mathfrak{P}^2<0$.
\end{example}

\begin{example}[$B=\bP^1$ and $\deg \sN=-2$]\label{example:special_case_3}
Then $\mathfrak{P}$ is a $(-2)$-curve, which can be blown down to a rational $A_1$-singularity, say $c\colon \mathbf{C}\to \mathbf{C}'$. We have 
$K_{\mathbf{C}'}^2=K_{\mathbf{C}}^2=32$.
If $\mathbf{C}$ is $\bQ$-factorial, then the same argument as in the previous example shows that $\mathbf{C}'$ is canonically polarized.
\end{example}

\section{Finite covers of the Weierstrass models, II}\label{section:covers_Weierstrass_models_II}

\subsection{Set-up}
We let $B$ be as before. Let us assume:

\begin{assumption}\label{assumption:split_top_part_II}
The curve $C$ belongs to the family $(ii)$ of \autoref{HS_thm}.
\end{assumption}

We define $\pi\colon (\mathbf{E},\mathfrak{E})\to B$, $\sL$, $\sN$ and $\sV$ as in \autoref{section:set_up_I}, using \autoref{lemma:function_field_ext_case_ii} instead of \autoref{lemma:function_field_ext_case_i}.

\subsection{Global construction}
The construction is similar to the one of \autoref{section:global_construction_I}: we leave some details to the reader.
Let $\sW=\sO_{B}\oplus \sN^2 \oplus \sN^3$ and $\mathbf{Q}=\bP_{B}(\sW\otimes \sN^{-2})$. We have a morphism
        $$\bP_B(\sW\otimes \sN^{-2})
        \longrightarrow 
        \bP_B(\sV\otimes \sL^{-2})$$
which is the $B$-linear Frobenius of $\bP_B(\sW\otimes \sN^{-2})$. We give a $\bZ/2$-graded $\sO_B$-algebra structure to $\Sym^\bullet(\sW\otimes\sN^{-2})$ as follows: We declare the summand $\sN^{-2}$ of $\sW$ to be of degree $1$, and the summands $\sN$ and $\sO$ to be of degree $0$.

This grading yields a $\mu_{2,B}$-action on $\bP_B(\sW\otimes \sN^{-2})$, and induces a factorization of the $B$-linear Frobenius morphism
        $$\bP_B(\sW\otimes \sN^{-2})\longrightarrow \mathbf{P}=\bP_B(\sW\otimes \sN^{-2})/\mu_{2,B}
        \overset{\mathbf{q}}{\longrightarrow} \bP_{B}(\sV\otimes \sL^{-2}).$$
Then $\mathbf{P}$ is a locally trivial family with fiber $\bP(1,1,2)$ over $B$. Its singular locus is the vertex section. The local presentations \autoref{eqn:quotient_as_cone} show that the sheaf of homogeneous ideals of $\mathbf{q}(\Sing \mathbf{P})$ in $\bP_{B}(\sV\otimes \sL^{-2})$ is generated by $\sO$ and $\sL$ in $\sV\otimes \sL^{-2}$.

We let $\mathbf{C}'$ be the (scheme-theoretic) inverse image of $\mathbf{E}$ under $\mathbf{q}$. Then $\mathbf{C}'$ is an integral lci surface, 
and as in \autoref{lemma:properties_C'} we see that $\mathbf{C}'\to B$ is flat proper with integral fibers, and generic fiber $K$-isomorphic to the curve $C'$ of \autoref{section:embedded_normaliz_II}. Unlike in the previous case, $\mathbf{C}'$ is only generically disjoint from $\Sing(\mathbf{P})$. 

The surface $\mathbf{C}'$ is not normal, as its generic fiber has a unique singular $K$-point (\autoref{lemma:partial_normalization_ii}), which extends to a section $\mathfrak{Q}'$ of $\mathbf{C}'\to B$.
We let $\mathfrak{F}=\mathbf{q}(\mathfrak{Q}')$: it is the section of $\pi$ extending $\mathfrak{f}\in E(K)$.
Let $\mathfrak{P}$ be the section extending the unique $K$-point $\mathfrak{p}$ above $\mathfrak{e}$. Then $\mathfrak{P}$ is disjoint from $\mathfrak{Q}'\cup \Sing(\mathbf{P})$. See \autoref{section:local_theory_II} below for details.

Consider the blow-up $\mathbf{b}\colon\Bl_{\mathfrak{Q}'}(\mathbf{P})\to \mathbf{P}$ and let $\mathbf{C}$ be the strict transform of $\mathbf{C}'$. Then the generic fiber of $\mathbf{C}\to B$ is $K$-isomorphic to $C$, by \autoref{lemma:blow_up_to_normalize_II}. The strict transform of $\mathfrak{Q}'$ is a prime divisor $\mathfrak{Q}$, extending $\mathfrak{q}\in C$. According to \autoref{rmk:generic_pullback_sections_II}, there are two cases to which we refer as follows:
    \begin{itemize}
        \item[$(\natural)$] $\mathfrak{Q}\to B$ has degree one; or,
        \item[$(\flat)$] $\mathfrak{Q}\to B$ is purely inseparable of degree $2$.
    \end{itemize}


\begin{proposition}\label{prop:additional_properties_min_model_genus_3_II}
With the notation as above:
    \begin{enumerate}
        \item $\mathbf{C}$ is a normal lci surface (so in particular $\mathbf{C}\to \mathbf{C}'$ is the normalization morphism);
        \item the induced morphism $\mathbf{C}\to B$ is a flat proper morphism with lci geometrically integral fibers of arithmetic genus $3$;
        \item $\Exc(\mathbf{b})|_\mathbf{C}=e\mathfrak{Q}$ where $e=2$ in case $(\natural)$ and $e=1$ in case $(\flat)$.
    \end{enumerate}
\end{proposition}
\begin{proof}
We will see in \autoref{section:local_theory_II}, using explicit computations, that $\mathbf{C}$ is lci. The remaining properties are proved as in \autoref{prop:additional_properties_min_model_genus_3}. 
\end{proof}

The following diagram summarizes our construction spreading out \autoref{eqn:generic_construction_II} over $B$. We write $\bP=\bP_{B}(\sV\otimes \sL^{-2})$ for simplicity:
        \begin{equation*}
            \begin{tikzcd}
            & \Bl_{\mathfrak{Q}'}\mathbf{P} \arrow[ddl, bend right, "\mathbf{f}"] 
            \arrow[d, "\mathbf{b}"] & \mathbf{C} \arrow[l, hook']
            \arrow[d]
            & \{\mathfrak{Q},\mathfrak{P}\} \arrow[d] \arrow[l, hook'] \\
            & 
            \mathbf{P} \arrow[dl, bend right, "\mathbf{f}'"] \arrow[d, "\mathbf{q}"] & \mathbf{C}' \arrow[l, hook'] \arrow[d]
            & \{\mathfrak{Q}',\mathfrak{P}\} \arrow[d] \arrow[l, hook']\\
            B
            & \bP \arrow[l, "f"] & \mathbf{E} \arrow[l, hook']
            & \{\mathfrak{F},\mathfrak{E}\} \arrow[l, hook']
        \end{tikzcd}
        \end{equation*}
We denote $\varpi\colon \mathbf{C}\to B$ the induced morphism.  Since $H^0(C,\sO_C)=K$ we have $\varpi_*\sO_\mathbf{C}=\sO_B$, so $\varpi$ is a fibration. We also let $v\colon \mathbf{C}\to \mathbf{E}$ be the induced morphism.

\subsection{Local description and consequences}\label{section:local_theory_II}
We study the local structure of $\mathbf{C}$, and provide the details promised in the previous sub-section.
By \autoref{eqn:local_Weierstrass_simplified_1} we have local affine equations
        $$y^2_\beta+x^3_\beta+a_2^{(\beta)}x_\beta^2
        +a_4^{(\beta)}x_\beta+a_6^{(\beta)}=0
        \quad 
        \text{for }\mathbf{E}\times_B U_\beta$$
on a sufficiently refined affine open cover $\{U_\beta\}$ of $B$. We can assume that the generic equation found in \autoref{lemma:function_field_ext_case_ii} is the equation over, say, $U_0$. Using \autoref{rmk:flag_is_split}, we deduce as in the previous case that $a_6^{(\beta)}$ and $a_2^{(\beta)}$ are squares, that $a_6^{(\beta)}\neq 0$, and that $a^{(\beta)}_4$ is not a square. 

\begin{proposition}
$\mathbf{C}\times_B U_\beta$ is the normalization of $\mathbf{E}\times_B U_\beta$ in $K(\mathbf{E}\times_B U_\beta)\left[ (x_\beta y_\beta)^{1/2}\right]$.
\end{proposition}
\begin{proof}
Indeed, by construction, the morphism $\mathbf{P}\to \mathbb{P}$ is given by extracting $(x_\beta y_\beta)^{1/2}$ over $U_\beta$, and we have seen that $\mathbf{C}$ is the normalization of the inverse image of $\mathbf{E}\times U_\beta$ in $\mathbf{P}\times_B U_\beta$.
\end{proof}

\begin{remark}\label{rmk:transition_fct_of_xy}
Using \autoref{rmk:flag_is_split}, we see that 
$x_\alpha y_\alpha=\varphi_{\alpha\beta}^{10}x_\beta y_\beta$ where $\varphi_{\alpha\beta}$ are the transition functions of $\sN$.
\end{remark}

We compute these normalizations. To simplify the notation, we say that over a suitable open subset $U$ of $B$, we have the main chart of $\mathbf{E}$:      
        \begin{equation}\label{eqn:main_chart_E_II}
        \frac{\sO_U[x,y]}{y^2+x^3+a^2x^2+bx+c^2}, \quad a,b,c\in \sO_B(U),
        \ b\text{ not a square}, \ c\neq 0.
        \end{equation}
The divisor $\mathfrak{F}_U$ is given by $V(x,y+c)$ (this follows from \autoref{rmk:generic_pullback_sections_II}). Since $(y+c)^2=x(b+a^2x+x^2)$, a uniformizer of $\sO_{\mathbf{E},\mathfrak{F}}$ is given by $y+c$, and $x$ has order $2$ along $\mathfrak{F}$.
        
The complement of this main chart in $\mathbf{E}\times_B U$ is the section $\mathfrak{E}_U$. Changing coordinates $y=1/t$ and $x=u/t$, we obtain the presentation at infinity for $\mathbf{E}_U$:
        \begin{equation}\label{eqn:other_chart_E_II}
        \frac{\sO_U[u,t]}{u^3+t+c^2t^3+a^2u^2t+but^2}
        , \quad 
        \mathfrak{E}_U=V(u,t).
        \end{equation}
A uniformizer of $\sO_{\mathbf{E},\mathfrak{E}}$ is given by $u$, and $t$ has order $3$ along $\mathfrak{E}$.

The equation of $\mathbf{C}'\times_B U$ over the main affine chart \autoref{eqn:main_chart_E_II} is given by extracting a square root of $xy$, i.e.\
        \begin{equation}\label{eqn:main_chart_C'_II}
        \textsc{Main chart of }\mathbf{C}':\quad 
        \frac{\sO_U[x,y,s]}{\left(s^2+xy, \ 
        y^2+x^3+a^2x^2+bx+c^2
        \right)} \quad
        a,b,c\in \sO_B(U) \text{ as above.}
        \end{equation}
The divisor $\mathfrak{Q}'_U$ is contained on this main chart of $\mathbf{C}'_U$, and given by $V(x,y+c,s)$. In particular, $\mathfrak{Q}'_U$ is disjoint from the infinity section $\mathfrak{P}_U$. This chart of $\mathbf{C}'_U$ embeds into $\Spec \sO_U[x,y,s]/(s^2+xy)$, which is an affine chart of $\mathbf{P}_U$. The singular locus of $\mathbf{P}_U$ is contained in this chart, and is given by $V(x,y,s)$. 
So $\Sing(\mathbf{P}_U)$ intersects $\mathfrak{Q}'_U$
along $V(x,y,c)$, which is a finite set of points.

Observe that $V(x)=\mathfrak{Q}'_U$ set-theoretically on the main chart \autoref{eqn:main_chart_C'_II} of $\mathbf{C}'_U$. So the complement of $\mathfrak{Q}'_U$ in this chart is the principal open subset $D(x)$. 
Thus:
        \begin{equation}\label{eqn:main_chart_C_minus_Q}
        \textsc{Main chart of }\mathbf{C}_U\setminus \mathfrak{Q}_U: \quad 
        \frac{\sO_U[x^{\pm},s]}{\left((\frac{s^2}{x}+c)^2
        +x(b+a^2x+x^2)\right)},
        \quad \quad
        a,b,c\in \sO_B(U) \text{ as above.}
        \end{equation}
Indeed, using the Jacobian criterion, it is easy to check that the singular locus (resp.\ the non-smooth locus over $U$) of $\mathbf{C}\setminus\mathfrak{Q}_U$ is the preimage of the singular (resp.\ of the non-smooth locus over $U$) of $\mathbf{E}_U\setminus\mathfrak{F}_U$.
        
We compute the normalization of \autoref{eqn:main_chart_C'_II}. Consider the rational function
$w=s/(y+c)$: it satisfies
        $$w^2=\frac{s^2}{(y+c)^2}=
        xy\cdot \frac{b+a^2x+x^2}{x}
        =x^2y+a^2xy+by.$$
Therefore $w\in \Gamma(\mathbf{C}_U,\sO_\mathbf{C})$, and we claim that this yields a presentation of the main chart of $\mathbf{C}_U$:
        \begin{equation}\label{eqn:main_chart_C_II}
        \textsc{Main chart of }\mathbf{C}_U: \quad 
        \frac{\sO_U[x,y,w]}{
        \left(
        w^2+x^2y+a^2xy+by, \ y^2+x^3+a^2x^2+bx+c^2
        \right)
        }.
        \end{equation}
In fact, we already know that this surface is normal away from the preimage of $\mathfrak{F}$. If $\mathbf{b}\in B$ is a closed point, then we have to evaluate the Jacobian matrix at a point $\mathbf{c}\in \mathbf{C}$ where $x(\mathbf{c})=0$ and $y(\mathbf{c})=c(\mathbf{b})$. This matrix is
        $$\begin{pmatrix}
        b(\mathbf{b}) & 0 & 0 & 0  \\
        b(\mathbf{b})+a^2(\mathbf{b})c(\mathbf{b}) &
        b(\mathbf{b}) & 0 & b'(\mathbf{b})c(\mathbf{b})
        \end{pmatrix}$$
where $b'$ is the derivative of $b$. For a general $\mathbf{b}$ this matrix has rank $2$, so our normality claim follows.

Finally we consider $\mathbf{C}\times_B U$ above $\mathfrak{E}_U$, i.e.\ along $\mathfrak{P}_U$. Since $x/y=u$, and extracting $(xy)^{1/2}$ or $(x/y)^{1/2}$ is the same at the level of function fields, we substitute $u=r^2$ in \autoref{eqn:other_chart_E_II} to obtain
        \begin{equation}\label{eqn:other_chart_C_II}
        \textsc{Chart at infinity for }\mathbf{C}\colon \quad 
        \frac{\sO_U[r,t]}{r^6+t+c^2t^3+a^2r^4t+br^2t^2}, \quad 
        \mathfrak{P}_U=V(t,r).
        \end{equation}
Indeed, using the Jacobian criterion, we see that $\mathbf{C}_U\to U$ is smooth along $\mathfrak{P}_U$. Combining this with \autoref{eqn:main_chart_C_II}, we see that $\mathbf{C}$ is an lci surface.

\begin{proposition}\label{prop:mu_2-action_lifts_II}
There is a $\mu_{2,B}$-action on $\mathbf{C}$ such that $v\colon \mathbf{C}\to \mathbf{E}$ is the geometric quotient.
In particular, $H^0(\mathbf{C},T_\mathbf{C})\neq 0$.
\end{proposition}
\begin{proof}
This is similar to the proof of \autoref{prop:mu_2-action_lifts_I}. There is a $\mu_{2,B}$-action on $\mathbf{C}'$, corresponding to a derivation $\partial$, with geometric quotient $\mathbf{E}$: over \autoref{eqn:main_chart_C'_II} it is given by $\partial=s\partial_s$. This derivation lifts to $w\partial_{w}$ on \autoref{eqn:main_chart_C_II}, so $\partial\in H^0(\mathbf{C},T_\mathbf{C})$ defines a $\mu_2$-action on $\mathbf{C}$ with geometric quotient $\mathbf{E}$.
\end{proof}

\begin{proposition}\label{prop:splitting_cover_II}
We have a globally split exact sequence
        $$0\to \sO_\mathbf{E}\overset{\iota}{\longrightarrow} v_*\sO_\mathbf{C}
        \to \pi^*\sN^{5}\otimes \sO(-3\mathfrak{E}+\mathfrak{F})\to 0$$
where $\iota$ is the natural inclusion.  
\end{proposition}
\begin{proof}
The proof is similar to the one of \autoref{prop:splitting_cover}.
Since $v$ is a $\mu_{2,B}$-quotient, the short exact sequence defined by $\iota$ is split. If $\partial\in H^0(\mathbf{C},\Der_k(\mathbf{C})$ is the derivation that defines this action, we have $\coker(\iota)=v_*\sH$ where $\sH$ is the sheaf of those $f\in \sO_\mathbf{C}$ with $\partial(f)=f$. We have seen above that $\partial=w\partial_w$ on \autoref{eqn:main_chart_C_II}. On \autoref{eqn:other_chart_C_II}, we find $\partial=r\partial_r$ since $r=s/y$ and $t=1/y$.

Let $\mathbf{E}^*=\mathbf{E}\setminus (\mathfrak{E}\cup \mathfrak{F})$. Then $v_*\sH$ is generated on $\mathbf{E}^*\times_B U_\alpha$ by $s_\alpha$ (compare \autoref{eqn:main_chart_E_II} and \autoref{eqn:main_chart_C_minus_Q}). At the generic point of $\mathfrak{E}\times U_\alpha$ it is generated by $r_\alpha$, and at the generic point of $\mathfrak{F}\times U_\alpha$ it is generated by $w_\alpha$.

We have $s^2_\alpha=x_\alpha y_\alpha=\varphi_{\alpha\beta}^{10}x_\beta y_\beta=\varphi_{\alpha\beta}^{10}s^2_\beta$ by \autoref{rmk:transition_fct_of_xy}, where $\varphi_{\alpha\beta}$ are the transition functions of $\sN$. So we obtain an isomorphism $v_*\sH|_{\mathbf{E}^*}\cong \pi^*\sN^5|_{\mathbf{E}^*}$. 
Along $\mathfrak{E}\times_B U_\alpha$ we have $s_\alpha=t_\alpha^{-1}\cdot r_\alpha$ 
and $t_\alpha^{-1}$ has order $-3$ along $\mathfrak{E}$. 
Along $\mathfrak{F}\times_B U_\alpha$ we have 
$s_\alpha=(y_\alpha+c_\alpha)\cdot w_\alpha$ and $y_\alpha+c_\alpha$ has order $1$ along $\mathfrak{F}$. Therefore the isomorphism over $\mathbf{E}^*$ extends to
$v_*\sH\cong \pi^*\sN^5\otimes \sO(-3\mathfrak{E}+\mathfrak{F})$, as claimed.
\end{proof}

\begin{remark}
The divisor $\mathfrak{F}$ is $2$-Cartier (see \autoref{prop:relevant_divisors_II} below) but generally not Cartier (the function $x$ cuts out $2\mathfrak{F}$; the function $y$ cuts out $\mathfrak{F}+V(b+a^2x+x^2)$ and these two divisors might intersect). In that case $\coker(\iota)$ is not invertible, and so $v$ is not flat.
\end{remark}

\begin{remark}
We leave the analysis of $\mathbf{C}$ to an interested reader. Let us observe that the analogue of \autoref{prop:smoothness_along_section} might fail in our situation: if $\mathbf{b}\in B$ is a simple zero of $b$ and not a zero of $c$, then $\mathbf{E}$ is singular above $\mathbf{b}$ while $\mathbf{C}$ is not.
\end{remark}

\subsection{Cohomology}\label{section:Cohomology_II}
\begin{lemma}\label{lemma:preparation_cohom_II}
We have
$\pi_*\sO(3\mathfrak{E}-\mathfrak{F})\cong \sL^2\oplus \sL^3$.
Moreover, if $\sM$ is a line bundle on $B$ then
$\chi(\sO(-3\mathfrak{E}+\mathfrak{F})\otimes \pi^*\sM)=-\chi(\sM\otimes\sL^{-1})-\chi(\sM\otimes\sL^{-2})$.
\end{lemma}
\begin{proof}
Clearly $\pi_*\sO(3\mathfrak{E}-\mathfrak{F})$ has no torsion, and hence is a vector bundle on $B$.
To check how it embeds in $\pi_*\sO(3\mathfrak{E})$, we can work locally on $B$: let us use the local presentation \autoref{eqn:main_chart_E_II} of $\mathbf{E}$. Then $1,x,y$ is a basis of $\sO\oplus \sL^2\oplus \sL^3$. The sub-$\sO_B$-module of sections that vanish along $\mathfrak{F}$ is generated by $x$ and $y+c$, and these two sections define a copy of $\sL^2\oplus \sL^3$ inside $\pi_*\sO(3\mathfrak{E})$.

To compute the Euler characteristic, we use the exact sequences
        $$0\to \sO(-(j+1)\mathfrak{E}+\mathfrak{F})
        \to \sO(-j\mathfrak{E}+\mathfrak{F})
        \to \sL^{-j}\otimes \sO_\mathfrak{E}\to 0$$
for $0\leq j\leq 2$, where we have used that $\sO(\mathfrak{F})|_\mathfrak{E}$ is trivial (since the two divisors are disjoint) and that $\sO(\mathfrak{E})|_\mathfrak{E}=\sL$. Twisting the sequences by $\pi^*\sM$ and taking Euler characteristics, we inductively obtain
        $$\chi(\sO(-3\mathfrak{E}+\mathfrak{F})\otimes \pi^*\sM)=
        \chi(\sO(\mathfrak{F})\otimes \pi^*\sM)
        -\sum_{j=0}^2\chi(\sL^{-j}\otimes \sM).$$
To compute the Euler characteristic involving $\sO(\mathfrak{F})$, note that we have an exact sequence
    $$0\to \omega_\mathbf{E}(-\mathfrak{F})\otimes \pi^*\sM^{-1}
    \to \omega_\mathbf{E}\otimes \pi^*\sM^{-1}
    \to (\omega_\mathbf{E}\otimes \pi^*\sM^{-1})|_{\mathfrak{F}}
    \to 0.$$
Since $\mathfrak{F}$ is a section of $\pi$ and as $\omega_\mathbf{E}\cong \pi^*(\sL^{-1}\otimes \omega_B)$, the term on right is $\sM^{-1}\otimes\sL^{-1}\otimes \omega_B\otimes \sO_\mathfrak{F}$. So we can write:
    \begin{eqnarray*}
        \chi(\sO(\mathfrak{F})\otimes \pi^*\sM) &=&
        \chi(\omega_\mathbf{E}(-\mathfrak{F})\otimes\pi^*\sM^{-1}) \\
        &=&
        \chi(\omega_\mathbf{E}\otimes \pi^*\sM^{-1})-
        \chi(\sM^{-1}\otimes\sL^{-1}\otimes \omega_B) \\
        &=&
        \chi(\pi^*\sM)+\chi(\sM\otimes\sL)
    \end{eqnarray*}
where we have used Serre duality (for reflexive sheaves) for the first and last equalities, and the previous short exact sequence for the second equality. Finally $\chi(\pi^*\sM)=\chi(\sM)-\chi(\sM\otimes \sL)$ by \autoref{lemma:cohom_pullback_of_N}. Putting everything together yields the desired expression for $\chi(\sO(-3\mathfrak{E}+\mathfrak{F})\otimes \pi^*\sM)$.
\end{proof}

\begin{proposition}\label{prop:cohom_of_C_II}
We have: $h^0(\sO_\mathbf{C})=1$, 
$h^2(\sO_\mathbf{C})=-3\deg\sL-3\chi(\sO_B)$
and
    $h^1(\sO_\mathbf{C})
    = h^1(\sO_B)$.
\end{proposition}
\begin{proof}
Clearly $h^0(\sO_\mathbf{C})=1$. To compute $h^2(\sO_\mathbf{C})=h^0(\omega_\mathbf{C})$, we apply $\sHom(-,\omega_\mathbf{E})$ to the split exact sequence of \autoref{prop:splitting_cover_II}. We obtain a split exact sequence
    $$0\to \omega_\mathbf{E}(3\mathfrak{E}-\mathfrak{F})\otimes \pi^*\sN^{-5}
    \to \sHom(v_*\sO_\mathbf{C},\omega_\mathbf{E})
    \to \omega_\mathbf{E}\to 0$$
(the fact that it is exact on the right follows from the existence of a splitting).
By finite duality, the term in the middle is $v_*\omega_\mathbf{C}$. From there we compute $h^2(\sO_\mathbf{C})$ and $\chi(\sO_\mathbf{C})$ exactly as in the proof of \autoref{prop:cohom_of_C_I}, using \autoref{lemma:preparation_cohom_II} at the appropriate places: we leave the details to the reader.
\end{proof}

Using the previous result, we see that the proof of \autoref{prop:Picard_scheme_I} carries over to our situation, so we have:

\begin{proposition}\label{prop:Picard_scheme_II}
$\Pic^0_{\mathbf{C}/k}$ is reduced. \hfill \qedsymbol
\end{proposition}

\subsection{Divisors}\label{section:Divisors_I}

\begin{proposition}\label{prop:relevant_divisors_II}
\begin{enumerate}
    \item The statement of \autoref{lemma:Pic_along_homeo} holds in our situation.
    \item $\mathfrak{P}$ is Cartier, $v^*\sO(\mathfrak{E})=\sO(2\mathfrak{P})$, and $\mathfrak{P}^2=\frac{1}{2}\deg \sL$.
    \item The divisor $\mathfrak{Q}$ is $\bQ$-Cartier, disjoint from $\mathfrak{P}$, and $\mathfrak{Q}^2=\frac{-2}{e^2}\deg \sL$
    where $e=2$ in case $(\natural)$ and $e=1$ in case $(\flat)$.
\end{enumerate}
\end{proposition}
\begin{proof}
For the first two items, the same arguments as in \autoref{section:divisors_I} apply. 
To show that $\mathfrak{Q}$ is $\bQ$-Cartier and compute $\mathfrak{Q}^2$, let us first consider the image $\mathfrak{F}$ of $\mathfrak{Q}$ in $\mathbf{E}$. Locally over $B$, we have $\mathfrak{F}_U=V(x_U,y_U+c_U)$ in \autoref{eqn:main_chart_E_II}.
The function $x_U$ vanishes with order $2$ along $\mathfrak{F}_U$ and has a pole of order $2$ along $\mathfrak{E}_U$, and is invertible along the other prime divisors. So $\sO(-2\mathfrak{F}+2\mathfrak{E})\cong \pi^*\sL^2$ globally (cf.\ \autoref{rmk:flag_is_split}). As $\mathfrak{F}$ is a section of $\pi$ and is disjoint from $\mathfrak{E}$ (because $\mathfrak{Q}'$ is disjoint from $\mathfrak{P}$), we obtain
$\sO(-2\mathfrak{F})|_{\mathfrak{F}}\cong \sL^2$. 
Now we have $v^*\sO(-2\mathfrak{F})=\sO(-2e\mathfrak{Q})$ and $\mathfrak{Q}\to \mathfrak{F}$ is purely inseparable of degree $2/e$. Thus $-2e\mathfrak{Q}^2=\frac{4}{e}\deg \sL$, from which the formula for $\mathfrak{Q}^2$ follows.
\end{proof}

As in \autoref{section:divisors_I}, we let $\mathfrak{S}$ be the curve of cusps of $\mathbf{E}$, and $\mathfrak{D}$ be the set-theoretic preimage of $\mathfrak{S}$ in $\mathbf{C}$.

\begin{lemma}\label{prop:curve_of_canonical_sing_II}
The divisors $\mathfrak{D}$ and $\mathfrak{P}$ are disjoint. Moreover $\sO(\mathfrak{D})\cong \sO(4\mathfrak{P})\otimes \varpi^*\sL^{-2}$.
\end{lemma}
\begin{proof}
Looking at \autoref{eqn:main_chart_E_II}, we see that the function $x^2_U+b_U$ on $\mathbf{E}_U$ has a zero of order $2$ along $\mathfrak{S}_U$ and a pole of order $4$ along $\mathfrak{E}_U$. From there we argue as in \autoref{prop:curve_of_canonical_sing}.
\end{proof}

\begin{remark}\label{rmk:num_class_Q}
The proof of \autoref{prop:relevant_divisors_II} shows the following: in $\Num(\mathbf{C})_\mathbb{Q}$, the class of $\mathfrak{Q}$ belongs to the sub-space generated by the classes of $\mathfrak{P}$ and of a fiber $\mathfrak{f}$.
The conditions $\mathfrak{D}\cdot \mathfrak{f}=4$ and $\mathfrak{D}\cdot \mathfrak{P}=0$, given by \autoref{prop:curve_of_canonical_sing_II}, imply $\mathfrak{D}\equiv 4\mathfrak{P}-2\deg(\sL)\cdot \mathfrak{f}$ in $\Num(\mathbf{C})_\bQ$.
\end{remark}

\begin{lemma}
$\sO(-\mathfrak{P})|_\mathfrak{P}\cong \sN^{-1}$.
\end{lemma}
\begin{proof}
From \autoref{eqn:other_chart_C_II} we see that a generator of $\sO(-\mathfrak{P})$ along $\mathfrak{P}_U$ is $t=u^{1/2}=x^{1/2}y^{-1/2}$. Using \autoref{lemma:maps_line_bundles} we deduce that $\sO(-\mathfrak{P})|_\mathfrak{P}\cong \sN^{-1}$.
\end{proof}

The proof of the following proposition is the same as in \autoref{prop:numerical_group_divisors}.

\begin{proposition}
Suppose that the singularities of $\mathbf{E}$ are all rational double points. Then the $\bQ$-vector space $\Num(\mathbf{C})_\bQ$ is generated by $\mathfrak{P}$ and by the class of a fiber of $\varpi$. \hfill \qedsymbol
\end{proposition}





\subsection{Canonical sheaf}

\begin{proposition}\label{prop:can_div_on_spread_out_II}
We have $\omega_{\mathbf{C}}\cong 
    \sO_{\mathbf{C}}(6\mathfrak{P}-e\mathfrak{Q})\otimes \varpi^*(\sN^{-7}\otimes \omega_B)$,
where $e=2$ in case $(\natural)$ and $e=1$ in case $(\flat)$.
\end{proposition}
\begin{proof}
The proof is exactly the same as for \autoref{prop:can_div_on_spread_out}. The differences lie in the computation
    $$\left(\mathbf{b}^*\omega_\mathbf{P}(\mathbf{C}')\right)|_\mathbf{C}=
    \left(\omega_{\Bl_{\mathfrak{Q}'}\mathbf{P}}(\mathbf{C}+\Exc(\mathbf{b}))
    \right)|_\mathbf{C}
    =\omega_\mathbf{C}(e\mathfrak{Q}),$$
and in the application of \autoref{lemma:can_div_qt} since in the present case we have $\mathscr{L}=\sN$.
\end{proof}

The distinction between cases $(\natural)$ and $(\flat)$ has only a minor influence on the numerical properties of $K_\mathbf{C}$:

\begin{corollary}
We have $K_{\mathbf{C}}^2=-12\deg \sL+8\deg\omega_B$ and
$K_{\mathbf{C}}\cdot \mathfrak{P}=\deg \omega_B-\frac{1}{2}\deg\sL$. Moreover, $K_{\mathbf{C}}\cdot \mathfrak{Q}=\frac{1}{e}\left(2\deg \omega_B-5\deg\sL\right)$ where $e=2$ in case $(\natural)$ and $e=1$ in case $(\flat)$.
\end{corollary}

\subsection{Positivity of the canonical sheaf}\label{section:Positivity_II}

\begin{proposition}\label{prop:conditions_for_general_type_II}
In $\Num(\mathbf{C})_\mathbb{Q}$ we have $K_\mathbf{C}\equiv 4\mathfrak{P}+(\deg\omega_B-5\deg\sN)\mathfrak{f}$.
In particular, the statement of \autoref{prop:conditions_for_general_type_I} also holds in our situation.
\end{proposition}
\begin{proof}
Combining \autoref{rmk:num_class_Q} with $\mathfrak{Q}\cdot \mathfrak{P}=0$ and $\mathfrak{Q}\cdot \mathfrak{f}=2/e$, we find
$\mathfrak{Q}\equiv \frac{2}{e}\mathfrak{P}-\frac{1}{e}\deg\sL$ and thus
$K_\mathbf{C}\equiv 4\mathfrak{P}+(\deg\omega_B-5\deg\sN)\mathfrak{f}$. So numerically there is no difference with the case studied in \autoref{section:cover_Weierstrass_models_I}, and the proof of \autoref{prop:conditions_for_general_type_I} applies.
\end{proof}

The exceptional cases are the same as in 
\autoref{example:special_case_2} and \autoref{example:special_case_3}.

\section{Comparison with the family from \cite{Hilario_Stoehr_Fibration_plane_quartics}}\label{section:examples}
In this section we compare the construction of \cite[\S 6]{Hilario_Stoehr_Fibration_plane_quartics} with ours. The base curve is $\bP^1$, with coordinate $t$, and the regular non-smooth $k(t)$-curve $C$ is $V(Y^4+XZ^3+tX^4)$. So $C$ belongs to the family $(i)$ of \autoref{HS_thm}, with $a=0=b$. Its normalized Frobenius twist is the quasi-elliptic curve $E/k(t)$ given by the cubic $UV^2+W^3+tU^3$.
The morphism $C\to E$ sends the $k(t)$-point $\mathfrak{p}=[0:0:1]$ of $C$ to $\mathfrak{e}=[0:1:0]\in E(k(t))$.

We follow \emph{op.cit.}\ to construct the minimal Weierstrass model of $E$. We start with the surface
        $$S'=V(T_0(UV^2+W^3)+T_1U^3)\subset \bP^2_{UVW}\times \bP^1.$$
It has the section $[0:1:0]\times \bP^1$, and a unique singular point $p'=[0:1:0]\times [0:1]$. The generic fiber of the projection $S'\to \bP^1$ is isomorphic to $E$, and the fiber above $[0:1]$ is a triple line.
The minimal resolution $\widetilde{S}'$ of $S'$ is the minimal regular model of $E$, and $p'$ is a canonical $A_8$ singularity.
The strict transform $H'\subset \widetilde{S}'$ of the section on $S'$ is semi-ample over $\bP^1$, and induces a relative contraction $\widetilde{S}'\to T'$. Here $T'$ has a unique $E_8$-singularity, cf.\  Figure 2 in \emph{op.cit.}, and $\pi'\colon T'\to \bP^1$ has the induced section $H'_{T'}$. So $(T',H'_{T'})\to \bP^1$ is the minimal Weierstrass model of $(E,\mathfrak{e})$. 

We obtain a model of $C$ over $\bP^1$ by normalizing $T'$ in $k(C)$. It has the following unsatisfying property:

\begin{lemma}
Let $\mu\colon \widetilde{T}'\to T'$ be a proper birational morphism from a normal surface, which is an isomorphism above $H'_{T'}$. Let $\widetilde{T}$ be the normalization of $\widetilde{T}'$ in $k(C)$. Then the induced morphism $\widetilde{T}\to \bP^1$ is not smooth along of the closure of $\mathfrak{p}\in \widetilde{T}_{k(t)}$.
\end{lemma} 
\begin{proof}
Let $v\colon \widetilde{T}\to \widetilde{T}'$ be the normalization morphism.
Let $\mathbf{p}\subset \widetilde{T}$ and $\mathbf{e}\subset \widetilde{T}'$ be the closures of $\mathfrak{p}$ and $\mathfrak{e}$ respectively. By hypothesis $\mu^*\sO_{T'}(H'_{T'})=\sO_{\widetilde{T}'}(\mathbf{e})$ and so $v^*\sO(\mathbf{e})=\sO(2\mathbf{p})$. Using \autoref{prop:inv_min_Weierstrass_model} we get
    $$\deg R^1\pi'_*\sO_{T'}=
    \sO(H'_{T'})^2=\sO(\mathbf{e})^2=
    \frac{4}{\deg v}\sO(\mathbf{p})^2=2\sO(\mathbf{p})^2$$
and $\deg R^1\pi'_*\sO_{T'}=-\chi(\sO_{T'})=-\chi(\sO_{S'})$. The second projection $S'\to \bP^2$ is birational, so $S'$ is rational and so $\deg R^1\pi'_*\sO_{T'}=-1$. Therefore $\sO(\mathbf{p})^2=-1/2$. So $\widetilde{T}$ cannot be regular, let alone smooth over $\bP^1$, along $\mathbf{p}$.
\end{proof}

Another model of $C$ is constructed in \emph{op.cit.}\ as follows. We start with the surface
        $$S=V(T_0(Y^4+XZ^3)+T_1X^4)\subset 
        \bP^2_{XYZ}\times \bP^1_{T_0T_1}, 
        \quad T_1/T_0=t,$$
which is normal with a unique singular point $p=[0:0:1]\times [0:1]$. The projection
$S\to \bP^1$ has the section $[0:0:1]\times \bP^1$: the generic fiber is isomorphic to $C$, the fibers above $[1:c]$ belong to the family $(i)$ of \autoref{HS_thm}, and the fiber above $[0:1]$ is a quadruple line. 
As it turns out,
the minimal resolution $\widetilde{S}\to S$ is the minimal regular model of $C$, and the singularity $p$ is canonical of type $A_{15}$.
Let $H\subset \widetilde{S}$ be the strict transform of the section.

\begin{proposition}\label{prop:model_from_HS}
The line bundle $\sO(H)$ is semi-ample over $\bP^1$: let $\widetilde{S}\to T$ be the induced contraction. Then:
    \begin{enumerate}
        \item $T$ is a relative quartic in $\bP(\sO(-4)\oplus \sO(-3)\oplus \sO)$;
        \item $T\to \bP^1$ has integral fibers, and is smooth in a neighbourhood of the induced section $H_T$.
    \end{enumerate}
\end{proposition}
\begin{proof}
Let $f\colon \widetilde{S}\to \bP^1$ be the structural morphism. Clearly $\sO(H)$ is big and nef over $\bP^1$, so for $n\gg 0$ the divisor $H+nf^*[1:0]$ is nef and big on $\widetilde{S}$. Since $\widetilde{S}$ and $H+nf^*[1:0]$ are defined over $\overline{\bF}_2$, it follows from Keel's theorem that $H+nf^*[1:0]$ is semi-ample. In particular it is $f$-semi-ample, and thus $H$ is $f$-semi-ample. The induced morphism $\mu\colon \widetilde{S}\to T$ to a normal surface is an isomorphism over $D(T_0)=\bA^1_t$ since $\widetilde{S}_{\bA^1_t}\cong S_{\bA^1_t}\to \bA^1_t$ has integral fibers. Over $[0:1]$, the morphism $\mu$ contracts all the curves $E$ and $E^{(i)}_j$ from \cite[Figure 1]{Hilario_Stoehr_Fibration_plane_quartics}, except $E^{(1)}_2$ whose strict transform becomes the fiber of $\varphi\colon T\to \bP^1$ over $\infty=[0:1]$. By \cite[(3)]{Hilario_Stoehr_Fibration_plane_quartics}, this fiber is reduced. 

To describe explicitly $T$, we consider $\sV=\varphi_*\sO(4H)$: it is a torsion-free, hence locally free sheaf on $\bP^1$. Let $X,Y,Z\in H^0(S,\sO_S(1))$ be the global sections given by the homogeneous coordinates of $\bP^2$: since $\widetilde{S}$ is birational to $S$, we regard the ratios $X/Z$, etc., as rational functions on $\widetilde{S}$.

We restrict first over $\bA^1_t$: recall that the morphism $\widetilde{S}_{D(t)}\to S_{D(t)}$ is an isomorphism. On the chart $Z=1$, letting $\bar{y}=Y/Z$ and $\bar{x}=X/Z$, the equation of $S$ is $\bar{y}^4+\bar{x}+t\bar{x}^4$ and $H$ is the relative origin $(\bar{x}=0=\bar{y})$. We have $x=y^4\cdot \text{(unit)}$, so the divisor of $X$ as a global section of $\sO_S(1)$ over $\bA^1_t$ is exactly $4H$. So $\sV|_{\bA^1_t}\cong \phi_*\sO_S(1)|_{\bA^1_t}$, which is locally free of rank $3$. A basis is given by
        $$\sV|_{\bA^1_t}=\sO_{\bA^1}\cdot 1 \oplus 
        \sO_{\bA^1}\cdot (Y/X) \oplus \sO_{\bA^1}\cdot (Z/X).$$
To describe $\sV$ over $\infty$, we must find which rational section 
$\xi=\alpha+ \beta s^3(Y/X)+\gamma s^4(Z/X)$ of $\sV$ is defined at $\infty$, where $\alpha,\beta,\gamma \in k(t)$ and $s=1/t$ (the powers of $s$ will simplify the computations below). Viewing $\xi$ as a rational function on $T$, and using that $\sO(4H)$ is reflexive, we get that $\xi\in \sV_\infty$ if and only if the valuation of $\xi$ along $T_\infty=E_2^{(1)}$ is $\geq 0$.

The center of $E_2^{(1)}$ on $S$ is the singular point $p$, which belongs to the affine chart where $Z=1$, $T_1=1$ and the equation of $S$ is $s(v^4+u)+u^4$ with $s=1/t$, $Y/X=v/u$ and $Z/X=1/u$. We change coordinates as follows:
define successively $w=s+u^3$, $u_1=u+v^4$ and $r=w+u_1^2v^4+u_1v^8+v^{12}$. Then the equation of $S$ becomes $u_1r=v^{16}$, which makes clear that $p\in S$ is an $A_{15}$-singularity. The divisor $E^{(1)}_2$ is the one that appears during the last blow-up of the minimal resolution sequence (cf.\ \cite[Figure 1]{Hilario_Stoehr_Fibration_plane_quartics}). So one finds
        $$\ord_{E^{(1)}_2}(u_1)=15, \ \ord_{E^{(1)}_2}(r)=1, 
        \ord_{E^{(1)}_2}(v)=1.$$
It follows that $\ord_{E^{(1)}_2}(Y/X)=-3$ and $\ord_{E^{(1)}_2}(Z/X)=-4$: so $\ord_{E^{(1)}_2}(\xi)\geq 0$ is equivalent to $\alpha,\beta,\gamma\in\sO_{\bP^,\infty}$. This shows that $\sV$ is generated at $\infty$ by $1$, $s^3(Y/X)$ and $s^4(Z/X)$; by \autoref{lemma:maps_line_bundles} we get a map
    $$(1_{\bA^1},1_\infty)\oplus ((Y/X)_{\bA^1},s^3(X/Y)_\infty)
    \oplus ((Z/X)_{\bA^1},s^4(Z/Y)_\infty)\colon 
    \sO\oplus \sO(-3)\oplus \sO(-4)\overset{\sim}{\longrightarrow}\sV$$
which is an isomorphism as it is locally so. The equation of $T$ over $\bA^1$ is that of $S$, i.e.\ $Y^4+XZ^3+tX^4=0$. To obtain the equation over $\infty$, we multiply by $s^{12}$ and use $X'=X$, $Y'=s^3Y$ and $Z'=s^4Z$ to get $Y'^4+X'Z'^3+s^{11}X'^4=0$. This proves that $T$ is a relative quartic in $\bP(\sV)$, and that it has integral fibers over $\bP^1$. Smoothness along $H_T=\mu_*H$ follows from the fact that $\mu$ is an isomorphism in a neighbourhood of $H$.
\end{proof}

Next, we describe one model of $C$ using our method. Following \autoref{prop:adapted_split_model_exists}, we consider $t$ as a global section of the line bundle $\sO(6\cdot [0:1])$. Over $D(t)$ we take the relative cubic $(UV^2+W^3+tU^3=0)$, 
over $D(s)$ with $s=1/t$ we take $(U'V'^2+W'^3+s^{11}U'^3=0)$, and their gluing over $\bP^1$ is specified by $U'=U$, $V'=s^3V$ and $W'=s^4W$. We obtain a Weierstrass model $\pi\colon (\mathbf{E},\mathfrak{E})\to \bP^1$ of $(E,\mathfrak{e})$ with $R^1\pi_*\sO_\mathbf{E}\cong \sO(-2)$. It has a unique singular point $q$ over $(s=0)$, which is a Gorenstein elliptic singularity. Indeed, if $W\to E$ is the minimal resolution, then by the Leray spectral sequence we get
    $$p_g(q)=\chi(\sO_\mathbf{E})-\chi(\sO_W)=-\deg R^1\pi_*\sO_\mathbf{E}+\deg R^1\pi'_*\sO_{T'}=2-1=1.$$
Let $\mathbf{C}$ be the normalization of $\mathbf{E}$ inside $k(C)$: this is the model of $C$ obtained from $\mathbf{E}$ using the method of \autoref{section:cover_Weierstrass_models_I}. 
Interestingly, we recover the model $T$ constructed in \autoref{prop:model_from_HS}:

\begin{proposition}
There is a $\bP^1$-isomorphism $\mathbf{C}\cong T$.
\end{proposition}
\begin{proof}
Consider the $\bA^1_t$-morphism
        $$\nu\colon (T\setminus H_T)_{\bA^1_t}\to 
        (\mathbf{E}\setminus \mathfrak{E})_{\bA^1_t}, \quad 
        (y,z,t)\mapsto (v,w,t)=(y^2,z,t)$$
with $y=Y/X$, $z=Z/X$, $v=V/U$, $w=W/U$. This is well-defined, since the source is the hypersurface $(y^4+z^3+t=0)$ and the target is $(v^2+w^3+t=0)$. Clearly $\nu$ is purely inseparable of degree $2$. Let $\bar{y}=Y/Z$, $\bar{x}=X/Z$, $\bar{u}=U/V$ and $\bar{w}=W/V$. The equation of $T_{\bA^1}$ near $H_T$ is $(\bar{y}^4+\bar{x}+t\bar{x}^4=0)$ with $H_T=(\bar{y}=0=\bar{x})$: since $\bar{x}(1+t\bar{x}^3)=\bar{y}^4$ we see that $(\bar{y},t)$ is a system of coordinates along $H_T$. Similarly, the equation of $\mathbf{E}_{\bA^1}$ near $\mathfrak{E}$ is $(\bar{u}+\bar{w}^3+t\bar{u}^3=0)$ with $\mathfrak{E}=(\bar{u}=0=\bar{w})$, and $(\bar{w},t)$ is a system of coordinates along $H_T$. We have $\mu^*(\bar{u})=\bar{x}^2/\bar{y}^2$ and $\mu^*(\bar{w})=\bar{x}/\bar{y}^2$, which are regular functions along $H_T$: this implies that $\nu$ extends to a function $T_{\bA^1}\to \mathbf{E}_{\bA^1}$. Since the hypersurfaces defining $T$ and $\mathbf{E}$ over $\infty$ are obtained by multiplying the equations over $\bA^1$ by $s^{12}$, we see that $\nu$ extends to a finite $\bP^1$-morphism $T\to \mathbf{E}$ (\footnote{
    It is interesting to note that the same formulas yield maps $S\dashrightarrow S'$ and $\widetilde{S}\dashrightarrow \widetilde{S}'$, as explained in \cite[\S 6]{Hilario_Stoehr_Fibration_plane_quartics}, which are \emph{not} defined everywhere.
}).

Since $T$ is normal, $\nu$ presents $T$ as the normalization of $\mathbf{E}$ into $k(T)=k(C)$. Since $\mathbf{C}$ can also be described as this normalization, we obtain a $\mathbf{E}$-isomorphism $T\cong \mathbf{C}$ and the statement follows.
\end{proof}

Finally, let us summarize the other properties of $\varpi\colon \mathbf{C}\to \bP^1$ that we know from \autoref{section:cover_Weierstrass_models_I} or that can be deduced from the explicit construction above:
\begin{proposition}
\begin{enumerate}
    \item $h^1(\sO_\mathbf{C})=0$, $h^2(\sO_\mathbf{C})=5$;
    \item $K_\mathbf{C}\cong \sO(4\mathfrak{P})\otimes \varpi^*\sO(3)$ with self-intersection $8$;
    \item $\mathfrak{P}$ is a $(-1)$-curve, and its contraction is a canonically polarized surface;
    \item $\mathbf{C}$ has a unique singular point $w$, above $q\in \mathbf{E}$; the minimal resolution is given by $\widetilde{S}\to T\cong \mathbf{C}$;
    \item $\sO_{\mathbf{C},w}$ is Gorenstein, but it is neither log canonical, elliptic, nor $F$-pure.
    \hfill \qedsymbol
\end{enumerate}
\end{proposition}

\appendix
\section{Weierstrass models of 
(quasi-)elliptic curves}\label{section:appendix_Weierstrass_models}
In this appendix we gather some material about Weierstrass models of pointed (quasi-)elliptic curves over function fields. This material is well-known to the experts, but we could not find an adequate reference that covers both the elliptic and the quasi-elliptic cases. We follow closely \cite{Conrad_Minimal_models_elliptic_curves} and \cite{Cossec_Dolgachev_Liedtke_Enriques_surfaces_I}, using inputs from \cite{Deligne_Formulaire}
to generalize some arguments.

\medskip
In what follows, $k$ is an algebraically closed field of arbitrary characteristic, and $B$ is a connected regular scheme, essentially of finite type over $k$, of dimension one. We usually have two cases in mind: $B$ is an excellent DVR (possibly henselian or complete) with residue field $k$; or $B$ is a regular proper curve over $k$. In any case, we let $K$ denote the function field of $B$.

\subsection{Weierstrass models}
\begin{definition}
An \emph{elliptic curve} (resp.\ a \emph{quasi-elliptic curve}) over $K$ is a regular proper $K$-scheme $E$ together with a $K$-point $e\in E(K)$ such that: 
    \begin{itemize}
        \item $H^0(E,\sO_E)=K$, $\dim_K H^1(E,\sO_E)=1$;
        \item $E\to \Spec(K)$ is smooth (resp.\ $E\to \Spec(K)$ is \emph{not} smooth).
    \end{itemize}
\end{definition}

Notice that $E\to \Spec(K)$ is necessarily smooth at $e$ 
\cite[Exposé II, Corollaire 5.3]{SGA1}. If $E$ is not smooth over $K$, it is well-known that $E\times_K \overline{K}$ is a rational curve with a unique cuspidal singularity and that the characteristic is $2$ or $3$ (this goes back at least to Tate; see the introduction of \cite{Hilario_Turning_non-smth_pts_into_rational_ones}). Let us a fix a (quasi-)elliptic curve $(E/K,e)$ over $K$ in what follows.

\begin{definition}
A \emph{Weierstrass model} for $E/K$ over $B$ is the data of a scheme morphism $\pi\colon \mathbf{E}\to B$, together with a $K$-isomorphism $i\colon \mathbf{E}_K\cong E$ such that:
    \begin{itemize}
        \item $\mathbf{E}$ is normal, $\pi$ is proper and flat, $\pi_*\sO_\mathbf{E}=\sO_B$;
        \item the geometric fibers of $\pi$ are irreducible;
        \item the closure $\mathfrak{E}$ of the $K$-point $i^{-1}(e)\in \mathbf{E}(K)$ belongs to the smooth locus of $\pi$.
    \end{itemize}
A morphism of Weierstrass models $(\pi\colon \mathbf{E}\to B,i)\to (\pi'\colon \mathbf{E}'\to B,i')$ is a $B$-morphism $\phi\colon \mathbf{E}\to \mathbf{E}'$ such that $i'\circ \phi_K=i$.
\end{definition}

\begin{lemma}\label{lemma:morphism_is_isomorphism}
Let $(\pi\colon \mathbf{E}\to B,i)$ and $(\pi'\colon \mathbf{E}'\to B,i')$ be two Weierstrass models of $E/K$. Then the set of morphisms of Weierstrass models between the two is either empty, or a single isomorphism.
\end{lemma}
\begin{proof}
Let $\phi\colon \mathbf{E}\to \mathbf{E}'$ be a morphism of Weierstrass models. Then $\phi$ is proper and birational, hence surjective. Since the fibers of the models are irreducible, we deduce that $\phi$ is quasi-finite, hence finite. As $\mathbf{E}'$ is normal we deduce that $\phi$ is an isomorphism. Since $\phi_K=i'^{-1}\circ i$ is prescribed by the data, by separatedness over $B$ we get that the extension $\phi$ is unique if it exists.
\end{proof}

\begin{remark}
Let $(\mathbf{E},i)$ be a Weierstrass model of $E$ over $B$, and let $\phi\in \Aut_K(E)$. Then $\phi$ extends uniquely to a birational map of Weierstrass models $\Phi\colon (\mathbf{E},i)\dashrightarrow (\mathbf{E},i\circ\phi^{-1})$, but usually $\Phi$ is not defined everywhere. See \autoref{cor:automo_min_model} for a special case.
\end{remark}

From now on we usually drop the $i$ from our notation, to highlight instead the closure $\mathfrak{E}$ of the $K$-rational point $e$. If we disregard the data of the isomorphism $i\colon \mathbf{E}_K\cong E$, then $\mathbf{E}\to B$ is a \emph{genus one curve over $B$} in the sense of \cite{Deligne_Formulaire}.
In particular, the geometric fibers of $\pi$ are integral curves of genus $1$. If $E$ is not smooth over $K$, then every geometric fiber has a unique, cuspidal, singularity.

Let us fix $(\pi\colon \mathbf{E}\to B,\mathfrak{E})$ a Weierstrass model of $(E/K,e)$: then $\mathfrak{E}$ is a section of $\pi$. Following \cite{Deligne_Formulaire}, if $\sigma\colon B\to \mathfrak{E}$ is the said section, we let 
    $$\sL^{-1}=\sigma^*\left( 
    \Omega^1_{\mathbf{E}/B} \otimes \sO_{\mathfrak{E}}
    \right).$$
Since $\pi$ is smooth of relative dimension one along $\mathfrak{E}$, the sheaf $\Omega^1_{\mathbf{E}/B}$ is invertible in a neighbourhood of $\mathfrak{E}$. So $\sL^{-1}$ is invertible, and we denote its inverse by $\sL$.

Since $\pi$ is a lci morphism, the complex $\pi^!\sO_B$ has only one non-zero cohomology group, namely the relative canonical sheaf $\omega_{\mathbf{E}/B}$, which is invertible on $\mathbf{E}$. Using duality along $\pi$, one shows that 
$\pi_*\omega_{\mathbf{E}/B}\cong \sL^{-1}$ and $\pi^*\sL^{-1}\cong \omega_{\mathbf{E}/B}$, that the pushforward operation $\pi_*\omega_{\mathbf{E}/B}$ commutes with base-change: see \emph{op.cit.} In particular, we obtain that the canonical sheaf of any fiber is globally trivial, i.e.\ $\omega_{\mathbf{E}_b/k(b)}\cong \sO_{\mathbf{E}_b}$.

\begin{proposition}\label{prop:can_sheaf_Weiestrass_model}
We have:
    \begin{enumerate}
        \item $\omega_\mathbf{E}\cong \pi^*(\sL^{-1}\otimes \omega_B)$;
        \item $\sL\cong R^1\pi_*\sO_\mathbf{E}$;
        \item $\sO_B\cong \pi_*\sO(\mathfrak{E})$;
        \item for $n>0$, the sheaf $\pi_*\sO(n\mathfrak{E})$ is a vector bundle of rank $n$, and 
                $$\coker\big(
                \pi_*\sO(n\mathfrak{E})\longrightarrow
                \pi_*\sO((n+1)\mathfrak{E})
                \big)
                \cong \sL^{n+1}.$$
    \end{enumerate}
\end{proposition}
\begin{proof}
Since $\pi$ is a lci morphism and $B$ is regular, we deduce that $\mathbf{E}$ has only lci singularities. So its dualizing complex $\omega^\bullet_{\mathbf{E}/k}=(\mathbf{E}\to \Spec(k))^!\sO_{\Spec(k)}$ is quasi-isomorphic, up to a shift, to the invertible canonical sheaf $\omega_\mathbf{E}$. In this situation we have $\omega_{\mathbf{E}/B}\cong \omega_\mathbf{E}\otimes \pi^*\omega_B^{-1}$ and so the first item follows.
The other assertions are proved as in \cite[Lemma 4.4.1]{Cossec_Dolgachev_Liedtke_Enriques_surfaces_I}, since the three hypothesis listed on pp.393-394 of \emph{op.cit.}\ are verified in our situation; see also
\cite[p.2]{Deligne_Formulaire}.
\end{proof}

Let us record:
\begin{lemma}\label{lemma:cohom_pullback_of_N}
Suppose that $B$ is proper, and let $\mathcal{M}$ be a line bundle on $B$. Then
$\chi(\pi^*\sM)=\chi(\sM)-\chi(\sM\otimes \sL)$.
\end{lemma}
\begin{proof}
We have $h^0(\pi^*\sM)=h^0(\sM)$ by the projection formula since $\pi_*\sO_\mathbf{E}=\sO_B$. The five terms exact sequence of the Leray spectral sequence for $\pi$ yields
$h^1(\pi^*\sM)=h^1(\sM)+h^0(\sM\otimes \sL)$. Finally, by Serre duality and \autoref{prop:can_sheaf_Weiestrass_model} we have
$h^2(\pi^*\sM)=h^0(\pi^*\sM^{-1}\otimes \omega_\mathbf{E})
=h^0(\sM^{-1}\otimes \sL^{-1}\otimes \omega_B)=h^1(\sM\otimes \sL)$. The statement follows.
\end{proof}

\begin{proposition}\label{prop:curve_of_cusps}
If $E$ is not $K$-smooth, then:
the closure $\mathfrak{S}$ of the unique non-smooth point of $\mathbf{E}_K$ is the ``\emph{curve of cusps}" which is purely inseparable of degree equal to the characteristic over $B$. Moreover, $\mathfrak{S}$ and $\mathfrak{E}$ are disjoint.
\end{proposition}
\begin{proof}
The non-smooth locus of $\pi$ is closed, so it contains $\mathfrak{S}$. It is disjoint from $\mathfrak{E}$ as the latter is contained in the smooth locus. The degree of $\mathfrak{S}\to B$, understood as the degree of the induced extension of function field, can be computed on any normal model of $E$ over $B$: so the first assertion follows from \cite[Proposition 1]{Bombieri_Mumford_Enriques_classification_in_char_p_III}.
\end{proof}

\noindent 
We introduce the \emph{discriminant} $\Delta$ of $\mathbf{E}\to B$:
    \begin{itemize}
        \item If $E$ is $K$-smooth, then $0\neq \Delta\in H^0(B,\sL^{-12})$ is defined in \cite[(4.4.13), (4.4.14), (4.4.18)]{Cossec_Dolgachev_Liedtke_Enriques_surfaces_I}. The divisor associated to $\Delta$ detects singular fibers of $\pi$, cf.\ \cite[Proposition 4.4.9]{Cossec_Dolgachev_Liedtke_Enriques_surfaces_I}.

        \item If $E$ is not $K$-smooth, then
        $0\neq \Delta\in H^0(B, \sL^{-12}\otimes \omega_B^2)$ is defined in \cite[(4.4.33)]{Cossec_Dolgachev_Liedtke_Enriques_surfaces_I}. The divisor associated to $\Delta$ detects fibers of $\pi$ that have other singularities besides the cusp inherited from the generic fiber, see \cite[Proposition 4.4.12]{Cossec_Dolgachev_Liedtke_Enriques_surfaces_I}.
    \end{itemize}

\begin{proposition}\label{prop:deg_fundamental_line_bundle}
Assume that $B$ is proper. 
    \begin{enumerate}
        \item If $E$ is $K$-smooth: then $\deg \sL\leq 0$, with equality if and only $\mathbf{E}\to B$ is \'{e}tale-locally on $B$ a product;

        \item If $E$ is not $K$-smooth: then 
        $\deg\sL \leq -\frac{1}{3}\chi(\sO_B)$.
    \end{enumerate}
\end{proposition}
\begin{proof}
Since $\Delta$ is a non-zero global section of $\sL^{-12}$, respectively of $\sL^{-12}\otimes \omega_B^2$, the latter sheaves have non-negative degrees. In case $E$ is $K$-smooth and $\deg\sL=0$, the \'{e}tale-local triviality is proved in \cite[Proposition 4.4.9]{Cossec_Dolgachev_Liedtke_Enriques_surfaces_I}.
\end{proof}

Basic numerical invariants of $\mathbf{E}$ are given in the next proposition. Note that $K_\mathbf{E}$ is Cartier (as $\mathbf{E}$ is Gorenstein), as well as $\mathfrak{E}$ (because it belongs to the regular locus of $\mathbf{E}$). 

\begin{proposition}\label{prop:inv_min_Weierstrass_model}
Assume that $B$ is proper. Then:
    \begin{enumerate}
        \item $K_\mathbf{E}^2=0$ and $\mathfrak{E}^2=\deg \sL$;
        \item $\chi(\sO_\mathbf{E})=-\deg \sL$.
    \end{enumerate}
\end{proposition}
\begin{proof}
Since $K_\mathbf{E}=\pi^*(\sL^{-1}\otimes \omega_B)$ we get $K_\mathbf{E}^2=0$. By adjunction along $\mathfrak{E}$ and the fact that $\mathfrak{E}$ is a section of $\pi$ we find:
        $$\mathfrak{E}^2=\deg_\mathfrak{E} K_\mathfrak{E}
        -K_\mathbf{E}\cdot \mathfrak{E}
        = \deg_B \omega_B-\deg_B(\sL^{-1}\otimes \omega_B)
        =\deg\sL.$$
The fact that the $\pi_*\sO(i\mathfrak{E})$ are locally free is a standard application of cohomology and base-change together with Serre duality.

We can compute $\chi(\sO_\mathbf{E})$ as follows. Since $\pi_*\sO_\mathbf{E}=\sO_B$, the five-terms exact sequence for the spectral sequence
$E_2^{pq}\colon H^p(B,R^q\pi_*\sO_\mathbf{E})\Rightarrow H^{p+q}(\mathbf{E},\sO_\mathbf{E})$ reads
    $$0\to H^1(B,\sO_B)\to H^1(\mathbf{E},\sO_\mathbf{E})
    \to H^0(B,\sL)\to 0.$$
For $h^2(\sO_\mathbf{E})$, using Serre duality and \autoref{prop:can_sheaf_Weiestrass_model} we find
$h^2(\sO_\mathbf{E})=h^1(\sL)$. Therefore
        \begin{eqnarray*}
            \chi(\sO_\mathbf{E}) &=& 1- h^1(\sO_\mathbf{E}) + h^2(\sO_\mathbf{E}) \\
            &=& 1-h^1(\sO_B)-h^0(\sL)+h^1(\sL) \\
            &=& \chi(\sO_B)-\chi(\sL) \\
            &=& -\deg \sL
        \end{eqnarray*}
where we used Riemann--Roch for the last equality.
\end{proof} 

\begin{proposition}\label{prop:Pic_Weierstrass_is_reduced}
Assume that $B$ is proper and $H^0(B,\sL)=0$. Then $\Pic_{\mathbf{E}/k}^0$ is reduced.
\end{proposition}
\begin{proof}
By the proof of \autoref{prop:inv_min_Weierstrass_model}, we see that $h^1(\sO_\mathbf{E})=h^1(\sO_B)$. This is an upper bound on the dimension of $\Pic^0_{\mathbf{E}/k}$. Since $\Pic^0_{B/k}$ is reduced of dimension $h^1(\sO_B)$, it suffices to show that the pullback morphism
$\pi^*\colon \Pic^0_{B/k}\to \Pic^0_{\mathbf{E}/k}$ is a closed immersion, for then it will be an isomorphism. Since it has closed image, as a morphism of finite type $k$-group schemes, it suffices to show that it is a monomorphism, i.e.\ that for all scheme morphism $T\to B$, the group map 
$\pi^*_T\colon \Pic(T)\to \Pic(\mathbf{E}_T)$ is injective. This happens if $\sO_B\overset{\sim}{\longrightarrow} \pi_*\sO_\mathbf{E}$ holds universally. It suffices to check this on geometric fibers, and so we are done because the geometric fibers of $\pi$ are integral.
\end{proof}

\subsection{Existence of Weierstrass models}
\begin{proposition}\label{prop:existence_Weierstrass_models}
Let $(E/K,e)$ be a quasi-elliptic curve over $K$. Then there exists a Weierstrass model of $E$ over $B$, with only rational double points as singularities.
\end{proposition}
\begin{proof}
Using Nagata compactification \cite[0F41]{Stacks_Project}, there exists a proper morphism $\pi'\colon \mathbf{E}'\to B$ whose generic fiber is isomorphic to $E$. We fix one such isomorphism $i'\colon \mathbf{E}'_K\cong E$. Applying resolution of singularities for surfaces \cite[0BGJ]{Stacks_Project}, we may assume that $\mathbf{E}'$ is regular, and so $\pi'$ is a flat fibration. Contracting $(-1)$-curves in fibers, we may furthermore assume that $\mathbf{E}'$ is relatively minimal over $B$. The morphism $\pi'$ is a \emph{genus one fibration} in the terminology of \cite[\S 4]{Cossec_Dolgachev_Liedtke_Enriques_surfaces_I}. Let $\mathfrak{E}'$ be the closure of the $K$-rational point $e$: since every curve on $\mathbf{E}'$ is Cartier, for every closed point $b\in B$ we have
        $$\sum_{e\in \mathfrak{E}'\cap \mathbf{E}'_b}
        \length \left(\sO_{\mathfrak{E}'\cap \mathbf{E}'_b,e}\right)
        =
        \mathfrak{E}'\cdot \mathbf{E}'_b=\deg_K \mathfrak{E}'_K=1.$$
It follows that $\pi'$ is smooth in a neighbourhood of $\mathfrak{E}'$, and has no multiple fibers. By \cite[Theorem 4.1.6]{Cossec_Dolgachev_Liedtke_Enriques_surfaces_I}, the sheaf $\sL'=R^1\pi'_*\sO_{\mathbf{E}'}$ is invertible and 
$\omega_{\mathbf{E}'}\cong \pi'^*(\sL'^{-1}\otimes \omega_B)$. For a closed point $b\in B$ we have by general duality theory 
(see \cite[0AU3 (7)]{Stacks_Project} or \cite[I, Proposition 2.4]{Altman_Kleiman_Introduction_to_Grothendieck_duality})
        $$\omega_{\mathbf{E}_t}\cong 
        \left(\omega_\mathbf{E}\otimes \sO_\mathbf{E}(\mathbf{E}_t)\right)
        \otimes \sO_{\mathbf{E}_t};$$
and therefore our formula for $\omega_\mathbf{E}$ yields $\omega_{\mathbf{E}_t}\cong \sO_{\mathbf{E}_t}$.

So we are in situation to apply the argument of \cite[pp.394-396]{Cossec_Dolgachev_Liedtke_Enriques_surfaces_I}: the sheaf $\sO(3\mathfrak{E}')$ is relatively base-point free, and induces a proper $B$-morphism onto a normal surface $\mathbf{E}$, say $\varphi\colon \mathbf{E}'\to \mathbf{E}$,
contracting exactly the components of the fibers that do not meet $\mathfrak{E}'$. Then $(\mathbf{E}\to B,i'\circ\varphi_K^{-1})$ is a Weierstrass model of $E$ over $B$.

It remains to show that the singularities of $\mathbf{E}$ are RDPs. The minimal resolution of $\mathbf{E}$ is provided by $\varphi$, so we can write
        $$\varphi^*\omega_\mathbf{E}\cong \omega_{\mathbf{E'}}\left(\sum_ia_iE_i\right), \quad a_i\in \mathbb{Z},$$
where the $E_i$ are the $\varphi$-exceptional curves. From the previous computation of $\omega_{\mathbf{E}'}$ and from \autoref{prop:can_sheaf_Weiestrass_model} we deduce that 
        $$\sO_{\mathbf{E}'}\left(\sum_ia_iE_i\right)\sim_{\pi'}0.$$
Since the support of $\Exc(\varphi)$ does not contain entire any fiber of $\pi'$, we deduce that $a_i=0$ for every $i$. So $\varphi^*\omega_\mathbf{E}\cong \omega_{\mathbf{E}'}$. It follows that $\mathbf{E}$ has canonical singularities, hence RDP singularities
\cite[Theorem 2.29 and Example 3.26]{Kollar_Singularities_of_the_minimal_model_program}. Alternatively, we can combine the fact that $\mathbf{E}$ is Gorenstein with results of Artin \cite[Theorems 3.31 and 3.15]{Badescu_Algebraic_surfaces} to obtain the same conclusion.
\end{proof}

\begin{remark}
We obtain another proof of existence of Weierstrass models by generalizing the proof of \autoref{prop:adapted_split_model_exists}; the models obtained in this way have usually worse singularities.
\end{remark}

\subsection{Projective embeddings}\label{section:appendix_embeddings_Weierstrass_models}
Let $\pi\colon (\mathbf{E},\mathfrak{E})\to B$ be a Weierstrass model, with $\sL=R^1\pi_*\sO_\mathbf{E}$.

\begin{proposition}\label{prop:embedding_Weierstrass_model}
The line bundle $\sO(3\mathfrak{E})$ is $\pi$-very ample.
In particular, $\mathbf{E}$ is projective over $B$. 
\end{proposition}
\begin{proof}
The statement is proven as in \cite[pp.394-398]{Cossec_Dolgachev_Liedtke_Enriques_surfaces_I} (\footnote{In \emph{op.cit.}, one starts with a ``genus one fibration" $X\to B$ that admits a section. It is unclear if $X$ is assumed to be a regular surface; but the arguments are valid in our context, i.e.\ when $X\to B$ is a Weierstrass model.}), see also \cite[pp.2-3]{Deligne_Formulaire}. 
\end{proof}

We describe this projective embedding more precisely, following \cite[pp. 397-402]{Cossec_Dolgachev_Liedtke_Enriques_surfaces_I}. Consider the flag of vector bundles
        \begin{equation}\label{eqn:appendix_flag_vector_bdl}
        \sO_B=\pi_*\sO_\mathbf{E} \subset 
        \pi_*\sO_\mathbf{E}(2\mathfrak{E})
        \subset \pi_*\sO_\mathbf{E}(3\mathfrak{E})
        \quad \text{on }B.
        \end{equation}
The successive quotients of this filtration are described as follows:
        $$\frac{\pi_*\sO_\mathbf{E}(2\mathfrak{E})}{\sO_B}\cong \sL^2
        \quad \text{and}
        \quad \frac{\pi_*\sO_\mathbf{E}(3\mathfrak{E})}{\pi_*\sO_\mathbf{E}(2\mathfrak{E})}\cong \sL^3.$$
Let $U\subset B$ be an affine open set where the flag \autoref{eqn:appendix_flag_vector_bdl} trivializes. We can find local sections $x_U,y_U$ of $\pi_*\sO_\mathbf{E}(3\mathfrak{E})_U$ with the following properties: $1_U$ and $x_U$ (resp.\ $1_U,x_U$ and $y_U$) generate freely $\pi_*\sO_\mathbf{E}(2\mathfrak{E})_U$ (resp.\ $\pi_*\sO_\mathbf{E}(3\mathfrak{E})_U$), and in $\pi_*\sO(6\mathfrak{E})_U$ there is a relation
        \begin{equation}\label{eqn:local_Weierstrass}
        y^2_U+a_1^U\cdot x_Uy_U+a_3^U\cdot y_U+x^3_U
        +a_2^U\cdot x^2_U+a^U_4\cdot x_U +a_6^U=0,
        \quad a^U_i\in \sO_{B}(U).
        \end{equation}
Here $a_i^U$ stands for $a_i^U\cdot 1_U^{\otimes i}$. In particular, we obtain a cubic equation in the homogeneous variables $1_U,x_U,y_U$ defining $\mathbf{E}_U$ inside $\bP^2_U=\bP_U(\pi_*\sO(3\mathfrak{E})_U)$. We call the equation, a \emph{local Weierstrass equation} for $(\mathbf{E},\mathfrak{E})$ over $U$.

To describe the embedding globally over $B$, a small twist is preferable. One can show that the local equations \autoref{eqn:local_Weierstrass} define, as $U$ varies, a global section of the bundle $\Sym^3(\pi_*\sO(3\mathfrak{E}))\otimes \sL^{-6}
=\Sym^3(\pi_*\sO(3\mathfrak{E})\otimes \sL^{-2})$, which we call $s_\mathbf{E}$. So $\mathbf{E}=V(s_\mathbf{E})$ under the composition
        $$\mathbf{E}\hookrightarrow 
        \bP_{B}(\pi_*\sO_\mathbf{E}(3\mathfrak{E}))
        \overset{\sim}{\longrightarrow}
        \bP_{B}(\pi_*\sO_\mathbf{E}(3\mathfrak{E})\otimes \sL^{-2}).$$
We call $s_\mathbf{E}$ a \emph{global Weierstrass equation} for $\mathbf{E}$. This shows that in $\bP_B(\pi_*\sO_\mathbf{E}(3\mathfrak{E})\otimes \sL^{-2})$ we have $\sO(\mathbf{E})\cong \sO(3)$. 
Using \cite[II, Lemma 7.9]{Hartshorne_Algebraic_Geometry} we also obtain:

\begin{lemma}\label{lemma:hyperplane_class_on_weierstrass_model}
The pullback of $\sO(1)$ under the closed embedding
$\mathbf{E}\hookrightarrow \bP_B(\pi_*\sO(3\mathfrak{E})\otimes \sL^{-2})$ is equal to $\sO_\mathbf{E}(3\mathfrak{E})\otimes \pi^*\sL^{-2}$.
\hfill \qedsymbol
\end{lemma}

\begin{remark}
The section $\mathfrak{E}$ above $U$ is the section at infinity of the relative affine cubic curve \autoref{eqn:local_Weierstrass}, that is the point with homogeneous coordinates $x_U=0=1_U$ and $y_U=1$. Thus, globally, $\mathfrak{E}$ is the sub-scheme of $\bP_{B}(\pi_*\sO_\mathbf{E}(3\mathfrak{E})\otimes \sL^{-2})$ whose homogeneous ideal is generated by $\pi_*\sO_\mathbf{E}(2\mathfrak{E})\otimes \sL^{-2}$.
\end{remark}

\begin{definition}\label{def:split_Weierstrass_model}
We say that $\pi\colon (\mathbf{E},\mathfrak{E})\to B$ of $(E,\mathfrak{e})/K$ is a \emph{split Weierstrass model} if the flag \autoref{eqn:appendix_flag_vector_bdl} is \emph{split}, i.e.\ if both $\sO_B$-module maps $\sO_B\hookrightarrow \pi_*\sO(2\mathfrak{E})$ and $\pi_*\sO(2\mathfrak{E})\hookrightarrow \pi_*\sO(3\mathfrak{E})$ are split globally on $B$.
\end{definition}

In this case we can write $\pi_*\sO(3\mathfrak{E})\cong \sO_B\oplus \sL^2\oplus \sL^3$, but note that this decomposition is not unique (cf.\ \autoref{lemma:set_of_splittings}).

\begin{lemma}\label{rmk:flag_is_split}
Suppose that $B$ is proper and that \autoref{eqn:appendix_flag_vector_bdl} is split, and that $\mathbf{E}\to B$ is not smooth. Then $\deg\sL<0$.
\end{lemma}
\begin{proof}
Fix a splitting of \autoref{eqn:appendix_flag_vector_bdl}, and
take a global Weierstrass equation $s_\mathbf{E}\in 
\Sym^3(\sO\oplus \sL^{2}\oplus \sL^3)$ which, locally over $B$, takes the form \autoref{eqn:local_Weierstrass}. 
We can regard the $x_U$s (resp.\ the $y_U$s) as 
generating local sections of $\sL^2$ (resp.\ of $\sL^3$).
Let $\{\varphi_{\alpha\beta}\}$ be the transition functions of $\sL$: our convention for transition functions is explained in \autoref{section:convention_trans_fct}.
By \cite[(4.4.10) on p.398]{Cossec_Dolgachev_Liedtke_Enriques_surfaces_I} (\footnote{
    There are two possible conventions for transition functions: with the notation of \autoref{section:convention_trans_fct}, we can declare either $\{\varphi_{\alpha\beta}\}$ or $\{\varphi_{\alpha\beta}^{-1}\}$ to be the transition functions of $\mathscr{L}$. We use the former convention, but the literature is not consistent: for example, the other convention is used in 
    \cite{Lang_Quasi-elliptic_surfaces_char_3}, see p.476-477.
    The other convention is also in use in \cite[\S 4.4]{Cossec_Dolgachev_Liedtke_Enriques_surfaces_I}, with the additional twist that the transition functions $\{c_{ij}\}$ appearing in \cite[p.397-398]{Cossec_Dolgachev_Liedtke_Enriques_surfaces_I} are the transition functions of $\sL^{-1}$. 
}), we find that the coefficients $a_i^U\in \Gamma(U,\sO_B)$ change with the transition functions $\{\varphi_{\alpha\beta}^i\}$ of $\sL^{i}$:
    $$a_i^{U_\alpha}=\varphi_{\alpha\beta}^ia_i^{U_\beta} 
    \quad \text{on }U_{\alpha\beta}.$$
So by \autoref{lemma:maps_line_bundles} the collection $\{a_i^U\}$ defines a map
$\sL^{i}\to \sO_B$. 
If $a_i^U=0$ for all $i$, then $\mathbf{E}_U\to U$ is a locally trivial family of cuspidal curves, contradicting the normality of $\mathbf{E}$. So $H^0(B,\sL^{-i})\neq 0$ for some $i>0$, which shows that $\deg\sL\leq 0$.

It remains to exclude the case where $\deg \sL=0$. In that case, $\sL^{-i}\cong \sO_B$ for some $i>0$ and the $a_i$ are constants. So $\mathbf{E}\to B$ is a locally trivial family. If $E$ is smooth over $K$, then the family is smooth (in fact, étale-locally trivial by \cite[Proposition 4.4.9]{Cossec_Dolgachev_Liedtke_Enriques_surfaces_I}).
If $E$ is not smooth over $K$, then in fact $\mathbf{E}\to B$ is a locally trivial family of cuspidal curves, contradicting the normality of $\mathbf{E}$. The statement is thus proved.
\end{proof}

Basic sufficient conditions for the splitting of \autoref{eqn:appendix_flag_vector_bdl} are given by the following proposition:

\begin{proposition}\label{prop:suff_conditions_for_splitting}
Suppose that $B$ is proper. If $B\cong \bP^1$ or $\deg \sL<2\chi(\sO_B)$, then $\mathbf{E}\to B$ is split.
\end{proposition}
\begin{proof}
We look for basic numerical conditions that force \autoref{eqn:appendix_flag_vector_bdl} to split.
The two successive extensions in the flag define elements in
$\mathrm{Ext}^1(\sL^2,\sO_B)$ and $\mathrm{Ext}^1(\sL^3,\pi_*\sO(2\mathfrak{E}))$ respectively. The first group is dual to $H^0(\sL^2\otimes \omega_B)$, which vanishes if $\deg\sL < \chi(\sO_B)$. In that case, $\pi_*\sO(2\mathfrak{E})\cong \sO_B\oplus \sL^2$ 
and the second group is dual to $H^0(\sL^3\otimes \omega_B)\oplus H^0(\sL\otimes \omega_B)$. The first summand vanishes if $\deg\sL < \frac{2}{3}\chi(\sO_B)$, and the second vanishes when $\deg\sL < 2\chi(\sO_B)$.

By \autoref{prop:deg_fundamental_line_bundle} we always have $\deg\sL\leq -\frac{1}{3}\chi(\sO_B)$. If $B\cong \bP^1$ then $\chi(\sO_B)=1$, so $\deg\sL<0$ and all the $\mathrm{Ext}$ groups above vanish. So in that case \autoref{eqn:appendix_flag_vector_bdl} is split.

If $B$ has genus $>0$, then $\chi(\sO_B)\leq 0$ and the conditions of the first paragraph become $\deg \sL<2\chi(\sO_B)$---which is more restrictive than the bound $\deg\sL\leq -\frac{1}{3}\chi(\sO_B)$ given by \autoref{prop:deg_fundamental_line_bundle}.
\end{proof}

Let us also show that in characteristic $>3$, every Weierstrass model is split (\footnote{
    At least in characteristic $0$, this is stated in sources such as \cite{Mumford_Suominen_Introduction_to_theory_of_moduli} and \cite{Miranda_Basic_theory_elliptic_surfaces}. This splitting property has been omitted in \cite[\S 4.4, p.398]{Cossec_Dolgachev_Liedtke_Enriques_surfaces_I}. The splitting of the upper extension in characteristic $3$ is proved in \cite{Lang_Quasi-elliptic_surfaces_char_3}.
}).

\begin{proposition}\label{prop:almost_every_WM_is_split}
Suppose that the characteristic of $k$ is $>3$. Then every Weierstrass model is split.
\end{proposition}
\begin{proof}
Let $\pi\colon (\mathbf{E},\mathfrak{E})\to B$ be a Weierstrass model (we do not require $B$ to be proper). By Serre duality we have $h^1(\sO_{\mathbf{E}_b}(n\mathfrak{E}_b))=0$ for every $b\in B$ and $n> 0$. Thus
$R^1\pi_*\sO_\mathbf{E}(n\mathfrak{E})=0$, and by cohomology and base-change, we find that $\sO_\mathbf{E}(n\mathfrak{E})$ is $\pi$-base-point-free. Taking $n=2$, we obtain a proper $B$-morphism
$\phi\colon \mathbf{E}\to \mathbb{P}'=\bP_B(\pi_*\sO(2\mathfrak{E}))$.
On an arbitrary fiber $\mathbf{E}_b$ it corresponds to the morphism given by $|\sO(2\mathbf{E}_b)|$; so $\phi$ is quasi-finite, hence finite (and necessarily surjective). It follows from miracle flatness \cite[00R4]{Stacks_Project} that $\phi$ is flat. Its degree is $2$, because it is so on fibers.

Therefore, $\phi_*\sO_\mathbf{E}$ is a locally free $\sO_{\bP'}$-module of rank $2$. Let $\mathrm{Tr}\colon \phi_*\sO_\mathbf{E}\to \sO_{\bP'}$ be the trace. The function
    $$\phi_*\sO_\mathbf{E}\to \phi_*\sO_\mathbf{E},
    \quad x\mapsto \mathrm{Tr}(x)-x$$
is an $\sO_{\bP'}$-linear involution: it defines a $(\bZ/2)_{\bP'}$-action $\tau$ on $\mathbf{E}$. (If one thinks of $(\mathbf{E}^\mathrm{sm},\mathfrak{E})$ has a relative group scheme over $B$, then the restriction of this involution is the inversion morphism.)

We claim that $\tau$ acts on the pushforward $\pi_*\sO(3\mathfrak{E})$.
Choose local generators $1,x,y$ of $\pi_*\sO(3\mathfrak{E})$, with $1,x$ generating $\pi_*\sO(2\mathfrak{E})$; they satisfy the relation \autoref{eqn:local_Weierstrass}.
The functions $a_i$ and $x$ are $\tau$-invariant, because they are defined on $\bP'$ as $\phi^*\sO_{\bP'}(1)=\sO_\mathbf{E}(2\mathfrak{E})$. It follows that $\tau^*(y)$ satisfies the same equation as $y$, so it also belongs to $\pi_*\sO(3\mathfrak{E})$. 

Now assume that the characteristic is $\neq 2$. The degree $2$ extension $\phi^*\colon k(\bP')\hookrightarrow k(\mathbf{E})$ is Galois: if $\sigma$ is the non-trivial Galois automorphism of $k(\mathbf{E})$, then $\mathrm{Tr}=\id+\sigma$. In particular, $\tau$ is not the trivial action. 
Let $f\in \pi_*\sO(3\mathfrak{E})(U)$ be a local section that has a pole of order $3$ along $\mathfrak{E}$: then, after choosing local generators $1,x,y$ for $\pi_*\sO(3\mathfrak{E})(U)$, we can write it as
        $$f=ay+bx+c, \quad a,b,c\in \sO_B(U),$$
with $a\neq 0$. Then $\tau^*(f)=a\tau^*(y)+bx+c$. We have $\tau^*(y)\neq y$, for otherwise the action of $\tau$ on $\mathbf{E}$ would be trivial (note that if $y_+,y_-$ are the two solutions of \autoref{eqn:local_Weierstrass}, then $\tau^*(y_+)=y_-$). Thus $\tau^*(f)\neq f$. This proves that
        $$\begin{tikzcd} 
        \pi_*\sO(2\mathfrak{E})=
        \left(\pi_*\sO(3\mathfrak{E})\right)^\tau
        \arrow[rr, hook, "\oplus"] &&
        \pi_*\sO(3\mathfrak{E})
        \end{tikzcd}$$
where the inclusion is split since we are in characteristic different from $2$. The induced decomposition
$\pi_*\sO(3\mathfrak{E})=\pi_*\sO(2\mathfrak{E})\oplus \sL^3$ identifies the $\tau$-anti-invariant sections with $\sL^3$.

Assume now that the characteristic is different from $2$ and $3$. Choose local coordinates $1,x_\alpha,y_\alpha$ for $\pi_*\sO(3\mathfrak{E})$: by what we have shown above, we may assume that $\tau^*(y_\alpha)=-y_\alpha$. Then \autoref{eqn:local_Weierstrass} becomes
        $y_\alpha^2+x_\alpha^3+a_\alpha x_\alpha^2+b_\alpha x_\alpha+c_\alpha=0$.
Let $1,x_\beta,y_\beta$ be another choice of local coordinates, with $y_\beta$ also $\tau$-anti-invariant, satisfying the equation $y_\beta^2+x_\beta^3+a_\beta x_\beta^2+b_\beta x_\beta+c_\beta=0$.
The change of basis is specified by
$x_\alpha=\varphi^2_{\alpha\beta}x_\beta+\gamma$ and $y_\alpha=\varphi^3_{\alpha\beta}y_\beta$ for a section $\gamma$ of $\sO_B$, where $\varphi_{\alpha\beta}$ is the transition function of $\sL$. It follows that $a_\beta=\varphi_{\alpha\beta}^{-2}(a_\alpha+3\gamma)$, and a direct computation shows
        $$x_\alpha+\frac{a_\alpha}{3}=\varphi^2_{\alpha\beta}\left(x_\beta+\frac{a_\beta}{3}\right).$$
By \autoref{lemma:maps_line_bundles} the local sections $(x_\alpha+\frac{a_\alpha}{3})$ define a splitting of $\pi_*\sO(2\mathfrak{E})\twoheadrightarrow \sL^2$.
\end{proof}

\begin{example}
If the characteristic is $2$ and $E$ is quasi-elliptic, then 
$\phi\colon \mathbf{E}\to \bP'$ is purely inseparable \cite[p.409]{Cossec_Dolgachev_Liedtke_Enriques_surfaces_I}, so the trace map $\mathrm{Tr}$ vanishes and the involution $\tau$ is trivial. In such a case, \autoref{eqn:appendix_flag_vector_bdl} usually does not split. 
\end{example}

\subsection{Minimality}
We let $\mathscr{E}$ be the \emph{minimal regular proper model of $E$} over $B$: it is a regular surface, with a proper flat fibration over $B$ and a choice of $K$-isomorphism $i\colon \mathscr{E}_K\cong E$, satisfying the following property: if $\mathscr{E}'$ is any regular surface, with a proper flat fibration $\mathscr{E}'\to B$ and an isomorphism $i'\colon \mathscr{E}'_K\cong E$, then there exists a $B$-morphism
$\phi\colon \mathscr{E}'\to \mathscr{E}$ such that
$i\circ\phi_K=i'$ (and that morphism is unique with this property, by separatedness over $B$). It exists by \cite[\S 9, Theorem 3.21]{Liu_AG_and_arithmetic_curves}, and its formation commutes with base-changes over $B$ along \'{e}tale morphisms.

\medskip
Let $(\pi\colon \mathbf{E}\to B,i)$ be a Weierstrass model of $E$. We let $\mathbf{E}_\text{min}$ be the minimal resolution of $\mathbf{E}$: we have a diagram
        $$\begin{tikzcd}
        \mathbf{E}_\text{min} \arrow[r, "\mu"] \arrow[d, "\varphi"] & \mathscr{E} \\
        \mathbf{E}
        \end{tikzcd}$$
over $B$ where $\mu$ is the unique $B$-morphism given by the universal property of $\mathscr{E}$. 

\begin{lemma}\label{lemma:min_resol_is_min_model}
The morphism $\mu$ is an isomorphism if and only if $\mathbf{E}$ has only RDP singularities.
\end{lemma}
\begin{proof}
If $\mathbf{E}$ has only RDP singularities then the $\varphi$-exceptional curves are $(-2)$-curves, so they are not contracted by $\mu$. Moreover, if $\mathbf{E}_b$ is the fiber of $\pi$ over $b\in B$, and $\widetilde{\mathbf{E}}_b$ is its strict transform on $\mathbf{E}_\text{min}$, then as $\varphi^*\omega_{\mathbf{E}/B}=\omega_{\mathbf{E}_\text{min}/B}$ we see that
        $$\omega_{\mathbf{E}_\text{min}/B}\cdot \widetilde{\mathbf{E}}_b=
        \omega_{\mathbf{E}/B}\cdot \mathbf{E}_b=0$$
where we used \autoref{prop:can_sheaf_Weiestrass_model} for the last equality. Using adjunction we deduce that $\widetilde{\mathbf{E}}_b$ is not a $(-1)$-curve. So it is not contracted by $\mu$, and the latter is therefore an isomorphism.

Conversely, suppose that $\mu$ is an isomorphism. Then the last part of the proof of \autoref{prop:existence_Weierstrass_models} shows that the singularities of $\mathbf{E}$ are RDPs.
\end{proof}
 
Since $\mu$ is a series of blow-ups of points, we have
        $$\mu^*\omega_{\mathscr{E}/B}=
        \omega_{\mathbf{E}_\text{min}/B}(-E)\hookrightarrow \omega_{\mathbf{E}_\text{min}/B}$$
where $E\geq 0$ is an effective whose support is $\Exc(\mu)$. Taking push-forwards to $B$, we obtain
        \begin{equation*}
            \mathscr{N}^{-1}:=
            \pi_{\mathscr{E},*}\omega_{\mathscr{E}/B}
            \hookrightarrow
            \pi_{\mathbf{E}_\text{min},*} \omega_{\mathbf{E}_\text{min}/B},
        \end{equation*}
with equality if and only if $\mu$ is an isomorphism (here $\pi_{(-)}$ denotes the structural morphism to $B$).
On the other hand, since $\varphi$ is the minimal resolution and $\omega_{\mathbf{E}/B}$ is invertible, we have
        $$\omega_{\mathbf{E}_\text{min}/B}=\varphi^*\omega_{\mathbf{E}/B}(-F)
        \hookrightarrow \varphi^*\omega_{\mathbf{E}/B}
        $$
where $F\geq 0$ is a $\varphi$-exceptional Weil divisor (it may happen that $\Supp(F)\subsetneq \Exc(\varphi)$). Taking the push-forwards to $B$ yields
        $$\pi_{\mathbf{E}_\text{min},*} \omega_{\mathbf{E}_\text{min}/B}
        \hookrightarrow \pi_*\omega_{\mathbf{E}/B}=\sN^{-1}$$
with equality if and only if $F=0$. The latter happens if and only if $\mathbf{E}$ has canonical singularities, in other words its singularities are RDPs. Combining this discussion with the previous lemma, we find:

\begin{proposition}\label{prop:can_sheaf_min_model}
We have a canonical injection 
    $$\pi_{\mathscr{E},*}\omega_{\mathscr{E}/B}=\mathscr{N}^{-1}
    \hookrightarrow \sN^{-1}
    =\pi_{\mathbf{E},*}\omega_{\mathbf{E}/B}.$$ 
It is an equality if and only if $\mathbf{E}$ has only RDP singularities, if and only if $\mathbf{E}_\mathrm{min}\cong \mathscr{E}$.
\end{proposition}

Let us now assume that $B=\Spec(R)$ is the spectrum of a DVR with closed point $\mathbf{0}$. Then $H^0(\mathbf{E},\omega_{\mathbf{E}/B})$ is a free $R$-module of rank one, whose sheafification is $\sN^{-1}$. We let $(\pi'\colon \mathbf{E}'\to B,i')$ be another Weierstrass models of $E$ over $B$. Let $\phi\colon \mathbf{E}'\dashrightarrow \mathbf{E}$ be the unique $B$-birational map extending $i^{-1}\circ i'\colon \mathbf{E}'_K\cong \mathbf{E}$, and let $\Gamma$ be the closure of the graph of $\phi$. We have a commutative diagram
        $$\begin{tikzcd}
            & \Gamma \arrow[dl, "p'" above left] \arrow[dr, "p"] \\
            \mathbf{E}' \arrow[rr, dotted, "\phi"] &&
            \mathbf{E}
        \end{tikzcd}$$
whose formation commutes with flat base-change over $B$. If, say, $p'$ is quasi-finite, then as $\mathbf{E}'$ is normal we obtain that $p'$ is an isomorphism and so $\phi$ is defined everywhere; by \autoref{lemma:morphism_is_isomorphism}, it is an isomorphism. Similarly if $p$ is quasi-finite.

\begin{lemma}\label{lemma:description_birational_map}
Assume that $B$ is the spectrum of a DVR, with closed point $\mathbf{0}$. Assume that neither $p$ nor $p'$ is quasi-finite. Then:
    \begin{enumerate}
        \item $\Gamma_{\mathbf{0}}$ is the union of two irreducible curves $C\cup C'$ such that
        $p(C')=w_0$ and $p'(C)=w_0'$ are closed points;
        \item $\Dom(\phi)=\mathbf{E}'\setminus\{w_0'\}$ and $\Dom(\phi^{-1})=\mathbf{E}\setminus \{w_0\}$;
        \item at least one of $w_0,w_0'$ is a smooth point over $B$.
    \end{enumerate}
\end{lemma}
\begin{proof}
For the first two assertions, the argument of \cite[Lemma 4.3 and Lemma 4.4]{Conrad_Minimal_models_elliptic_curves} applies verbatim. For the third assertion, say that $w_0'$ is not a smooth point over $B$. Then $\phi$ is defined in a neighbourhood of the section $\mathfrak{E}'$; since it contracts $\mathbf{E}'_\mathbf{0}\setminus\{w_0'\}$ to $w_0$, while sending $\mathfrak{E}'$ to $\mathfrak{E}$, we see that $w_0\in \mathfrak{E}$, and so $w_0$ is a smooth point.
\end{proof}

Keeping the notations of \autoref{lemma:description_birational_map}, suppose that $w_0$ is a smooth point. Then on $\Gamma$ we can write
    $$p^*\omega_{\mathbf{E}/B}=\sO(K_\Gamma-aC'), \ \ 
    p'^*\omega_{\mathbf{E}'/B}=\sO(K_\Gamma+bC)
    \quad \text{where }a\in \mathbb{Z}_{>0}, \ 
    b\in \mathbb{Z}.$$
The fact that $a>0$ follows from the fact that $p(C')=w_0$ is a regular point, in particular a terminal singularity. So by the projection formula:
        $$p'_*p^*\omega_{\mathbf{E}/B}=
        \omega_{\mathbf{E}'/B}\otimes p'_*\sO_\Gamma(-bC-aC')\subseteq \omega_{\mathbf{E}'/B}\otimes \sO(-a\mathbf{E}'_\mathbf{0}).$$
This shows that we have a pullback function
        $$\phi^*\colon H^0(\mathbf{E},\omega_{\mathbf{E}/B})
        \longrightarrow H^0(\mathbf{E}',\omega_{\mathbf{E}'/B})$$
which is injective (because it becomes bijective after tensoring with $K$) and factors through the sub-module $H^0(\mathbf{E}, \omega_{\mathbf{E}'}\otimes \sO(-a\mathbf{E}'_\mathbf{0}))$. If $\xi'$ generates $H^0(\mathbf{E}',\omega_{\mathbf{E}'})$ over $R$, then that sub-module is generated by $t^a\xi$, where $t\in R$ is a uniformizer. So $\phi^*$ is not bijective. This implies that $w_0'$ is not a smooth point, otherwise we could define an inverse $(\phi^{-1})^*$ to $\phi^*$ by the same method. All in all, we obtain:
        
\begin{proposition}\label{prop:min_global_sections}
With the assumptions and notations of \autoref{lemma:description_birational_map}, exactly one of $w_0$ and $w_0'$ belongs to the smooth locus of the projection onto $B$; the smooth ones belongs to the section induced by the $K$-point $e$. Moreover, $w_0\in \mathbf{E}$ is a smooth point of $\pi'$ if and only if 
        $$H^0(\mathbf{E},\omega_{\mathbf{E}/B})\subsetneq
        H^0(\mathbf{E}',\omega_{\mathbf{E}'/B})$$
inside $H^0(E,\omega_{E/K})$.
\end{proposition}

Let us return to the case where $B$ can be any one-dimensional regular essentially of finite type $k$-scheme. If $\pi\colon \mathbf{E}\to B$ and $\pi'\colon \mathbf{E}'\to B$ are two Weierstrass models of $E$, then both sheaves $\sN^{-1}=\pi_*\omega_{\mathbf{E}/B}$ and $(\sN')^{-1}=\pi'_*\omega_{\mathbf{E}'/B}$ are invertible on $B$, contain $\mathscr{N}^{-1}$ and can be seen as sub-$\sO_B$-modules of the constant sheaf $H^0(E,\omega_{E/K})$. Locally $\sN^{-1}$ and $(\sN')^{-1}$ are comparable, by \autoref{prop:min_global_sections}, but the orders of containment might change as we move along $B$.

\begin{theorem}[Minimality]\label{thm:minimal_WM}
For a Weierstrass model $\pi\colon (\mathbf{E},\mathfrak{E})\to B$ of $E$, the following conditions are equivalent:
    \begin{enumerate}
        \item $\mathbf{E}$ has only RDP singularities;
        \item the minimal resolution of $\mathbf{E}$ is $\mathscr{E}$;
        \item the map $\mathscr{N}^{-1}\hookrightarrow \sN^{-1}$ of \autoref{prop:can_sheaf_min_model} is an isomorphism;
        \item if $\pi'\colon \mathbf{E}'\to B$ is a Weierstrass model of $E$ over $B$, then the unique birational map of Weierstrass models $\phi\colon \mathbf{E}'\dashrightarrow \mathbf{E}$ induces an injective map
                $\sN^{-1}\hookrightarrow (\sN')^{-1}$.
    \end{enumerate}
If $B$ is proper then these conditions are also equivalent to the following ones:
    \begin{enumerate}\setcounter{enumi}{4}
        \item for any Weierstrass model $\pi'\colon \mathbf{E}'\to B$ of $E$, we have
            $\deg R^1\pi_*\sO_\mathbf{E}\geq \deg R^1\pi'_*\sO_{\mathbf{E}'}$;
        \item for any Weierstrass model $\pi'\colon (\mathbf{E}',\mathfrak{E}')\to B$ of $E$, we have $\mathfrak{E}^2\geq \mathfrak{E}'^2$;
        \item for any Weierstrass model $\pi'\colon \mathbf{E}'\to B$ of $E$, we have $\chi(\sO_\mathbf{E})\leq \chi(\sO_{\mathbf{E}'})$.
    \end{enumerate}
\end{theorem}

\begin{remark}\label{rmk:unicity_MWM}
In part $(d)$, notice that when such an injective map exists, it is an isomorphism if and only if $\mathbf{E}$ and $\mathbf{E}'$ are isomorphic as Weierstrass models: this follows from \autoref{prop:min_global_sections}. 
\end{remark}

\begin{proof}[Proof of \autoref{thm:minimal_WM}]
The equivalence of $(a)$ and $(b)$ was already proved in \autoref{lemma:min_resol_is_min_model}. The equivalence of $(b)$ and $(c)$ follows from \autoref{prop:can_sheaf_min_model}. Suppose that $(c)$ holds: then $(d)$ follows from the discussion following \autoref{prop:min_global_sections}. Conversely, if $(d)$ holds then let $\mathbf{E}'$ be the Weierstrass model given by \autoref{prop:existence_Weierstrass_models}. Since $\mathbf{E}'$ has only RDP singularities, by what we have already said we have 
        $$\mathscr{N}^{-1}\hookrightarrow \sN^{-1}\hookrightarrow (\sN')^{-1}
        =\mathscr{N}^{-1}.$$
So equality holds at every step, and as observed just before the proof it follows that $\mathbf{E}\cong \mathbf{E}'$. 

Assume that $B$ is proper. By \autoref{prop:can_sheaf_Weiestrass_model} and the projection formula, we have $\mathcal{N}'^{-1}\cong (R^1\pi'_*\sO_{\mathbf{E}'})^{-1}\otimes \omega_B$ for any Weierstrass model $\pi'\colon \mathbf{E}'\to B$. From this it follows at once that $(d)$ implies $(e)$. Conversely, if $(e)$ holds then $\deg R^1\pi_*\sO_\mathbf{E}\geq \deg R^1\pi_{\mathscr{E},*}\sO_{\mathscr{E}}$, while the canonical map $\mathscr{N}^{-1}\hookrightarrow \sN^{-1}$ of \autoref{prop:can_sheaf_min_model} shows that
$\deg R^1\pi_*\sO_\mathbf{E}\leq \deg R^1\pi_{\mathscr{E},*}\sO_{\mathscr{E}}$. So equality of degree holds, which implies $(c)$. Finally, the equivalence of $(e)$, $(f)$ and $(g)$ follows from the isomorphism $\mathcal{N}^{-1}\cong (R^1\pi_*\sO_{\mathbf{E}})^{-1}\otimes \omega_B$ and from \autoref{prop:inv_min_Weierstrass_model}.
This concludes the proof.
\end{proof}

There exists a Weierstrass model of $E$ over $B$ satisfying the conclusions of the theorem: the one we constructed in \autoref{prop:existence_Weierstrass_models}. So the following definition makes sense: 

\begin{definition}[Minimal model]
Let $(E,\mathfrak{e})$ be a (quasi-)elliptic curve over $k(B)$. A \emph{minimal Weierstrass model} of $(E,\mathfrak{e})$ is a Weierstrass model which satisfies the equivalent conditions of \autoref{thm:minimal_WM}.
\end{definition}

Minimal Weierstrass models of a given (quasi-)elliptic curve are all isomorphic to each other: this follows from \autoref{rmk:unicity_MWM}, or alternatively from the following result.

\begin{corollary}\label{cor:automo_min_model}
Let $\mathbf{E}\to B$ be the minimal Weierstrass model of $E$ over $B$. Then the restriction map $\Aut_B(\mathbf{E},\mathfrak{E})\to \Aut_K(\mathbf{E}_K, \mathfrak{E}_K)$ is bijective.
\end{corollary}
\begin{proof}
Clearly the restriction map is injective. Now, any $\phi\in \Aut_K(\mathbf{E}_K,\mathfrak{E}_K)$ extends to a $B$-birational self-map of $(\mathbf{E},\mathfrak{E})$, and thus to a birational self-map $\Phi$ of the minimal resolution $(\mathscr{E},\Sigma)$, where $\Sigma$ is the section induced by the $K$-rational point $e\in \mathscr{E}(K)$. By \cite[Proposition 3.13]{Liu_AG_and_arithmetic_curves} the map $\Phi$ is actually an automorphism of $(\mathscr{E},\Sigma)$. Since $\varphi\colon \mathscr{E}\to \mathbf{E}$ is obtained by contracting the components in the fibers above $B$ that do not meet $\Sigma$ (see the proof of \autoref{prop:existence_Weierstrass_models}), we deduce that $\Phi$ descends to an automorphism of $(\mathbf{E},\mathfrak{E})$, as desired.
\end{proof}

\bibliographystyle{alpha}
\bibliography{Bibliography}

\end{document}